\documentclass[a4paper,11pt,reqno,oneside]{amsart}
\usepackage{booktabs,needspace}
\usepackage{amsmath,amssymb,amsthm,mathtools}
\usepackage{enumitem,xcolor}
\usepackage[scale=0.75,hcentering]{geometry}
\usepackage{cite,xurl,microtype,aliascnt,hyperref}
\usepackage[capitalize,nameinlink,noabbrev]{cleveref}
\makeatletter
\@ifundefined{subjclassname@2020}{\@namedef{subjclassname@2020}{%
\textup{2020} Mathematics Subject Classification}}{}
\makeatother
\definecolor{cobalt}{rgb}{0.0,0.28,0.67}
\hypersetup{bookmarksopen=true,
pdftitle={Generic Rank Additivity for Direct Sums of Third-Order Complex Cubical Tensors},
pdfauthor={Jianze Li},
pdfsubject={Generic Rank Additivity for Direct Sums of Third-Order Complex Cubical Tensors},
pdfkeywords={Strassen's direct sum conjecture, CP rank, symmetric rank, generic rank, cubic forms, transcendence degree},
colorlinks=true,linkcolor=cobalt,citecolor=cobalt,urlcolor=cobalt}
\theoremstyle{plain}
\newtheorem{theorem}{Theorem}[section]
\newaliascnt{proposition}{theorem}
\newtheorem{proposition}[proposition]{Proposition}
\aliascntresetthe{proposition}
\newaliascnt{lemma}{theorem}
\newtheorem{lemma}[lemma]{Lemma}
\aliascntresetthe{lemma}
\newaliascnt{corollary}{theorem}
\newtheorem{corollary}[corollary]{Corollary}
\aliascntresetthe{corollary}
\newaliascnt{problem}{theorem}

\aliascntresetthe{problem}
\theoremstyle{remark}

\crefname{theorem}{Theorem}{Theorems}
\crefname{proposition}{Proposition}{Propositions}
\crefname{lemma}{Lemma}{Lemmas}
\crefname{corollary}{Corollary}{Corollaries}
\crefname{problem}{Open Problem}{Open Problems}
\newcommand{\tens}[1]{\boldsymbol{#1}}
\newcommand{\matr}[1]{\boldsymbol{#1}}
\newcommand{\vect}[1]{\boldsymbol{#1}}
\newcommand{\set}[1]{\mathcal{#1}}
\newcommand{\eqdef}{\mathrel{\triangleq}}
\newcommand{\CC}{\mathbb{C}}
\newcommand{\rk}{r}
\newcommand{\Kpi}{\mathbb K_{\pi}}
\DeclareMathOperator{\rank}{\mathsf{rank}}
\DeclareMathOperator{\Sym}{\mathsf{Sym}}
\DeclareMathOperator{\Span}{\mathsf{span}}
\numberwithin{equation}{section}
\allowdisplaybreaks[2]
\setlist[enumerate]{label=\textup{(\roman*)},leftmargin=*}

\DeclareMathOperator{\im}{\mathsf{im}}
\newcommand{\spa}[1]{\Span\{#1\}}
\newcommand{\ceil}[1]{\left\lceil #1\right\rceil}
\newcommand{\fl}[1]{\left\lfloor #1\right\rfloor}
\DeclareMathOperator{\ppart}{\mathsf{pos}}
\newcommand{\pos}[1]{\ppart\!\left(#1\right)}
\DeclareMathOperator{\Dim}{\mathsf{dim}}
\DeclareMathOperator{\Ker}{\mathsf{ker}}
\DeclareMathOperator{\Row}{\mathsf{row}}
\newcommand{\basefield}{\mathbb K}
\newcommand{\hull}[2]{\set{L}_{#1}(#2)}
\newcommand{\idx}{\set{I}}
\newcommand{\dcub}[1]{d_{\mathsf{cub}}(#1)}
\newcommand{\ecp}[1]{\varepsilon^{\mathsf{CP}}_{#1}}
\newcommand{\esym}[1]{\varepsilon^{\mathsf{W}}_{#1}}
\newcommand{\ellmax}{\ell_{\max}}
\newcommand{\dpr}{d_{\pi}}
\newcommand{\Bp}[1]{\matr{B}_{#1}^{\pi}}
\newcommand{\Mpr}{\matr{M}^{\pi}}
\newcommand{\excessP}{\Delta r_{P}}
\newcommand{\excesspr}{\Delta r_{H^\pi}}
\newcommand{\Dmn}{\Gamma_{m,n}}
\newcommand{\Xpr}{E_{\pi}}
\newcommand{\Tht}{\matr{\Theta}}
\newcommand{\dcoef}{d_{\Theta}}
\newcommand{\dprod}{d_{\mathsf{prod}}}
\newcommand{\crows}[2]{c_{\mathsf{samp}}(#1,#2)}
\newcommand{\dsupp}[1]{d_{\mathsf{supp}}(#1)}
\newcommand{\dQsel}{d_{Q,\mathsf{sel}}}
\newcommand{\dHsel}{d_{H,\mathsf{sel}}}
\newcommand{\dstep}[1]{d_{\mathsf{rel},#1}}
\newcommand{\dkernel}[1]{d_{\mathsf{ker},#1}}
\newcommand{\dcod}[1]{\mathsf{cd}_{F,#1}}
\newcommand{\dsamp}{d_{\mathsf{samp}}}
\newcommand{\Nmix}{N_{\mathsf{mix}}}
\newcommand{\Nflag}{N_{\mathsf{flag}}}
\newcommand{\drel}{d_{\mathsf{rel}}}
\newcommand{\Epair}{E_{\mathsf{pair}}}
\newcommand{\omax}{\omega_{\max}}
\newcommand{\unitcost}{t_{\mathsf{unit}}}
\newcommand{\shiftcost}{t_{\mathsf{shift}}}
\newcommand{\Fpair}{\mathbb F_{\mathsf{pair}}}
\newcommand{\excessX}{\Delta d_X}
\newcommand{\excessY}{\Delta d_Y}
\newcommand{\pureE}[1]{\set E_{#1}^{\mathsf{pure}}}
\newcommand{\diagE}[1]{\set E_{#1}^{\mathsf{diag}}}
\newcommand{\resH}[1]{\set H_{#1}}
\newcommand{\dmix}{d_{XY}}
\newcommand{\sx}{\sigma_X}
\newcommand{\sy}{\sigma_Y}
\newcommand{\ddiag}{\Delta d_{\mathsf{diag}}}
\newcommand{\dA}{d_A}
\newcommand{\dB}{d_B}
\newcommand{\dU}{d_U}
\newcommand{\dquot}{d_{\mathsf{quot}}}
\newcommand{\sigL}{\sigma_{\set L}}
\newcommand{\dimg}[1]{d_{#1,\mathsf{im}}}

\title[Generic Rank Additivity for Direct Sums]
{Generic Rank Additivity for Direct Sums of\\ Third-Order Complex Cubical Tensors}
\author{Jianze Li}
\address{School of Science, Sun Yat-sen University, Shenzhen, Guangdong, China}
\email{lijianze@mail.sysu.edu.cn}
\date{\today}
\subjclass[2020]{Primary 14N07; Secondary 15A69, 15A03}
\keywords{Strassen's direct sum conjecture, CP rank, symmetric rank, generic rank, cubic forms, transcendence degree}

\begin{document}

\begin{abstract}
Let $m$ and $n$ be arbitrary positive integers.
For third-order complex cubical tensors, we prove that CP rank
is additive under direct sums on a nonempty Zariski open subset
of the product space
$(\CC^m)^{\otimes 3}\times(\CC^n)^{\otimes 3}$.
For third-order complex symmetric tensors, we prove
that symmetric rank is additive under direct sums on a nonempty
Zariski open subset of the product space
$\Sym^3(\CC^m)\times\Sym^3(\CC^n)$. 
\end{abstract}
\maketitle

\section{Introduction}\label{sec:introduction}

\subsection{Tensor ranks and direct sums} 
Let $\set A_1,\set A_2,\set A_3$ be finite-dimensional vector spaces over $\CC$. 
A third-order tensor $\tens T\in\set A_1\otimes\set A_2 \otimes\set A_3$ is \emph{cubical} if its three mode dimensions
are equal \cite[Section~2.2]{kolda2009tensor}. After choosing bases,
we identify the space of cubical tensors of side length $m$ with
$(\CC^m)^{\otimes 3}$. 
A \emph{simple tensor}
is a nonzero product $\vect a_1\otimes\vect a_2\otimes\vect a_3$ with
$\vect a_j\in\set A_j$ \cite[Section~2, p.~109]{buczynski2020additivity}.
Decomposition into simple tensors goes back to Hitchcock
\cite{hitchcock1927expression}. The \emph{canonical polyadic (CP) rank}
of $\tens T$ \cite[Section~3.1]{kolda2009tensor} is defined by
\begin{equation}\label{eq:cp-rank}
 \rk(\tens{T})\eqdef
 \min\left\{\ell\ \middle|\ \tens{T}=\sum_{i=1}^\ell
 \vect{a}_{1,i}\otimes\vect{a}_{2,i}\otimes\vect{a}_{3,i},\   \vect{a}_{j,i}\in\set{A}_j\ (j=1,2,3)\right\}.
\end{equation}
Here, $\ell$ ranges over the nonnegative integers, and the empty sum
represents zero. 
We call a decomposition attaining the minimum a \emph{shortest decomposition}, or a \emph{rank decomposition}.

Let $\set B_1,\set B_2,\set B_3$ be finite-dimensional vector spaces over $\CC$.  
For $\tens{T}_1\in\bigotimes_{j=1}^3\set{A}_j$ and
$\tens{T}_2\in\bigotimes_{j=1}^3\set{B}_j$, the natural inclusions
of $\set A_j$ and $\set B_j$ into $\set A_j\oplus\set B_j$ identify
both tensors with elements of $\bigotimes_{j=1}^3(\set{A}_j\oplus\set{B}_j)$.
Their sum in this space is their \emph{direct sum}
$\tens{T}_1\oplus\tens{T}_2$ \cite[Section~3]{buczynski2020additivity}.
We call the blocks involving only the $\set A_j$ or only the $\set B_j$
the \emph{diagonal blocks}.
The remaining six \emph{mixed blocks} are zero.
Concatenating shortest decompositions in \eqref{eq:cp-rank} gives
\begin{equation}\label{eq:subcp}
 \rk(\tens{T}_1\oplus\tens{T}_2)\le \rk(\tens{T}_1)+\rk(\tens{T}_2).
\end{equation} 
Let $\set A_i^*$ denote the dual of $\set A_i$~\cite[Section~3F]{axler2024linear}.
For $\{i,j,k\}=\{1,2,3\}$, the \emph{mode-$i$ flattening} is the
matrix of the following contraction map
\cite[Sections~2.4--2.5]{kolda2009tensor}
\[
 \mathsf{Flat}_i(\tens T):\set A_j^*\otimes\set A_k^*\longrightarrow\set A_i,
 \ \ 
 \alpha\otimes\beta\longmapsto\tens T(\alpha,\beta).
\]
Here, $\tens T(\alpha,\beta)$ denotes the contraction of $\tens T$
with $\alpha$ in mode $j$ and $\beta$ in mode $k$. 
The transpose of $\mathsf{Flat}_i(\tens T)$ contracts $\tens T$
with a linear form in mode $i$ alone. For $i=3$, the resulting
matrix is a \emph{third-mode slice}. All such matrices form the \emph{third-mode
slice space} \cite[Section~2.4]{buczynski2020additivity}.
Since simple tensors have flattening rank one, subadditivity of matrix
rank gives $\rank\mathsf{Flat}_i(\tens T)\le\rk(\tens T)$. Flattening ranks
are additive because each flattening of a direct sum is block diagonal
up to column permutation and extra zero columns.

For a vector space $\set{A}$, a tensor in $\set{A}^{\otimes 3}$ is \emph{symmetric}
if it is invariant under every permutation of its modes. We write
$\Sym^3(\set{A})$ for the space of such tensors. The \emph{symmetrized
product} is the average of the tensor product over these permutations
\cite[Section~3]{comon2008symmetric}. In particular, we write
$\vect{a}\vect{b}\eqdef
(\vect{a}\otimes\vect{b}+\vect{b}\otimes\vect{a})/2$.
For $\tens S\in\Sym^3(\set A)$, we define the \emph{symmetric rank}
\cite[Section~4.1]{comon2008symmetric} by
\begin{equation}\label{eq:symmetric-rank}
 s(\tens{S})\eqdef\min\left\{\ell\ \middle|\
\tens{S}=\sum_{i=1}^{\ell}\vect{a}_i^{\otimes3},\   \vect{a}_i\in\set{A}\right\}.
\end{equation}
Every cube is a simple tensor when its factor is nonzero, so
$\rk(\tens S)\le s(\tens S)$. We identify $\tens S$ with the
\emph{cubic form} on $\set A^*$ given by
$\alpha\mapsto\langle\tens S,\alpha^{\otimes3}\rangle$.
For a cube, we have $\langle\vect a^{\otimes3},\alpha^{\otimes3}\rangle=\alpha(\vect a)^3$.
Under this identification, \eqref{eq:symmetric-rank} is the
\emph{Waring rank}, the minimum number of cubes of linear forms
whose sum is the given cubic \cite[Sections~3--4]{comon2008symmetric}.
Any scalar coefficient can be absorbed into a linear form over $\CC$.
For $\tens{S}_1\in\Sym^3(\set{A})$ and $\tens{S}_2\in\Sym^3(\set{B})$,
the direct sum belongs to $\Sym^3(\set{A}\oplus\set{B})$ and
corresponds to the sum of two cubics in disjoint sets of variables.
Concatenating shortest decompositions in \eqref{eq:symmetric-rank} gives
\begin{equation}\label{eq:subsym}
 s(\tens{S}_1\oplus\tens{S}_2)\le s(\tens{S}_1)+s(\tens{S}_2).
\end{equation}

\subsection{Strassen's direct sum conjecture}\label{sub:direct-sum}

In 1973, Strassen \cite[Conjecture~3]{strassen1973division}
asked whether equality in \eqref{eq:subcp} holds for every pair of
tensors. In terms of bilinear algorithms, the question is whether
computing two maps in disjoint variables together requires as many
products of linear forms, one from each input group, as computing
them separately \cite[pp.~363--364]{shitov2019directsum}.
The proposed equality is known as
\emph{Strassen's direct sum conjecture}.
Feig and
Winograd \cite{feig1981direct} studied the stronger question of whether
every optimal bilinear algorithm for the direct sum computes the
two systems separately. In tensor terms, this asks whether every
shortest decomposition of the direct sum \emph{splits} into shortest
decompositions of the two summands \cite[p.~364]{shitov2019directsum}.
Feig and Winograd \cite{feig1984directsum} also studied the
structure of optimal algorithms for direct sums.
Ja'Ja' and Takche \cite[Corollary~4]{jaja1986validity} proved additivity when one
summand has a mode of dimension two. This also covers dimension one
by extension by zero and projection back to the original space.
Buczy\'nski, Postinghel,
and Rupniewski \cite[Theorem~1.1]{buczynski2020additivity} showed that it suffices
for one summand to have two modes of dimension at most three or to
have CP rank at most six. Rupniewski \cite[Theorem~1.0.3(iii)]{rupniewski2024additivity}
proved additivity when both CP ranks are at most seven.
More recently, Li \cite[Corollary~3.4]{li2026strassengaps} proved that
it suffices for one summand to have CP rank at most eight.
Other criteria concern the structure of the summands. For example,
if the same mode flattening attains the CP rank of each summand,
additivity follows from the block diagonal form of the direct sum
flattening, a special case of \cite[Proposition~4]{casarotti2018comon}.
A single cubical Hankel
summand also suffices \cite[Theorem~2.1]{li2026hankeladditivity}.\footnote{The
entries of a Hankel tensor depend only on the sum of their indices.}
In general, however, Shitov
\cite[Theorem~4]{shitov2019directsum} constructed counterexamples
over every infinite field. Over $\CC$, Borovik et al.\ \cite[Theorem~1.2 and Sections~3--5]{borovik2025construction}
revisit Shitov's construction and give an alternative argument for
Claim~6 of \cite{shitov2019directsum}.

For symmetric tensors, the direct sum problem concerns the additivity
of Waring rank. Carlini, Catalisano, and Chiantini
\cite[p.~3150]{carlini2015symmetricstrassen} formulated the
\emph{symmetric Strassen conjecture} for two nonzero forms of the same
degree $d\ge2$ in disjoint sets of variables. It asserts that the Waring
rank of their sum equals the sum of their Waring ranks. For two cubic
forms, this is equality in \eqref{eq:subsym}. The formulation for
several forms is given in \cite[Conjecture~1]{carlini2017waringloci}.
The conjecture has been established for several families of forms,
including sums of pairwise coprime monomials
\cite[Theorem~3.2]{carlini2012monomials}, pairs of binary forms,
and pairs consisting of a pure power and an arbitrary form
\cite[Theorem~1.1]{carlini2015symmetricstrassen}.
The conjecture also holds for sums of forms of the same degree in
disjoint sets of variables, each either a monomial or a form in at
most two variables \cite[Theorem~6.1]{carlini2018ecomputability}.
For certain families
of forms of degree $d\ge3$, every shortest Waring decomposition of
the sum splits into shortest Waring decompositions of the summands
\cite[Lemma~4.3 and Theorem~4.6]{carlini2017waringloci}.
For a cubic, contraction with a linear form gives one third of
the corresponding directional derivative. Since this map is the
transpose of the flattening, the flattening rank equals the dimension
of the span of the first derivatives, hence the number of
\emph{essential variables} \cite[Proposition~10]{carlini2006variables}.\footnote{This
is the least number of variables needed to express the cubic after an
invertible linear change of coordinates.}
Following \cite[Section~1]{li2026strassengaps}, we call the symmetric
rank minus the flattening rank the \emph{symmetric rank excess}.
Teitler's derivative criterion \cite[Theorem~1.9]{teitler2015sufficient}
implies additivity when both excesses vanish. Carlini, Catalisano, and
Chiantini \cite[Corollary~3.2]{carlini2015symmetricstrassen} proved that
one zero excess suffices. Li \cite[Theorem~3.8(ii)]{li2026strassengaps}
proved additivity when the smaller excess is at most four and the
larger at most five. 
In a preprint on the unrestricted problem, Shitov
\cite[Theorem~3.9]{shitov2023higher} reports pairs of cubic forms satisfying
\[
 s(\tens{S}_1\oplus\tens{S}_2)
 <\rk(\tens{S}_1)+\rk(\tens{S}_2)
 \le s(\tens{S}_1)+s(\tens{S}_2).
\]

\subsection{The generic direct sum problem}\label{sub:generic} 

A property holds for a \emph{general} tensor if it holds on a nonempty
\emph{Zariski open subset} of the tensor space, the complement of a
proper common zero set of polynomials. If the rank is constant there,
its value is the \emph{generic rank} \cite[Section~1]{blekherman2015maximum}.
For symmetric rank, see also \cite[Section~6]{comon2008symmetric}.
For a \emph{general pair}, we use the same convention in the product
of the two tensor spaces. 
Strassen \cite{strassen1983generic} studied the rank and optimal
computation of generic tensors. More recently, in their study of
tensor subrank, Derksen, Makam, and Zuiddam
\cite[Section~6]{derksen2024subrank} raised the question of how
additivity under direct sums is related to the generic values of
tensor parameters. 
For positive integers $m$ and $n$, we consider the spaces
$(\CC^m)^{\otimes3}$ and $(\CC^n)^{\otimes3}$ in the CP case and
their symmetric subspaces in the symmetric case. This leads to the
following questions about equality in \eqref{eq:subcp} and \eqref{eq:subsym}.
\begin{equation}\label{eq:generic-additivity}
 \begin{gathered}
 \text{\itshape For arbitrary $m,n\ge1$, does equality hold in
 \eqref{eq:subcp} for a general pair of tensors}\\
 \text{\itshape and in \eqref{eq:subsym} for a general pair of
 symmetric tensors?}
 \end{gathered}
\end{equation}

Since every direct sum lies in the proper linear subspace where
all mixed blocks vanish, the generic rank in the ambient space
alone does not answer this question. For example, a general tensor in
$(\CC^3)^{\otimes3}$ has CP rank five
\cite[Eq.~(5.4) with $p=1$]{friedland2012generic}.
Thus \eqref{eq:subcp} bounds the rank of a direct sum of two such
tensors by ten, whereas the generic CP rank in $(\CC^6)^{\otimes3}$
is fourteen \cite[Corollary~4.5]{lickteig1985typical}.
For symmetric rank, Teitler \cite[Corollary~1.10]{teitler2015sufficient}
proved that equality holds in \eqref{eq:subsym} and that every
shortest Waring decomposition of the sum splits, provided that
each cubic is general among cubics of Waring rank at most the
number of variables in its own block.
To the best of our knowledge, both
generic additivity problems in \eqref{eq:generic-additivity}
remained open for arbitrary dimensions.

\subsection{Main results}\label{sub:main}

For each positive integer $n$, let $R_n$ denote the generic CP rank
in $(\CC^n)^{\otimes3}$ and $W_n$ the generic symmetric rank in
$\Sym^3(\CC^n)$. For $n\ge2$, the CP rank formula follows from
\cite[Corollary~4.5]{lickteig1985typical} when $n\ne3$ and from
\cite[Eq.~(5.4) with $p=1$]{friedland2012generic} when $n=3$.
The symmetric rank formula is the cubic case of the
Alexander--Hirschowitz theorem
\cite[Theorems~1 and~2(ii)]{alexander1995polynomial}.
For the exceptional case of seven general double points in
$\mathbb P^4$, see \cite[Theorem~1]{chandler2002cubics}.
The rank formula is also stated in
\cite[Theorem~7.1]{comon2008symmetric}.
\par\smallskip\noindent
\begin{minipage}[c]{0.445\linewidth}
\begin{equation}\label{eq:maincp}
 R_n=
 \begin{cases}
  5, & n=3,\\[2pt]
  \ceil{\dfrac{n^3}{3n-2}}, & n\ne3,
 \end{cases}
\end{equation}
\end{minipage}\hfill
\begin{minipage}[c]{0.525\linewidth}
\begin{equation}\label{eq:mainw}
 W_n=
 \begin{cases}
  8, & n=5,\\[2pt]
  \ceil{\dfrac{(n+1)(n+2)}{6}}, & n\ne5.
 \end{cases}
\end{equation}
\end{minipage}

We first answer the CP rank question in \eqref{eq:generic-additivity}
for cubical tensors of arbitrary side lengths $m$ and $n$.

\begin{theorem}[Generic additivity of CP rank]\label{thm:cp}
Let $m$ and $n$ be positive integers, and let $R_m$ and $R_n$
be the generic CP ranks given by \eqref{eq:maincp}.
Then there exists a nonempty Zariski open subset of
$(\CC^m)^{\otimes3}\times(\CC^n)^{\otimes3}$ on which every pair
$(\tens{T}_1,\tens{T}_2)$ satisfies
\begin{equation}\label{eq:generic-cp}
 \rk(\tens{T}_1\oplus\tens{T}_2)
 =\rk(\tens{T}_1)+\rk(\tens{T}_2)=R_m+R_n.
\end{equation}
\end{theorem}

We next answer the symmetric rank question in
\eqref{eq:generic-additivity} for third-order symmetric tensors
of arbitrary dimensions $m$ and $n$. 

\begin{theorem}[Generic additivity of symmetric rank]\label{thm:waring}
Let $m$ and $n$ be positive integers, and let $W_m$ and $W_n$
be the generic symmetric ranks given by \eqref{eq:mainw}.
Then there exists a nonempty Zariski open subset of
$\Sym^3(\CC^m)\times\Sym^3(\CC^n)$ on which every pair
$(\tens{S}_1,\tens{S}_2)$ satisfies
\begin{equation}\label{eq:generic-sym}
 s(\tens{S}_1\oplus\tens{S}_2)
 =s(\tens{S}_1)+s(\tens{S}_2)=W_m+W_n.
\end{equation}
\end{theorem}

The paper is organized as follows.
In \cref{sec:common}, we develop the parameter counts and linear
algebra used in both proofs. For CP rank, \cref{sec:proj,sec:base}
give lower and upper bounds on the cost of the projected factors,
respectively, and settle the case where one side length is at least
twice the other. For the remaining cases, \cref{sec:coeff} studies
relations common to the two mixed blocks, and \cref{sec:compare}
compares the bounds to prove \cref{thm:cp}.
For symmetric rank, \cref{sec:setup} analyzes the two mixed bidegrees,
and \cref{sec:polar} uses an extremal quotient to prove \cref{thm:waring}.
In \cref{sec:outlook}, we summarize the implications of our results
for Strassen's direct sum conjecture and its symmetric variant. 

\section{Parameter counts, generic ranks and common lemmas}\label{sec:common}

\subsection{Counting independent parameters}\label{sub:parameters}

Unless otherwise indicated, all vector spaces are finite-dimensional over $\CC$.
We write $\rank\matr Z$, $\im\matr Z$, $\Ker\matr Z$ and $\Row\matr Z$
for the rank, column space, kernel and row space of $\matr Z$, respectively.
We use $\mathsf T$ for transpose without conjugation and identify rows
with their transposes when discussing kernels. In $\matr Z_{\idx}$ and
$\matr A_{j,\idx}$, the index set $\idx$ selects columns in their original order.

\smallskip
\noindent\textit{Parameters and conditioning.}
Starting from $\overline{\mathbb Q}$, we adjoin finitely many complex
numbers and take algebraic closures in $\CC$ at each step
\cite[Tags~09GP and~09GK]{stacksProject}. The resulting fields are countable.
A tuple is \emph{known} over $\basefield$ if its entries lie in
$\basefield$ and \emph{general} over $\basefield$ if they are
algebraically independent over it \cite[Tag~030E]{stacksProject}.
Tuples are \emph{jointly general} if their concatenation is general.
For symmetric tensors, we use a known basis.

A maximal algebraically independent subtuple of $\vect u$ over $\basefield$
is a \emph{transcendence basis} of $\basefield(\vect u)/\basefield$.
Its size is the \emph{transcendence degree} \cite[Tags~030F and~030G]{stacksProject}.
For finite data $D$, we define the \emph{cost} and \emph{conditional cost}
of $\vect u$ over any subfield $\basefield\subseteq\CC$ by
\begin{equation}\label{eq:parameter-count}
 \nu_{\basefield}(\vect u)\eqdef\operatorname{\mathsf{trdeg}}_{\basefield}\basefield(\vect u),\ \ 
 \nu_{\basefield}(\vect u\mid D)\eqdef\nu_{\basefield(D)}(\vect u).
\end{equation}
For a related parameter count, see \cite[Section~3, p.~372]{shitov2019directsum}.
Algebraic extensions of the base field preserve cost, and further
conditioning cannot increase it. Additivity of transcendence degree
in towers \cite[Tag~030H]{stacksProject} gives the \emph{chain rule}
\begin{equation}\label{eq:cost}
 \nu_{\basefield}(\vect{u},\vect{v}\mid D)
 =\nu_{\basefield}(\vect{u}\mid D)+\nu_{\basefield}(\vect{v}\mid D,\vect{u})
 =\nu_{\basefield}(\vect{v}\mid D)+\nu_{\basefield}(\vect{u}\mid D,\vect{v}).
\end{equation}

A subspace is \emph{known} over $\basefield$ if it has a basis with
entries in $\basefield$. We represent a $d$-dimensional subspace
$\set U\subseteq\CC^{d_{\mathsf{amb}}}$ by a basis matrix with $d$
independent rows normalized to the identity. The remaining entries give
$\nu_{\basefield}(\set U)\le d(d_{\mathsf{amb}}-d)$.
Changing the normalized rows preserves cost because the coordinate
changes are rational in both directions \cite[Tag~089R]{stacksProject}.

A vector is \emph{general in a known subspace} if its coordinates in a
known basis are general over $\basefield$. Its cost is the dimension
of the subspace. For several vectors, we take all coordinates together.
Generality over $D$ means generality over $\overline{\basefield(D)}$
in $\CC$. Such choices exist since $\CC$ has infinite transcendence
degree over every countable subfield.

For a consistent system, elimination over the field generated by
the matrix and right-hand side leaves $N-\rank\matr Z$ free
parameters by rank--nullity \cite[Section~3B]{axler2024linear}. Thus
\begin{equation}\label{eq:linear-cost}
 \matr Z\in\CC^{d\times N},\ \matr Z\vect u=\vect b
 \ \Longrightarrow\ 
 \nu_{\basefield}(\vect u\mid\matr Z,\vect b)\le N-\rank\matr Z .
\end{equation}

\begin{lemma}[Reduction to a jointly general pair]\label{lem:generic-pair}
Let $\basefield\subseteq\CC$ be a countable subfield. Identify the
product of the two input spaces with $\set X=\CC^d$ using standard
tensor coordinates in the CP case and bases defined over $\basefield$
in the symmetric case. Let $\rho$ denote CP rank in the first case
and symmetric rank in the second. Then the map
\[
 (\tens T_1,\tens T_2)\longmapsto
 \big(\rho(\tens T_1),\rho(\tens T_2),\rho(\tens T_1\oplus\tens T_2)\big)
\]
is constant on the set of jointly general pairs
$\set G\eqdef\{\vect x\in\set X:\nu_{\basefield}(\vect x)=d\}$
and takes the same value on a nonempty Zariski open subset of $\set X$.
The same conclusion holds for a single input.
\end{lemma}

\begin{proof}
Two finite tuples with the same polynomial relations over $\basefield$
induce an isomorphism of the fields they generate. Since both fields
are countable, matching transcendence bases and passing to algebraic
closures extends this isomorphism to an automorphism of $\CC$
\cite[Tag~09GV]{stacksProject}. Consequently, for $\vect x,\vect y\in\set G$,
we have
\[
 \basefield(\vect x)\xrightarrow[\vect x\mapsto\vect y]{\sim}\basefield(\vect y)
 \ \Longrightarrow\ 
 \exists\,\sigma\in\operatorname{Aut}(\CC/\basefield)
 \ \text{such that}\ \sigma(\vect x)=\vect y .
\]
Such automorphisms preserve all three ranks.

Let $\set F$ be the fiber containing $\set G$. For each of the three
tensors, the locus where $\rho\le k$ is the projection of the solution
set of polynomial equations for a decomposition with $k$ summands,
allowing zero terms. These loci are constructible by Chevalley's
theorem \cite[Tags~053X and~054K]{stacksProject}, and so is $\set F$
by taking differences and intersections.
For any $\vect x\in\set G$, the infinitude of $\basefield$ gives
\[
 \vect x+\basefield^d\subseteq\set G\subseteq\set F
 \ \Longrightarrow\ 
 \overline{\set F}^{\,\mathrm{Zar}}=\set X .
\]
Since $\set F$ is dense and constructible in the irreducible space
$\set X$, it contains a nonempty Zariski open subset
\cite[Tag~053Z]{stacksProject}.
\end{proof}

\smallskip
\noindent\hypertarget{arg:parameter-derivatives}{\textit{Differentiating parameters.}}
A \emph{derivation} over $\basefield$ is a $\basefield$-linear self-map
$\partial$ of an extension field satisfying
$\partial(uv)=u\partial v+v\partial u$ \cite[Tag~00RN]{stacksProject}.
In characteristic zero, a finitely generated extension is finite and
separable over the rational function field of a transcendence basis.
Each partial derivative with respect to this basis therefore extends
uniquely to the whole field \cite[Theorem~1.5]{conradseparability}.
If selected entries of a row form part of this basis, the corresponding
derivative rows are independent because their restrictions to those
entries form the identity matrix.

\smallskip
\noindent\textit{Successive column spaces.}
Let $\ell\ge1$ and let $\set D\subseteq\bigoplus_{i=1}^{\ell}\set U_i$
be a subspace. We regard its components as ordered columns and define
the $i$th \emph{successive column space} by
\[
 \set D_i\eqdef
 \{\vect u_i:(\vect u_1,\ldots,\vect u_\ell)\in\set D,\,
 \vect u_1=\cdots=\vect u_{i-1}=0\}.
\]

\Needspace{10\baselineskip}
\begin{lemma}[Column elimination]\label{lem:columns}
The successive column spaces of $\set D$ satisfy
\begin{equation}\label{eq:successive-spaces}
 \sum_{i=1}^{\ell}\Dim\set D_i=\Dim\set D.
\end{equation}
Let $\set W,\set V_1,\ldots,\set V_\ell$ be vector spaces and let
$\mathsf L_i\colon\set W\otimes\set U_i\to\set V_i$ be linear for
$1\le i\le\ell$. Then we have
\begin{equation}\label{eq:successive}
 \Dim\big((\bigoplus_i\mathsf L_i)(\set W\otimes\set D)\big)
 \ge\sum_i\Dim\big(\mathsf L_i(\set W\otimes\set D_i)\big).
\end{equation}
\end{lemma}
\begin{proof}
Once the first $i-1$ columns vanish, projection onto column $i$
has image $\set D_i$. Setting this column to zero reduces the
dimension by $\Dim\set D_i$, so summing over $i$ gives
\eqref{eq:successive-spaces}. 
By definition, every $\vect u_i\in\set D_i$ lifts to a tuple in
$\set D$ whose earlier columns vanish. For every $\vect w\in\set W$, this gives
\[
 \vect u_j=0\ (j<i)
 \   \Longrightarrow\   \mathsf L_j(\vect w\otimes\vect u_j)=0\ (j<i).
\]
The $i$th successive space of the image thus contains
$\mathsf L_i(\set W\otimes\set D_i)$ by linearity. Applying
\eqref{eq:successive-spaces} to the image proves \eqref{eq:successive}.
\end{proof}

\smallskip
\noindent\textit{Independent copies.}
The smallest subspace known over $\basefield$ containing $\vect v$
is the intersection of all known hyperplanes through $\vect v$.
In coordinates, we define this subspace by
\begin{equation}\label{eq:hull}
 \hull{\basefield}{\vect v}\eqdef
 \bigcap_{\substack{\vect a\ \mathrm{known}\\\vect a^{\mathsf T}\vect v=0}}
       \Ker\vect a^{\mathsf T}.
\end{equation}
For every linear map $\mathsf L$ known over $\basefield$, we have
\begin{equation}\label{eq:hull-image}
 \mathsf L\big(\hull{\basefield}{\vect v}\big)
   =\hull{\basefield}{\mathsf L\vect v}.
\end{equation}
The left side is known over $\basefield$ and contains $\mathsf L\vect v$.
Conversely, the inverse image of the right side is known over
$\basefield$ and contains $\vect v$. Both inclusions follow from
minimality in \eqref{eq:hull}.

A \emph{copy} of $\vect z$ satisfies exactly the same polynomial
relations over $\basefield$. Copies are \emph{independent} if
their joint cost equals the sum of their costs.

\Needspace{6\baselineskip}
\begin{lemma}[Simultaneous sampling]\label{lem:selection}
Let $\basefield$ be countable and algebraically closed and let
$\vect z\in\CC^d$. For each polynomial map $f$ over $\basefield$
from $\CC^d$ to a finite-dimensional coordinate space,
we set $\set Q_f\eqdef\hull{\basefield}{f(\vect z)}$.
For each $\ell\ge1$, there exist independent copies
$\vect z_1,\ldots,\vect z_\ell$, with
$\vect z_1=\vect z$, permutable by automorphisms over $\basefield$,
such that, simultaneously for all such $f$, every sublist of at most $\Dim\set Q_f$ images under $f$
is linearly independent. If $f$ is defined over a subfield $\mathbb K_0$ of $\basefield$, then
\begin{equation}\label{eq:sample}
 \ell\ge\Dim\set Q_f
 \   \Longrightarrow\   \nu_{\mathbb K_0}(\set Q_f)
 \le\nu_{\mathbb K_0}(\vect z_1,\ldots,\vect z_\ell)-\ell\nu_{\basefield}(\vect z).
\end{equation}
\end{lemma}

\begin{proof}
Set $A\eqdef\basefield[\vect z]$. Since $\basefield$ is algebraically
closed, $A^{\otimes_{\basefield}\ell}$ is an integral domain
\cite[Tag~05P3]{stacksProject}. To embed its fraction field into
$\CC$ fixing the first factor, we send a transcendence basis
over $\basefield(\vect z)$ to an algebraically independent tuple
over this countable field and extend the embedding algebraically
\cite[Tag~09GU]{stacksProject}.
For $a\in A$, write $a^{(j)}$ for its image in the $j$th factor
and set $\vect z_j\eqdef\vect z^{(j)}$, so $\vect z_1=\vect z$.
For a transcendence basis $\vect t$ chosen among the entries of
$\vect z$, we have
\[
 \basefield[\vect t]^{\otimes_{\basefield}\ell}
 \hookrightarrow A^{\otimes_{\basefield}\ell}
 \ \Longrightarrow\ 
 \ell\nu_{\basefield}(\vect z)
 \le\nu_{\basefield}(\vect z_1,\ldots,\vect z_\ell)
 \le\sum_{j=1}^\ell\nu_{\basefield}(\vect z_j)
 =\ell\nu_{\basefield}(\vect z).
\]
Permutations of the factors extend to automorphisms of $\CC$
as in the proof of \cref{lem:generic-pair}.

Set $r=\Dim\set Q_f$ and write $f(\vect z)=(a_1,\ldots,a_r)$
in a known basis of $\set Q_f$. By \eqref{eq:hull}, the coordinates
$a_1,\ldots,a_r$ are linearly independent over $\basefield$.
For $1\le k\le\min\{r,\ell\}$, we have
\[
 \det[a_i^{(j)}]_{i,j=1}^k
 =\sum_{\sigma\in\mathfrak S_k}\operatorname{sgn}(\sigma)
 a_{\sigma(1)}\otimes\cdots\otimes a_{\sigma(k)}
 \otimes1^{\otimes(\ell-k)}\ne0,
\]
since $a_1,\ldots,a_r$ extend to a $\basefield$-basis of $A$.
The permutations give distinct basis tensors in the first $k$
factors, and tensoring with the remaining units preserves linear
independence.
Permuting the factors gives the assertion for every sublist,
and the same embedding works simultaneously for all $f$. 
If $\ell\ge r$ and $f$ is defined over $\mathbb K_0$, then
\[
 \set Q_f=\spa{f(\vect z_j):1\le j\le\ell}
 \ \Longrightarrow\ 
 \mathbb K_0(\set Q_f)\subseteq
 \basefield\cap\mathbb K_0(\vect z_1,\ldots,\vect z_\ell).
\]
Conditioning on $\basefield$ can only lower the cost remaining
after $\set Q_f$ is specified. Thus \eqref{eq:cost} and independence
give \eqref{eq:sample}.
\end{proof}

We also use the following joint version of \eqref{eq:sample}.
Let $\mathbb K_0\subseteq\basefield$, and let $\vect y$ collect data
known over $\basefield$ and determined over $\mathbb K_0$ by the same
copies, up to algebraic extension. Then
\begin{equation}\label{eq:joint-sample}
 \nu_{\mathbb K_0}(\vect y)
 \le \nu_{\mathbb K_0}(\vect z_1,\ldots,\vect z_\ell)
          -\ell\nu_{\basefield}(\vect z).
\end{equation}
Indeed, $\nu_{\mathbb K_0}(\vect y\mid\vect z_1,\ldots,\vect z_\ell)=0$,
so the same argument applies by \eqref{eq:cost}. Earlier data known
over $\basefield$ may first be adjoined to $\mathbb K_0$.

\subsection{The ranks of the summands}\label{sub:single-ranks}

Each flattening of $\sum_{i=1}^n\vect e_i^{\otimes3}$ has a
nonzero minor of order $n$. Thus, for general $\tens T\in(\CC^n)^{\otimes3}$
and $\tens S\in\Sym^3(\CC^n)$, we have
\begin{equation}\label{eq:generic-flats}
 \rank\mathsf{Flat}_i(\tens T)=\rank\mathsf{Flat}_i(\tens S)=n
 \ \  (1\le i\le3).
\end{equation}
Both generic ranks are one for $n=1$. For \eqref{eq:maincp} with
$n\ge2$, see \cite[Corollary~4.5]{lickteig1985typical} for $n\ne3$
and \cite[Eq.~(5.4) with $p=1$]{friedland2012generic} for $R_3=5$.

For $j\ge1$, let $\Sym^j(\set A)$ denote the space of symmetric
tensors in $\set A^{\otimes j}$.
We set $\dcub{n}\eqdef\Dim\Sym^3(\CC^n)$.
Counting quadratic and cubic monomials, we obtain
\begin{equation}\label{eq:powerdim}
 \Dim\Sym^2(\CC^n)=\binom{n+1}2,\ \ 
 \dcub{n}=\binom{n+2}3 .
\end{equation}
The symmetric rank formula \eqref{eq:mainw} is given in
\cite[Theorem~7.1]{comon2008symmetric}. For the exceptional
interpolation problem at $n=5$, see \cite[Theorem~1]{chandler2002cubics},
and for the formulation in terms of secant varieties, see
\cite[Theorems~1.1--1.2]{brambilla2008alexander}.

\subsection{Products and their supports}\label{sub:common-tools}

We identify $\vect a\vect b^{\mathsf T}$ with $\vect a\otimes\vect b$
\cite[Section~2.1]{kolda2009tensor}.
After discarding zero products, the spans of the first and second
factors are the two \emph{supports} of the list. As sums of column
and row spaces, respectively, they depend only on the product span.
We use $[\vect u_i]_{i\in\idx}$ for the matrix with the indicated
columns and $[\matr A;\matr B]$ for vertical concatenation.
A \emph{column basis} is a basis of the column space chosen from
the given columns \cite[Section~2B]{axler2024linear}.

\begin{lemma}[Reduction to a column basis]\label{lem:column-basis}
Suppose that the columns indexed by $\idx$ form a column basis of
$\matr Z$, and write $\matr Z=\matr Z_{\idx}\matr D$.
For every matrix $\matr W$ with the same number of columns as
$\matr Z$, we have
\begin{equation}\label{eq:collect-columns}
 \matr Z\matr W^{\mathsf T}
   =\matr Z_{\idx}(\matr W\matr D^{\mathsf T})^{\mathsf T}.
\end{equation}
When the columns of $\matr Z$ are simple products, this gives a
decomposition with at most $\rank\matr Z$ terms
\cite[Lemma~2.9]{buczynski2020additivity}. If $\matr Z$ is a vertical
stack of several blocks, the same new third factors work in every block.
\end{lemma}

\begin{proof}
Substituting $\matr Z=\matr Z_{\idx}\matr D$ gives \eqref{eq:collect-columns}.
Its column expansion uses the same $\rank\matr Z$ columns of
$\matr W\matr D^{\mathsf T}$ in every row block.
\end{proof}

\section{Mixed columns and recovery of the two inputs}\label{sec:proj}

To prove \cref{thm:cp}, we assume $m\le n$ and set
$\basefield\eqdef\overline{\mathbb Q}$. By \cref{lem:generic-pair}, it
suffices to consider a jointly general pair $(\tens T_1,\tens T_2)$ over $\basefield$.
For $j=1,2,3$, we call $\set A_j\eqdef\CC^m$ and $\set B_j\eqdef\CC^n$
the small and large factors, respectively.
For a nonzero simple tensor in $(\CC^d)^{\otimes3}$, normalizing one
nonzero entry in each of the first two factors gives a cost of at most
$(d-1)+(d-1)+d=3d-2$.
For $d\ge1$ and $R_d$ as in \eqref{eq:maincp}, we define the
\emph{parameter excess} and the largest length compatible with
nonadditivity by
\begin{equation}\label{eq:cpdata}
 \ecp{d}\eqdef(3d-2)R_d-d^3,\ \ 
 \ellmax\eqdef R_m+R_n-1 .
\end{equation}

\subsection{A hypothetical shorter decomposition}\label{sub:decomp}

If equality in \eqref{eq:subcp} fails, then \eqref{eq:maincp}
and \eqref{eq:cpdata} imply that a shortest decomposition of
$\tens{T}_1\oplus\tens{T}_2$ has length $\ell\le\ellmax$.
With $\vect{a}_{j,i}\in\set{A}_j$
and $\vect{b}_{j,i}\in\set{B}_j$, we write
\begin{equation}\label{eq:decomp}
 \tens{T}_1\oplus\tens{T}_2=\sum_{i=1}^{\ell}
 (\vect{a}_{1,i}+\vect{b}_{1,i})\otimes
 (\vect{a}_{2,i}+\vect{b}_{2,i})\otimes
 (\vect{a}_{3,i}+\vect{b}_{3,i}).
\end{equation}
We define the factor matrices by
\begin{equation}\label{eq:factor-matrices}
 \matr{A}_j\eqdef[\vect{a}_{j,i}]_{i=1}^\ell,\ \ 
 \matr{B}_j\eqdef[\vect{b}_{j,i}]_{i=1}^\ell,\ \ 
 \matr{C}_j\eqdef[\matr{A}_j;\matr{B}_j].
\end{equation}
For matrices with the same number of columns, the \emph{Khatri--Rao
product} \cite[Section~2.6]{kolda2009tensor} is defined by
\begin{equation}\label{eq:kr}
 [\vect u_i]_i\odot[\vect v_i]_i\eqdef[\vect u_i\otimes\vect v_i]_i .
\end{equation}
We call a product of columns in distinct modes \emph{pure} if both
factors belong to the same family and \emph{mixed} otherwise.
By \eqref{eq:generic-flats}, \eqref{eq:decomp} and \eqref{eq:factor-matrices}, we have
\begin{equation}\label{eq:mode-rank}
 \left.
 \begin{aligned}
  \im\mathsf{Flat}_j(\tens T_1\oplus\tens T_2)&=\set A_j\oplus\set B_j\\
  \im\mathsf{Flat}_j(\tens T_1\oplus\tens T_2)&\subseteq\im\matr C_j
 \end{aligned}
 \right\}\  \Longrightarrow\  
 \rank\matr C_j=m+n\   (1\le j\le3).
\end{equation}
All six mixed sums in \eqref{eq:decomp} vanish.

\subsection{Eliminating terms by linear maps}\label{sec:shear}

We write $\fl x$ for the greatest integer at most $x$.
For real $x$, we set $\pos{x}\eqdef\max\{x,0\}$ and define
\begin{equation}\label{eq:quadratic}
 P_m(x)\eqdef\max_{i\in\{0,\ldots,m\}}i(x-i) .
\end{equation}
As a maximum of affine functions with nonnegative slopes, $P_m$ is
convex and nondecreasing. Completing the square gives
\[
 i(x-i)=\frac{x^2}{4}-\left(i-\frac{x}{2}\right)^2
 \  \Longrightarrow\  
 \begin{cases}
 P_m(x)\le\pos{x}^2/4 & (x\in\mathbb R),\\
 P_m(x)=\fl{\pos{x}^2/4} & (x\in\mathbb Z,\ x\le2m).
 \end{cases}
\]
The nearest admissible integer to $x/2$ changes only at odd integers,
so $P_m$ is affine between consecutive integers.

We apply substitution in two modes to eliminate disjoint sets of terms.
For background, see
\cite[Proposition~3.1 and Theorem~4.1]{landsberg2017abelian}.
Set $\idx_B\eqdef\{i:\vect b_{1,i}\ne0\}$.

\begin{lemma}[Elimination in two modes]\label{lem:shear}
Suppose that the decomposition \eqref{eq:decomp} has length
$\ell\le\ellmax$. Then $m\ge3$, and there exists a set
$\set J\subseteq\idx_B$ such that the ranks
$r_{j,\set J}\eqdef\rank\matr A_{j,\set J}$ for $j=2,3$ are positive,
$r_{2,\set J}+r_{3,\set J}\le R_m-1$, and
\begin{equation}\label{eq:shear}
 \begin{aligned}
 r_{2,\set J}(2m-2+r_{2,\set J})+3m-2-\ecp m
 &\le r_{3,\set J}\big((r_{2,\set J}-2)m+2-r_{3,\set J}\big)\\
 &\le P_m((r_{2,\set J}-2)m+2),
 \end{aligned}
\end{equation}
with the same inequalities holding when the indices $2$ and $3$
are interchanged.
\end{lemma}

\begin{proof}
We project the first mode of \eqref{eq:decomp} onto $\set B_1$.
For arbitrary linear maps $\mathsf L_j\colon\set A_j\to\set B_j$
$(j=2,3)$, the vanishing mixed sums give
\[
 \tens T_2=\sum_{i\in\idx_B}\vect b_{1,i}\otimes
   (\vect b_{2,i}+\mathsf L_2\vect a_{2,i})\otimes
   (\vect b_{3,i}+\mathsf L_3\vect a_{3,i}).
\]
For disjoint $\set I_2,\set I_3\subseteq\idx_B$ and $j=2,3$, we have
\[
 \rank\matr A_{j,\set I_j}=|\set I_j|
 \   \Longrightarrow\   \exists\,\mathsf L_j\ \ \forall i\in\set I_j,\   \mathsf L_j\vect a_{j,i}=-\vect b_{j,i}.
\]
In a \emph{column matroid}, independence means linear independence
of the indexed columns. Removing overlaps from one set preserves
independence and the union. The two maps thus eliminate all terms
in the union, leaving at least $R_n$ since $\rk(\tens T_2)=R_n$.
Maximizing over disjoint independent sets in the column matroids of
$\matr A_{2,\idx_B}$ and $\matr A_{3,\idx_B}$, we obtain by the
matroid union formula \cite[Theorem~6.10]{goemans2017matroid}
\[
 \max_{\set I_2,\set I_3}(|\set I_2|+|\set I_3|)
 =\min_{\set J\subseteq\idx_B}
  \big(|\idx_B\setminus\set J|+\rank\matr A_{2,\set J}
                   +\rank\matr A_{3,\set J}\big)
 \le|\idx_B|-R_n .
\]
For a minimizing set $\set J$, we obtain
\[
 \left.
 \begin{gathered}
  |\set J|\ge R_n+r_{2,\set J}+r_{3,\set J}\\
  \ell\le\ellmax
 \end{gathered}
 \right\}\  \Longrightarrow\  
 \ell-|\set J|\le R_m-1-r_{2,\set J}-r_{3,\set J}.
\]
If $r_{j,\set J}=0$, only terms outside $\set J$ contribute to $\tens T_1$,
giving $R_m\le\ell-|\set J|\le R_m-1$. Hence we have
\[
 \left.
 \begin{gathered}
  r_{2,\set J}\ge1\\
  r_{3,\set J}\ge1
 \end{gathered}
 \right\}\  \Longrightarrow\  
 R_m\ge1+r_{2,\set J}+r_{3,\set J}\ge3
 \  \Longrightarrow\   m\ge3 .
\]

The terms in $\set J$ contribute to $\tens T_1$ in
$\set A_1\otimes\im\matr A_{2,\set J}\otimes\im\matr A_{3,\set J}$.
Using \eqref{eq:cost}, we count the other terms as before \eqref{eq:cpdata},
the normalized bases of the two column spaces, and the coordinates
of this contribution in those bases. This gives
\[
 m^3\le (3m-2)(R_m-1-r_{2,\set J}-r_{3,\set J})
 +\sum_{j=2}^3r_{j,\set J}(m-r_{j,\set J})+mr_{2,\set J}r_{3,\set J}.
\]
Substituting $(3m-2)R_m=m^3+\ecp m$ from \eqref{eq:cpdata}
and collecting the terms in $r_{3,\set J}$ gives the first
inequality in \eqref{eq:shear}. The second follows by maximizing
over $0\le r_{3,\set J}\le m$ as in \eqref{eq:quadratic}.
The parameter count is symmetric in the two ranks.
\end{proof}

\begin{corollary}[Support dimensions of mixed products]\label{cor:mixed-support}
If the decomposition \eqref{eq:decomp} has length $\ell\le\ellmax$,
then $m\ge6$. For any distinct modes $i,j$, the first and second
supports of the columns of $\matr A_i\odot\matr B_j$ have dimensions
at least $\dsupp m$ and $\dsupp n$, respectively, where
\begin{equation}\label{eq:mixed-support}
 \dsupp d\eqdef
 \begin{cases}5,&d=6,7,\\4,&8\le d\le20,\\3,&d\ge21.\end{cases}
\end{equation}
\end{corollary}

\begin{proof}
Let $\set J$ be as in \cref{lem:shear}. By \eqref{eq:maincp},
$3m-2-\ecp m\ge-1$ for $m\ge3$ and $3m-2-\ecp m\ge1$ for $m\ge4$.
By \eqref{eq:shear} and symmetry, for $j=2,3$, we obtain
\[
 \begin{gathered}
 r_{j,\set J}\le2 \  \Longrightarrow\   1<P_m((r_{j,\set J}-2)m+2)\le P_m(2)=1,\\
 r_{j,\set J}=3 \Longrightarrow 6m+2\le\tfrac{(m+2)^2}4
           \Longleftrightarrow m\ge21,\  
 r_{j,\set J}=4 \Longrightarrow 8m+9\le(m+1)^2
           \Longleftrightarrow m\ge8 .
 \end{gathered}
\]
Thus $r_{j,\set J}\ge3$ for $j=2,3$. If $m\le5$, both ranks must
be at least five, so \cref{lem:shear} and \eqref{eq:maincp} give
\[
 m\le5\   \Longrightarrow\   10\le r_{2,\set J}+r_{3,\set J}\le R_m-1<10 .
\]
Hence $m\ge6$, and the same estimates give
$r_{j,\set J}\ge\dsupp m$ for $j=2,3$ by \eqref{eq:mixed-support}.
Since $\set J\subseteq\idx_B$, we have
\[
 \im\matr A_{2,\set J}\subseteq\spa{\vect a_{2,i}:\vect b_{1,i}\ne0}
 \   \Longrightarrow\   \Dim\spa{\vect a_{2,i}:\vect b_{1,i}\ne0}\ge r_{2,\set J}.
\]
The argument in \cref{lem:shear} does not use the ordering $m\le n$.
Permuting the modes and interchanging the summands therefore give
both support bounds for every pair of distinct modes.
\end{proof}

\subsection{Projections and recovery of the inputs}\label{sub:projection}

Using \eqref{eq:kr} for the pure and mixed blocks in the first two modes, we set
\begin{equation}\label{eq:PM}
 \matr P\eqdef\matr A_1\odot\matr A_2,\   \matr M\eqdef[\matr A_2\odot\matr B_1;\matr A_1\odot\matr B_2],\   \matr H\eqdef[\matr P;\matr M].
\end{equation}
By \cref{lem:column-basis} applied to $\matr P\matr A_3^{\mathsf T}$,
we have $R_m=\rk(\tens T_1)\le\rank\matr P$.

\begin{lemma}[Choice of a shortest decomposition]\label{lem:decomp-choice}
Suppose that $6\le m\le n$ and $\rk(\tens T_1\oplus\tens T_2)=\ell\le\ellmax$.
We can choose a shortest decomposition \eqref{eq:decomp} and order
the modes so that
\begin{equation}\label{eq:choose}
 \rank(\matr C_3\odot\matr A_1)+\rank(\matr C_3\odot\matr A_2)\ge \rank\matr H+\rank\matr P .
\end{equation}
For this choice, let $\ell_{\mathsf{par}}$ be the largest number of
mutually proportional columns of $\matr C_3$ and set
$\gamma_{\mathsf{par}}\eqdef(\ell_{\mathsf{par}}-1)^2$. Then we have
\begin{equation}\label{eq:ambient}
 \nu_{\basefield}(\matr C_1,\matr C_2,\tens T_1,\tens T_2)
 \ge m^3+n^3+2\ell+2+\gamma_{\mathsf{par}} .
\end{equation}
\end{lemma}

\begin{proof}
Among the shortest decompositions, we choose one maximizing the bounded
integer $\nu_{\basefield}(\matr C_1,\matr C_2,\matr C_3)$.
To prove \eqref{eq:choose}, we use \eqref{eq:PM} and the dimension formula
to obtain
\[
 \left.
 \begin{aligned}
  \Row(\matr C_1\odot\matr A_2)+\Row(\matr C_2\odot\matr A_1)&=\Row\matr H\\
  \Row(\matr C_1\odot\matr A_2)\cap\Row(\matr C_2\odot\matr A_1)&\supseteq\Row\matr P
 \end{aligned}
 \right\}\;\Longrightarrow\;
 \begin{gathered}
  \rank\matr H+\rank\matr P\\
  \le\rank(\matr C_1\odot\matr A_2)+\rank(\matr C_2\odot\matr A_1).
 \end{gathered}
\]
The cyclic sum on the right is $\sum_{i\ne j}\rank(\matr C_i\odot\matr A_j)$,
also the cyclic sum on the left of \eqref{eq:choose}. Hence some
ordering satisfies \eqref{eq:choose}. Relabeling the modes of both
inputs and their decomposition simultaneously gives a bijection
between the corresponding sets of shortest decompositions and
preserves the generated field, hence also maximality.

To prove \eqref{eq:ambient}, note that the columns of
$\matr C_1\odot\matr C_2$ are independent, since otherwise
\eqref{eq:collect-columns} would shorten \eqref{eq:decomp}. Thus the
inputs and the first two matrices determine $\matr C_3$.
We count the independent parameters in transformations of the chosen
decomposition that leave the direct sum unchanged. We first show that,
in each mode, sufficiently many columns have both blocks nonzero.
Fix distinct modes $i,j,k$ and let $\set I$ index the
nonzero columns of $\matr A_i$. By \eqref{eq:collect-columns}, we have
$\rank(\matr A_i\odot\matr A_j)\ge R_m$. The restricted product $\matr A_{i,\set I}\odot\matr A_{j,\set I}$
has the same rank. Its kernel contains the rows of
$\matr B_{k,\set I}$ by the vanishing of the mixed block in \eqref{eq:decomp}.
The large support of $\matr A_i\odot\matr B_k$ is $\im\matr B_{k,\set I}$.
Hence \cref{cor:mixed-support} gives
\[
 |\set I|\ge R_m+\rank\matr B_{k,\set I}
            \ge R_m+\dsupp n.
\]
Interchanging the summands gives at least $R_n+\dsupp m$ nonzero
columns of $\matr B_i$. By inclusion--exclusion and \eqref{eq:cpdata},
at least $R_m+\dsupp n+R_n+\dsupp m-\ell\ge\dsupp m+\dsupp n+1$
columns of $\matr C_i$ have both blocks nonzero.

Take a largest proportional sublist and absorb its multipliers
into the second factors. Denote the common third vector by
$\vect c$, and collect the corresponding first and second factors
in $\matr U_{\mathsf{par}}$ and $\matr V_{\mathsf{par}}$, respectively.
The sublist contributes
$(\matr U_{\mathsf{par}}\matr V_{\mathsf{par}}^{\mathsf T})\otimes\vect c$.
Both matrices have full column rank $\ell_{\mathsf{par}}$, since
otherwise a matrix rank decomposition would shorten the sublist.
For invertible matrices $\matr G,\matr D$ of order $\ell_{\mathsf{par}}$
with $\matr D$ diagonal and diagonal entries $D_{ii}$,
we may replace the three submatrices by
\[
 (\matr U_{\mathsf{par}}\matr G,\ \matr V_{\mathsf{par}}\matr G^{-\mathsf T}\matr D^{-1},\
              [D_{ii}\vect c]_{i=1}^{\ell_{\mathsf{par}}}).
\]
At each remaining index, we rescale the factors by scalars with
product one. Choosing all free entries jointly general over the
original data gives $\ell_{\mathsf{par}}^2+\ell_{\mathsf{par}}+2(\ell-\ell_{\mathsf{par}})$
parameters. A left inverse of $\matr U_{\mathsf{par}}$ recovers
$\matr G$, the new third vectors recover $\matr D$, and nonzero entries
recover the remaining scalars. This count differs from
$2\ell+2+\gamma_{\mathsf{par}}$ by $\ell_{\mathsf{par}}-3$.

If $\ell_{\mathsf{par}}\le2$, we also scale the large blocks by
$\eta_1,\eta_2,\eta_3$, where $\eta_1,\eta_2$ are jointly general over
all preceding data and $\eta_1\eta_2\eta_3=1$. This preserves the
diagonal blocks and the vanishing of the mixed sums.
For each $j=1,2$, we choose a column outside the sublist with both
blocks nonzero, as established above. The ratio of a nonzero
large-block coordinate to a nonzero small-block coordinate is multiplied
by $\eta_j$, independently of the column scaling.
We can thus recover the block scalings first, gaining two
parameters to cover the shortfall $3-\ell_{\mathsf{par}}$.

The transformed factors determine the inputs. Their cost given
the inputs is at least their cost given all original data, hence
at least $2\ell+2+\gamma_{\mathsf{par}}$. Adding $m^3+n^3$ by
\eqref{eq:cost} and using maximality gives \eqref{eq:ambient},
since the inputs and the first two factors determine $\matr C_3$.
\end{proof}

We fix a decomposition and an ordering of the modes as in
\cref{lem:decomp-choice}. We set $\dpr\eqdef\max\{m,n-m\}$ and choose surjections $\pi_j$ from $\set B_j$ to
$\CC^{\dpr}$ for $j=1,2$ jointly general over the inputs and the
chosen factors. We set $\Kpi\eqdef\overline{\basefield(\pi_1,\pi_2)}$
and use it as the base field for the projected factors. By \eqref{eq:cost},
conditioning on $\pi_1,\pi_2$ preserves the costs in
\eqref{eq:ambient} and the generality of the inputs.

Projection leaves the pure block $\matr P$ unchanged. For the
remaining blocks of \eqref{eq:PM}, we write
\begin{equation}\label{eq:projection}
 \Bp{j}\eqdef\pi_j\matr B_j,\   \Mpr\eqdef[\matr A_2\odot\Bp{1};\matr A_1\odot\Bp{2}],\   \matr H^\pi\eqdef[\matr P;\Mpr].
\end{equation}
We measure both the projected joint rank and the pure rank
relative to $R_m$ by setting
\begin{equation}\label{eq:projdata}
 \excesspr\eqdef \rank\matr H^\pi-R_m,\ \  \excessP\eqdef \rank\matr P-R_m .
\end{equation}

\begin{lemma}[Rank bounds after projection]\label{lem:projected-ranks}
With the notation of \eqref{eq:projection} and \eqref{eq:projdata},
we have
\begin{equation}\label{eq:mixed-relations}
 \left.
 \begin{gathered}
  \matr{P}\matr{B}_3^{\mathsf T}=0\\
  \Mpr\matr{C}_3^{\mathsf T}=0
 \end{gathered}
 \right\}\  \Longrightarrow\  
 \matr H^\pi\matr{B}_3^{\mathsf T}=0.
\end{equation}
In particular, we obtain
\begin{equation}\label{eq:mixed-cap}
 \begin{aligned}
 \left.
 \begin{gathered}
  \Row\matr C_3\subseteq\Ker\Mpr\\
  \rank\matr C_3=m+n
 \end{gathered}
 \right\}&\  \Longrightarrow\  
 0\le\excesspr-\excessP\le\rank\Mpr\le\ell-m-n,\\
 \left.
 \begin{gathered}
  \Row\matr B_3\subseteq\Ker\matr H^\pi\\
  \rank\matr B_3=n
 \end{gathered}
 \right\}&\  \Longrightarrow\  
 \excesspr\le\ell-n-R_m .
 \end{aligned}
\end{equation}
The support bounds of \cref{cor:mixed-support}, with $\dsupp d$
as in \eqref{eq:mixed-support}, persist after projection, and we have
\begin{equation}\label{eq:rectangle}
 \dsupp n\le \excesspr\le R_n-n-1,\ \  \rank\Mpr-\excesspr\le R_m-m .
\end{equation}
\end{lemma}

\begin{proof}
The vanishing mixed sums in \eqref{eq:decomp} give
$\matr P\matr B_3^{\mathsf T}=0$ and $\matr M\matr C_3^{\mathsf T}=0$.
Projecting the latter identity as in \eqref{eq:projection} gives
\eqref{eq:mixed-relations}. Since $\matr H^\pi=[\matr P;\Mpr]$,
\eqref{eq:mixed-cap} follows from \eqref{eq:mode-rank} and rank--nullity. 
To verify the support bounds, observe that each general $\pi_j$
preserves the nonzero factors in the finite list and maps a fixed
subspace of dimension $d$ to one of dimension $\min\{d,\dpr\}$.
Here, $\dpr\ge m\ge6$, and both required bounds are at most five.

We apply \cref{lem:column-basis} to $\matr H^\pi\matr A_3^{\mathsf T}$.
By \eqref{eq:mixed-relations}, the pure and first mixed blocks
represent $\tens T_1$ and zero with the same third factors.
The first mixed blocks of the basis columns span the first mixed
image, so the support bound gives $\dsupp n$ columns with independent
$\pi_1\vect b_{1,i}$. We choose $\mathsf L\colon\CC^{\dpr}\to\set A_1$
sending these vectors to $-\vect a_{1,i}$. Adding the first mixed
block after reversing its factors and applying $\mathsf L$ replaces
$\vect a_{1,i}$ by $\vect a_{1,i}+\mathsf L\pi_1\vect b_{1,i}$
and removes the selected terms. Thus $R_m\le\rank\matr H^\pi-\dsupp n$.
The upper bound in \eqref{eq:rectangle} for $\excesspr$ follows
from \eqref{eq:mixed-cap} and $\ell\le\ellmax$.

To bound $\rank\Mpr-\excesspr$ from above, we observe that
$\matr P(\Ker\Mpr)$ contains the $m$ independent slices of
$\matr P\matr A_3^{\mathsf T}$ by \eqref{eq:generic-flats} and
\eqref{eq:mixed-relations}. Since the restriction of $\matr P$ to
$\Ker\Mpr$ has kernel $\Ker\matr H^\pi$, rank--nullity gives
$m\le\Dim\matr P(\Ker\Mpr)=\rank\matr H^\pi-\rank\Mpr$.
Substituting \eqref{eq:projdata} gives the remaining bound in \eqref{eq:rectangle}.
\end{proof}

We set $\Dmn\eqdef\ecp{m}+\ecp{n}-3n$.
Combining the two parameter excesses in \eqref{eq:cpdata}, we obtain
\begin{equation}\label{eq:cp-total}
 m^3+n^3=(3n-2)\ellmax-3(n-m)R_m-\Dmn-2 .
\end{equation}

\Needspace{12\baselineskip}
\begin{lemma}[Recovery after projection]\label{lem:recover}
Let $6\le m\le n$ and take a shortest decomposition \eqref{eq:decomp}
satisfying \eqref{eq:choose} and \eqref{eq:ambient} with $\ell\le\ellmax$.
We use the projections and ranks in \eqref{eq:projection} and \eqref{eq:projdata}
and the correction term $\Dmn$ defined just before \eqref{eq:cp-total}.
Define the excess cost of the projected factors by
\[
 \Xpr\eqdef\nu_{\Kpi}(\matr A_1,\matr A_2,\Bp1,\Bp2)
                   -2mR_m-2\dpr(\ell-R_m) .
\]
Then we have
\begin{equation}\label{eq:recovery}
 \Xpr+\Dmn-\gamma_{\mathsf{par}}
 \ge m\rank\Mpr+\frac{n(n-m)}{\dpr}\excesspr+(n-\dpr)(2-(n-m)/\dpr)\excessP .
\end{equation}
\end{lemma}
\begin{proof}
Take $\matr Z_M$ with $m$ jointly general rows in $\Ker\matr M$
over all previous data. Given $\matr C_1,\matr C_2$, we recover
$\matr A_3$ from $\matr P\matr A_3^{\mathsf T}$ because the remaining
blocks of $(\matr C_1\odot\matr C_2)\matr A_3^{\mathsf T}$ vanish
and $\matr C_1\odot\matr C_2$ has independent columns by the proof
of \cref{lem:decomp-choice}. Each column of $\matr P\matr A_3^{\mathsf T}$
lies in $\matr P(\Ker\matr M)$ of dimension $\rank\matr H-\rank\matr M$.
Thus
\[
 \begin{aligned}
 &\nu_{\Kpi}(\matr Z_M\mid\matr C_1,\matr C_2,\matr B_3)
 -\nu_{\Kpi}(\matr A_3\mid\matr C_1,\matr C_2,\matr B_3)\\
 &\   \ge m(\ell-\rank\matr M)-m(\rank\matr H-\rank\matr M)
  =m(\ell-\rank\matr H).
 \end{aligned}
\]
We now count the tuple with $\matr Z_M$ in place of $\matr A_3$,
starting with the projected factors in $\Xpr$.
Given these factors, \eqref{eq:linear-cost} and \eqref{eq:mixed-relations}
bound the combined cost of $\matr Z_M,\matr B_3$ by
$m(\ell-\rank\Mpr)+n(\ell-\rank\matr H^\pi)$, since
$\Ker\matr M\subseteq\Ker\Mpr$.
Extend the rows of each $\pi_j$ to a basis of $\set B_j^*$ over
$\Kpi$. For $j=1,2$, each of the remaining $n-\dpr$ rows of
$\matr B_j$ in these coordinates lies in
$\Ker(\matr A_{3-j}\odot[\matr Z_M;\matr B_3])$. Indeed,
$\matr M\matr Z_M^{\mathsf T}=0$ by construction, and
$\matr M\matr C_3^{\mathsf T}=0$ by the mixed blocks in \eqref{eq:decomp}.
Given the projected factors and $\matr Z_M,\matr B_3$, the
$n-\dpr$ missing rows in block $j$ contribute at most
$(n-\dpr)(\ell-\rank(\matr A_{3-j}\odot[\matr Z_M;\matr B_3]))$
parameters by \eqref{eq:linear-cost}. For each $j=1,2$, a minor
witnessing the rank at $\matr Z_M=\matr A_3$ remains nonzero for general $\matr Z_M$.
Thus \eqref{eq:choose} bounds the sum of the two ranks from below
by $\rank\matr H+\rank\matr P$, giving the combined upper bound
$(n-\dpr)(2\ell-\rank\matr H-\rank\matr P)$.
Using the chain rule \eqref{eq:cost} and \eqref{eq:ambient} for the original tuple, we obtain
\[
 \begin{aligned}
 &m^3+n^3+2\ell+2+\gamma_{\mathsf{par}}+m(\ell-\rank\matr H)\le\Xpr+2\dpr\ell-2(\dpr-m)R_m\\
 & +m(\ell-\rank\Mpr)+n(\ell-R_m-\excesspr)+(n-\dpr)(2\ell-\rank\matr H-\rank\matr P).
 \end{aligned}
\]
Substituting \eqref{eq:cp-total} and omitting the nonnegative term
$(3n-2)(\ellmax-\ell)$ from the resulting lower bound gives
\[
 \Xpr+\Dmn-\gamma_{\mathsf{par}}
 \ge m\rank\Mpr+n\excesspr+(n-m-\dpr)(\rank\matr H-R_m)+(n-\dpr)\excessP.
\]

To bound the term in $\rank\matr H$, group the rows of both mixed
blocks of $\matr M$ by their index in the large factor, using
$\{1,\ldots,n\}$ for both blocks. Choose a basis from these rows
modulo $\Row\matr P$. The $\dpr$ groups with the most basis rows
contain at least a fraction $\dpr/n$ of the basis. Specialize both
projections to these coordinates. A nonzero minor at this
specialization remains nonzero for jointly general projections. Thus
\[
 \excesspr\ge \excessP+(\dpr/n)(\rank\matr H-\rank\matr P)
 \; \Longrightarrow\; \rank\matr H-R_m\le n\excesspr/\dpr-(n/\dpr-1)\excessP.
\]
Since $n-m-\dpr\le0$, substitution gives \eqref{eq:recovery}.
\end{proof}

\section{A bound from the joint column space}\label{sec:base}

For $n\ge6$, \eqref{eq:maincp} and \eqref{eq:cpdata} give $\ecp n\le3n-3$ and 
\begin{equation}\label{eq:rounda}
 \frac{n^2}3\le R_n-1<\frac{n^3}{3n-2}
 =\frac{n^2}3+\frac{2n}9+\frac{4n}{9(3n-2)}
 \le\frac{n^2}3+\frac n4 .
\end{equation}

\subsection{Coefficients in general linear position}\label{sub:glp}

In this subsection and the next, $\basefield$ may be any
countable algebraically closed subfield of $\CC$. 
For a finite index set $\idx$ and $\dcoef\ge1$, the columns of
$\Tht\in\CC^{\dcoef\times|\idx|}$ are in \emph{general linear position} if
\[
 \rank\Tht_{\set J}=\min\{\dcoef,|\set J|\}\ \  (\set J\subseteq\idx).
\]
Equivalently, every set of at most $\dcoef$ columns is independent.
For each positive integer $d$, we use $P_d$ from
\eqref{eq:quadratic} with $m=d$. Restricting the maximizing index
to positive integers, we define
\[
 P_d^{\ge1}(x)\eqdef\max_{1\le i\le d,\ i\in\mathbb Z} i(x-i).
\]
Thus $P_d^{\ge1}(x)=x-1$ for $x\le1$, and $P_d^{\ge1}(x)=P_d(x)$ for $x\ge1$.

\begin{lemma}[Cost of products with coefficients in general linear position]\label{lem:fixed}
Let $d,\dcoef$ be positive integers and $\idx$ a finite set. Suppose
$\Tht=[\vect\theta_i]_{i\in\idx}\in\CC^{\dcoef\times|\idx|}$ has columns in
general linear position. For $\matr U=[\vect u_i]_{i\in\idx}
\in\CC^{d\times|\idx|}$, we use the product in \eqref{eq:kr} and
$P_d$ from \eqref{eq:quadratic}. Then
\begin{equation}\label{eq:uniform}
 \nu_{\basefield}(\matr U\mid\Tht)-d\rank(\Tht\odot\matr U)\le P_d\big(|\idx|-(\dcoef-1)d\big).
\end{equation}
If all $\vect u_i$ are nonzero and the products are dependent,
then $P_d$ may be replaced by $P_d^{\ge1}$.
\end{lemma}
\begin{proof}
We first remove the zero columns of $\matr U$. If $\set J$ indexes
the nonzero columns, the product rank is unchanged and
\[
 \nu_{\basefield}(\matr U\mid\Tht)
 =\nu_{\basefield}(\matr U_{\set J}\mid\Tht)
 \le\nu_{\basefield}(\matr U_{\set J}\mid\Tht_{\set J}).
\]
Since $P_d$ is nondecreasing, it suffices to treat the restricted
list. For independent products, counting all entries proves
\eqref{eq:uniform}, so we assume the nonzero products are dependent.

At step $j$, the coefficient space has dimension $\dcoef-j+1$.
Let $N_j$ be the number of products and let $r_j$ be their rank.
Write $\dstep{j}\eqdef N_j-r_j$ for the dimension of their relation
space and $E_j$ for the left side of \eqref{eq:uniform} at this step, with the current coefficient matrix used for conditioning.
For $j<\dcoef$, we fix a product basis. Among the remaining
$\dstep{j}$ columns, we choose one whose coefficient $\vect\theta$
maximizes the dimension of the space below. For this choice, we set
\[
 \dkernel{j}\eqdef\Dim\{\vect u:\vect\theta\otimes\vect u
                     \text{ belongs to the current product span}\}.
\]
We delete $\min\{\dstep{j},d\}$ nonbasis columns, including the
chosen one. Since the retained products include the basis, they
determine the original product span. Given the coefficients and
the retained vectors, maximality of $\dkernel{j}$ therefore bounds
the cost of each deleted vector by $\dkernel{j}$.

We now project the retained coefficients modulo $\CC\vect\theta$.
Choose quotient coordinates by elimination from $\vect\theta$.
The new columns are in general linear position, since any set of at most
$\dcoef-j$ retained coefficients were independent together with
$\vect\theta$. The kernel on the product span has dimension
$\dkernel{j}$, which is positive since the chosen product is nonzero.
Hence
\[
 \left.
 \begin{aligned}
  N_{j+1}&=N_j-\min\{\dstep{j},d\}\\
  r_{j+1}&=r_j-\dkernel{j}
 \end{aligned}
 \right\}\  \Longrightarrow\  
 \dstep{j+1}=\pos{\dstep{j}-d}+\dkernel{j}\ge1.
\]
Conditioning on the projected coefficients alone can only increase
the cost of the retained vectors by \eqref{eq:cost}. Adding at most
$\min\{\dstep{j},d\}\dkernel{j}$ for the deleted vectors gives
\[
 E_j\le E_{j+1}-\pos{d-\dstep{j}}\dstep{j+1}.
\]
Indeed, the change in the rank term is $-d\dkernel{j}$, and
$\dstep{j+1}=\dkernel{j}$ when $\dstep{j}<d$.

The last list is an ordinary matrix of rank $r_{\dcoef}$, since the
coefficients are nonzero scalars. Counting a basis of its image
in normalized coordinates and then its columns gives
\[
 E_{\dcoef}\le r_{\dcoef}(d-r_{\dcoef})+r_{\dcoef} N_{\dcoef}-dr_{\dcoef}=r_{\dcoef} \dstep{\dcoef}.
\]
We set $d_{\min}\eqdef\min\{\dstep{1},\ldots,\dstep{\dcoef},r_{\dcoef}\}$.
Then we have $1\le d_{\min}\le d$.
We claim that
\[
 \sum_{j<\dcoef}\pos{d-\dstep{j}}(\dstep{j+1}-d_{\min})\ge(r_{\dcoef}-d_{\min})(\dstep{\dcoef}-d_{\min}).
\]
If $d_{\min}=r_{\dcoef}$, the right side vanishes. Otherwise, from
the first occurrence of $d_{\min}$ onward, $\dstep{j}\le d$ by the
recurrence. Each such summand is at least
$(d-d_{\min})(\dstep{j+1}-\dstep{j})$ since the difference is
$(\dstep{j}-d_{\min})(d-\dstep{j+1})\ge0$. These bounds telescope,
so the claim follows from $r_{\dcoef}\le d$ and nonnegativity of the earlier terms.
Consequently, we obtain
\[
 E_1\le d_{\min}\left(r_{\dcoef}+\dstep{\dcoef}-d_{\min}-\sum_{j<\dcoef}\pos{d-\dstep{j}}\right)
     =d_{\min}\big(N_1-(\dcoef-1)d-d_{\min}\big),
\]
where the equality follows by summing the recursion for the list
lengths to obtain $N_1=N_{\dcoef}+\sum_{j<\dcoef}\min\{\dstep{j},d\}$.
This proves both
bounds, with the maximizing range restricted to positive integers
in the dependent case.
\end{proof}

\Needspace{6\baselineskip}
\begin{lemma}[Common relations]\label{lem:dual}
Let $d,\dprod,\drel,q$ be positive integers. For $1\le i\le q$,
let $\matr U_i,\matr V_i\in\CC^{d\times(\dprod+\drel)}$.
Suppose every $\dprod$ columns of the vertical stack of the
$\matr U_i\odot\matr V_i$ form a basis of its column space.
Then
\begin{equation}\label{eq:dual}
 \nu_{\basefield}((\matr U_i,\matr V_i)_{i=1}^q)
 \le \drel \dprod+qd(\dprod+\drel)+qP_d\big(\dprod+\drel-(\drel-1)d\big).
\end{equation}
For $q=1$, $P_d$ may be replaced by $P_d^{\ge1}$.
\end{lemma}
\begin{proof}
The space of column relations has dimension $\drel$ by rank--nullity.
A normalized row basis $\Tht_{\mathsf{rel}}$ of the relations costs at most
$\drel\dprod$. A relation vanishing at $\drel$ positions is supported
on at most $\dprod$ independent columns and must therefore be zero.
Thus the columns of $\Tht_{\mathsf{rel}}$ are in general linear
position. For each $i$, we have
\[
 (\matr U_i\odot\matr V_i)\Tht_{\mathsf{rel}}^{\mathsf T}=0
 \   \Longrightarrow\   \Row\matr V_i\subseteq\Ker(\Tht_{\mathsf{rel}}\odot\matr U_i).
\]
By \eqref{eq:uniform}, the cost of $\matr U_i$ given $\Tht_{\mathsf{rel}}$ is at most
\[
 d\rank(\Tht_{\mathsf{rel}}\odot\matr U_i)+P_d\big(\dprod+\drel-(\drel-1)d\big),
\]
and by \eqref{eq:linear-cost} the rows of $\matr V_i$ cost at most
$d(\dprod+\drel-\rank(\Tht_{\mathsf{rel}}\odot\matr U_i))$ given
$\Tht_{\mathsf{rel}},\matr U_i$. When $q=1$, neither original matrix
has a zero column
and the inclusion exhibits dependence, so the positive-index bound of \cref{lem:fixed} applies.
\end{proof}

\subsection{A common estimate for one or two products}\label{sub:hull-cost}

\begin{lemma}[Sampling products]\label{lem:sample-cost}
Let $d\ge2$ and $q\ge1$ be integers and let $\mathbb F$ be a
countable algebraically closed extension of $\basefield$ in $\CC$.
Let $\set D\subseteq(\CC^{d\times d})^{\oplus q}$ be a linear
subspace known over $\mathbb F$.
For a tuple $\vect u=(\vect a_i,\vect b_i)_{i=1}^q$ of vectors in
$\CC^d$, we set $f(\vect u)\eqdef(\vect a_i\otimes\vect b_i)_{i=1}^q$.
Choose $\vect u$ maximizing $\nu_{\mathbb F}(\vect u)$ subject to
$f(\vect u)\in\set D$ and set $\set Q\eqdef\hull{\mathbb F}{f(\vect u)}$
as in \eqref{eq:hull}.
\begin{enumerate}
\item For every integer $N\ge0$, we have
\begin{align}\label{eq:sampling}
 qd\le\nu_{\mathbb F}(\vect u)&\le qd+\Dim\set Q/d,\notag\\
 \nu_{\basefield}(\set Q)+(N+\Dim\set Q)\big(\nu_{\mathbb F}(\vect u)-qd\big)
 &\le \left(2+\frac{N+\Dim\set Q-1}{d-1}\right)\Dim\set Q .
\end{align}
If $N+\Dim\set Q\le(d-1)^2$, the upper bound in the second line
may be replaced by $d\Dim\set Q$.
\item For a tuple $\vect v$ of the same form, let $\mathbb F'$ be
the algebraic closure in $\CC$ of the field obtained by adjoining
its first factors to $\mathbb F$. Then
\[
 f(\vect v)\in\vect y+\set D\   \text{for some $\vect y$ known over $\mathbb F'$}
 \   \Longrightarrow\   \nu_{\mathbb F}(\vect v)\le\nu_{\mathbb F}(\vect u).
\]
\end{enumerate}
\end{lemma}

\begin{proof}
For part~\textup{(i)}, zero first factors and jointly general
second factors give cost $qd$. The maximum exists since the
cost is an integer bounded by $2qd$.
Write $(\vect x,\vect z)$ for $(\vect x_i,\vect z_i)_{i=1}^q$.
For a subspace $\set S$ of the target of $f$, set
$\set V_{\set S}(\vect x)\eqdef
 \{\vect t\in(\CC^d)^q:f(\vect x,\vect t)\in\set S\}$.
Write $\vect u=(\vect a,\vect b)$ with $\vect b_i=(b_{ik})_{k=1}^d$.
Order the entries $b_{ik}$ and the corresponding columns $b_{ik}\vect a_i$
by $(i,k)$. Let $\set V_{ik}\subseteq\CC$ and $\set Q_{ik}\subseteq\CC^d$
be the successive column spaces of $\set V_{\set Q}(\vect a)$ and
$\set Q$, respectively, as defined before \eqref{eq:successive-spaces}.
The column map $t_{ik}\mapsto t_{ik}\vect a_i$ sends
$\set V_{ik}$ into $\set Q_{ik}$. Since $\set Q_{ik}$ is known over
$\mathbb F$, we have
\[
 \set V_{ik}=\CC
 \   \Longrightarrow\   \vect a_i\in\set Q_{ik}
 \   \Longrightarrow\   \nu_{\mathbb F}(\vect a_i)\le\Dim\set Q_{ik}.
\]
If $\set V_{ik}=0$, we use $\nu_{\mathbb F}(\vect a_i)\le d$.
In either case, we obtain
$\nu_{\mathbb F}(\vect a_i)+d\Dim\set V_{ik}\le d+\Dim\set Q_{ik}.$ 
Since $\vect b\in\set V_{\set Q}(\vect a)$, \eqref{eq:cost} and
\eqref{eq:successive-spaces} give
\[
 \begin{aligned}
 d\nu_{\mathbb F}(\vect u)
 \le d\sum_i\nu_{\mathbb F}(\vect a_i)+d\Dim\set V_{\set Q}(\vect a)
 =\sum_{i,k}\big(\nu_{\mathbb F}(\vect a_i)+d\Dim\set V_{ik}\big)
 \le qd^2+\Dim\set Q .
 \end{aligned}
\]

If $\set Q=0$, this proves \eqref{eq:sampling}. Otherwise, for the number of
independent relations in the sample, we set
$\dsamp\eqdef 1+\ceil{\Dim\set Q/(d-1)}$. By \eqref{eq:quadratic}, we have
\[
 \begin{aligned}
 (\dsamp-1)(d-1)\ge\Dim\set Q
 &\;\Longleftrightarrow\; \Dim\set Q+\dsamp-(\dsamp-1)d\le1\\
 &\;\Longrightarrow\; P_d(\Dim\set Q+\dsamp-(\dsamp-1)d)=0 .
 \end{aligned}
\]
By \cref{lem:selection}, we may choose $\Dim\set Q+\dsamp$ independent copies
$\vect u_k$ of $\vect u$ over $\mathbb F$ such that any $\Dim\set Q$
of their images under $f$ form a basis of $\set Q$.
Since $f$ is defined over $\basefield$, \eqref{eq:sample} with
$\mathbb K_0=\basefield$ and the bound \eqref{eq:dual} in \cref{lem:dual} with
$(\dprod,\drel)=(\Dim\set Q,\dsamp)$ give
\[
 \begin{aligned}
 \nu_{\basefield}(\set Q)+(\Dim\set Q+\dsamp)\nu_{\mathbb F}(\vect u)
 \le\nu_{\basefield}(\vect u_1,\ldots,\vect u_{\Dim\set Q+\dsamp}) 
 \le \dsamp\Dim\set Q+qd(\Dim\set Q+\dsamp).
 \end{aligned}
\]
Using $0\le\nu_{\mathbb F}(\vect u)-qd\le\Dim\set Q/d$, we obtain
\[
 \begin{aligned}
 \nu_{\basefield}(\set Q)+(N+\Dim\set Q)\big(\nu_{\mathbb F}(\vect u)-qd\big) &\le \dsamp\Dim\set Q+(N-\dsamp)\big(\nu_{\mathbb F}(\vect u)-qd\big)\\
 &\le \big(\dsamp+\pos{N-\dsamp}/d\big)\Dim\set Q .
 \end{aligned}
\]
To obtain \eqref{eq:sampling}, we use
\[
 \left.
 \begin{gathered}
  \dsamp\le2+(\Dim\set Q-1)/(d-1)\\
  \pos{N-\dsamp}/d\le N/(d-1)
 \end{gathered}
 \right\}\  \Longrightarrow\  
 \dsamp+\pos{N-\dsamp}/d\le2+\frac{N+\Dim\set Q-1}{d-1}.
\]
If $N+\Dim\set Q\le(d-1)^2$, then
$\dsamp\le d$. This suffices for $N\le \dsamp$. For $N>\dsamp$, we use
\[
 \dsamp(d-1)+N\le 2d-3+\Dim\set Q+N\le d^2,
\]
which gives $\dsamp+(N-\dsamp)/d\le d$ as required.

We now prove part~\textup{(ii)}. Let $\vect v=(\vect x,\vect z)$ and
$\vect y$ satisfy the hypotheses of this part. Then the linear
system $f(\vect x,\vect t)\in\vect y+\set D$ is consistent over $\CC$.
Once the first factors are adjoined, its coefficients and right-hand
side are known over $\mathbb F'=\overline{\mathbb F(\vect x)}$.
Elimination over this field gives a particular solution $\vect z_0$.
Hence
\[
 f(\vect x,\vect z)\in\vect y+\set D
 \   \Longleftrightarrow\   \vect z-\vect z_0\in\set V_{\set D}(\vect x)
 \   \Longrightarrow\   \nu_{\mathbb F'}(\vect z)\le\Dim\set V_{\set D}(\vect x).
\]
For $\vect t$ general in $\set V_{\set D}(\vect x)$ over $\mathbb F'$,
\eqref{eq:cost} and the maximality of $\vect u$ give
\[
 \nu_{\mathbb F}(\vect v)
 =\nu_{\mathbb F}(\vect x)+\nu_{\mathbb F'}(\vect z)
 \le\nu_{\mathbb F}(\vect x)+\Dim\set V_{\set D}(\vect x)
 =\nu_{\mathbb F}(\vect x,\vect t)
 \le\nu_{\mathbb F}(\vect u).
\]
The proof is complete. 
\end{proof}

\begin{corollary}[Parameter count for a Khatri--Rao product]\label{cor:pure-list}
Let $m\ge2$ and let $(\vect u_{1,j},\vect u_{2,j})_{j=1}^N$
be a list of pairs of vectors in $\CC^m$. We set
$\matr U_i\eqdef[\vect u_{i,j}]_{j=1}^N$ for $i=1,2$ and
$\set S\eqdef\im(\matr U_1\odot\matr U_2)$. Then we have
\begin{equation}\label{eq:pure-list}
 \nu_{\basefield}(\matr U_1,\matr U_2)
 \le m(N+\Dim\set S)+m\pos{N-(m-1)^2} .
\end{equation}
\end{corollary}

\begin{proof}
Suppose first that $N\le(m-1)^2$. We apply
\cref{lem:sample-cost}\textup{(i)} with $q=1$, $d=m$,
$\set D=\set S$ and $\mathbb F=\overline{\basefield(\set S)}$.
For the resulting maximizer $\vect u$ and space $\set Q$, we extend
a basis of $\set Q$ to one of $\set S$ using the products of
$\Dim\set S-\Dim\set Q$ pairs from the list at a cost of at most
$2m$ per pair. These data determine $\set S$, so each remaining
pair costs at most $\nu_{\mathbb F}(\vect u)$.
The cost of the list is therefore at most
\[
 \nu_{\basefield}(\set Q)+2m(\Dim\set S-\Dim\set Q)
 +(N-\Dim\set S+\Dim\set Q)\nu_{\mathbb F}(\vect u)
 \le m(N+\Dim\set S),
\]
where the last inequality uses the strengthened bound following
\eqref{eq:sampling} in \cref{lem:sample-cost}, with $N-\Dim\set S$
in place of $N$, since $0\le N-\Dim\set S+\Dim\set Q\le(m-1)^2$.
For a longer list, we apply this argument to the first $(m-1)^2$ pairs.
Their products span a subspace of $\set S$. Each additional pair
costs at most $2m$, giving the positive part in \eqref{eq:pure-list}.
\end{proof}

\subsection{Counting rows on a joint column basis}\label{sub:joint-count}

For $m\ge6$, let $\lambda_m$ bound the rank loss per quotient
dimension and let $C_m$ measure the distance from $R_m$ to the
threshold in \eqref{eq:pure-list}. We set
\begin{equation}\label{eq:price-data}
 \lambda_m\eqdef
 \begin{cases}3,&m=7,\\ R_m/m,&m\ne7,\end{cases}
 \ \  C_m\eqdef (m-1)^2-R_m .
\end{equation}
For $m\ne7$, \eqref{eq:rounda} gives $R_m\le m(m+1)/3$ for
$m\ge12$, and direct substitution gives this for $6,8,9,10,11$.
Together with $R_7=19$, this gives $C_m\ge11$. Quotienting any one mode of $\tens T_1$
by a subspace of dimension $d$ leaves CP rank at least $R_m-\lambda_m d$.
Indeed, for $1\le d\le m$, let $\overline{\tens T}_1$ denote the
image of $\tens T_1$ in the quotient. The subspace costs at most
$d(m-d)$ by the normalized basis count after \eqref{eq:cost}.
For each nonzero simple term in the quotient, we normalize one
nonzero coordinate in each of the first two factors to $1$ and
absorb both scalars into the third factor. This leaves at most
$(m-d)+m+m-2=3m-2-d$ parameters per term. The lifts of
$\overline{\tens T}_1$ form a translate of the kernel of the
quotient map on tensors. This kernel has dimension
$m^3-(m-d)m^2=dm^2$, so a lift costs at most $dm^2$ further
parameters. Thus
\begin{equation}\label{eq:quotient-price}
 m^3\le d(m-d)+(3m-2-d)\rk(\overline{\tens T}_1)+dm^2
 \; \Longrightarrow\; \rk(\overline{\tens T}_1)\ge\frac{(m-d)(m^2-d)}{3m-2-d}\ge R_m-\lambda_m d .
\end{equation}
For $1\le d\le m$, the last inequality follows directly from
\[
 \frac{m^2-d}{3m-2-d}-\frac{m+1}{3}
 =\frac{(m-2)(d-1)}{3(3m-2-d)}\ge0 .
\]
Indeed, we have $(m-d)(m+1)/3\ge R_m-\lambda_m d$ by the bound on $R_m$
for $m\ne7$, and for $m=7$, the difference is $(d-1)/3$.
For $d=0$, we have $\rk(\tens T_1)=R_m$ by
\cref{lem:generic-pair} and \eqref{eq:maincp}.

\begin{proposition}[Cost after projection]\label{pr:rows}
We use the hypotheses of \cref{lem:recover}, the rank differences
in \eqref{eq:projdata} and $\lambda_m,C_m$ from \eqref{eq:price-data}.
Define $\crows nd\eqdef2+(R_n-2)/(d-1)$
for $d\ge2$. Then there is a subspace
$\set Q\subseteq\{\vect y:(0,\vect y)\in\im\matr H^\pi\}$
with $\Dim\set Q\le\excesspr-\excessP$ such that
\begin{equation}\label{eq:row-price}
 \begin{aligned}
 \Xpr&\le \lambda_m\rank\Mpr+m(\excesspr+\excessP)\\
     &+m\pos{\excesspr-\Dim\set Q-C_m}
                   +(\crows n{\dpr}-m)\Dim\set Q .
 \end{aligned}
\end{equation}
\end{proposition}
\begin{proof}
We set
$\mathbb F\eqdef\overline{\Kpi(\im\matr H^\pi)}$ and $\set D\eqdef\{\vect y:(0,\vect y)\in\im\matr H^\pi\}$.
Projection onto the pure block gives the exact sequence
\[
 0\longrightarrow\set D
 \xrightarrow{\ \vect y\mapsto(0,\vect y)\ }\im\matr H^\pi
 \xrightarrow{\ (\vect x,\vect y)\mapsto\vect x\ }\im\matr P
 \longrightarrow0 .
\]
In each mixed product, we identify $\CC^m$ with its image under
$\vect a\mapsto(\vect a,0)\in\CC^{\dpr}$. Apply \cref{lem:sample-cost}
with base field $\Kpi$ and $(q,d)=(2,\dpr)$, and choose a maximizer
$\vect u$.
Since $\set D$ is known over $\mathbb F$, \eqref{eq:hull} and
\eqref{eq:projdata} give
\[
 f(\vect u)\in\set D
 \   \Longrightarrow\   \set Q=\hull{\mathbb F}{f(\vect u)}\subseteq\set D
 \   \Longrightarrow\   \Dim\set Q\le\Dim\set D=\excesspr-\excessP .
\]
Choose columns of $\matr H^\pi$ whose images form a basis modulo
$0\oplus\set Q$. For their index set $\idx$, we have
\[
 \im\matr H^\pi=(0\oplus\set Q)\oplus\im\matr H^\pi_{\idx},
 \ \  |\idx|=\rank\matr H^\pi-\Dim\set Q .
\]
The space $\set Q$ and the factors indexed by $\idx$ determine
$\im\matr H^\pi$. Hence the algebraic closure of the field they
generate over $\Kpi$ contains $\mathbb F$. By \eqref{eq:cost}, the
conditional cost of each remaining tuple is at most its cost over
$\mathbb F$.

By elimination over $\mathbb F$, we choose a linear right inverse
$\vect x\mapsto(\vect x,\mathsf L\vect x)$ of the pure projection.
For $i\notin\idx$, let $\vect e_i$ be the $i$th standard basis vector and set
$\vect v_i\eqdef\big((\vect a_{2,i},\pi_1\vect b_{1,i}),
(\vect a_{1,i},\pi_2\vect b_{2,i})\big).$ 
Since $\mathsf L\matr P\vect e_i$ is known over $\mathbb F(\vect a_{1,i},\vect a_{2,i})$,
\eqref{eq:projection} and \cref{lem:sample-cost}\textup{(ii)} give
\[
 \begin{aligned}
 (\matr P\vect e_i,f(\vect v_i))\in\im\matr H^\pi \ \Longleftrightarrow\ 
 f(\vect v_i)\in\mathsf L\matr P\vect e_i+\set D\ \Longrightarrow\ 
 \nu_{\mathbb F}(\vect v_i)\le\nu_{\mathbb F}(\vect u).
 \end{aligned}
\]

We apply \eqref{eq:sampling} in \cref{lem:sample-cost}\textup{(i)} with
$N=\ell-\rank\matr H^\pi\ge0$. By \eqref{eq:projdata} and
\eqref{eq:cpdata}, the number of unselected tuples is
$N+\Dim\set Q=\ell-|\idx|\le\ell-R_m\le R_n-1$. Thus
\[
 \left.
 \begin{gathered}
  \Dim\set Q\le\excesspr\\
  \nu_{\mathbb F}(\vect u)-2\dpr\ge0
 \end{gathered}
 \right\}\;\Longrightarrow\;
 \nu_{\Kpi}(\set Q)+(\ell-\rank\matr H^\pi+\Dim\set Q)\big(\nu_{\mathbb F}(\vect u)-2\dpr\big)\le\crows n{\dpr}\Dim\set Q .
\]
The pure columns on $\idx$ span $\im\matr P$ because the
other basis vectors have zero pure part.
Applying \eqref{eq:pure-list} in \cref{cor:pure-list} with $N=|\idx|$
and using \eqref{eq:price-data}, we bound the cost of
$\matr A_{1,\idx},\matr A_{2,\idx}$ by
\[
 m(\rank\matr H^\pi+\rank\matr P-\Dim\set Q+\pos{\excesspr-\Dim\set Q-C_m}).
\]

We next bound the cost of the restricted projected rows given
$\set Q,\matr A_{1,\idx},\matr A_{2,\idx}$.
Let $\matr Q_0$ be a normalized basis matrix of $\set Q$.
The direct sum above gives coefficient matrices $\matr D,\matr E$ with
\[
 \matr H^\pi=\matr H^\pi_{\idx}\matr D+
  \begin{bmatrix}0\\ \matr Q_0\end{bmatrix}\matr E .
\]
Set $\matr W\eqdef\matr A_3\matr D^{\mathsf T}$ and denote its
columns by $\vect w_i$ for $i\in\idx$. Collecting the third factors as in
\eqref{eq:collect-columns} and using \eqref{eq:mixed-relations}, we obtain
\[
 \tens T_1=\sum_{i\in\idx}\vect a_{1,i}\otimes\vect a_{2,i}\otimes\vect w_i,
 \ \  \Mpr_{\idx}\matr W^{\mathsf T}
    =-\matr Q_0\matr E\matr A_3^{\mathsf T}.
\]

Order the $2\dpr$ rows of $\matr B^\pi_{1,\idx},\matr B^\pi_{2,\idx}$.
For each row, group the corresponding $m$ coordinates of
$\im\Mpr=\im\Mpr_{\idx}+\set Q$ into one column. For $i\in\{1,2\}$
and $1\le j\le\dpr$, let $\set D_{i,j}\subseteq\CC^m$ be the
successive column space for row $j$ of block $i$ as defined
just before \cref{lem:columns}.
Over $\Kpi$ with $\set Q$, both restricted small matrices and all
preceding rows adjoined, choose a transcendence basis for the current
row $\vect e_j^{\mathsf T}\matr B^\pi_{i,\idx}$ from its entries.
Complete it to one for the field including all factors and
$\matr D,\matr E,\matr W$. By the
\hyperlink{arg:parameter-derivatives}{extension rule for derivations},
each associated $\partial$ fixes the conditioning data, including $\matr Q_0$.
Differentiating the mixed identity gives
\[
 (\partial\Mpr_{\idx})\matr W^{\mathsf T}
  =-\Mpr_{\idx}(\partial\matr W)^{\mathsf T}
   -\matr Q_0\,\partial(\matr E\matr A_3^{\mathsf T}).
\]
Each column on the left belongs to $\im\Mpr_{\idx}+\set Q=\im\Mpr$
and vanishes in the preceding row groups. By the definition preceding
\eqref{eq:successive-spaces}, its current group of $m$ entries
therefore belongs to $\set D_{i,j}$. In matrix form, this gives
\[
 (\matr A_{3-i,\idx}\odot\matr W)(\partial\matr B^\pi_{i,\idx})^{\mathsf T}\vect e_j
  \in\set D_{i,j}\otimes\CC^m .
\]
We now project the first factor of $\matr A_{3-i,\idx}\odot\matr W$
modulo $\set D_{i,j}$. By \eqref{eq:collect-columns}, a column
basis of this projected matrix yields a decomposition of the
corresponding quotient of $\tens T_1$. The projected matrix therefore
has rank at least $R_m-\lambda_m\Dim\set D_{i,j}$ by
\eqref{eq:quotient-price} and the case $d=0$ treated immediately afterward.
The derivative rows lie in the kernel of the projected matrix and
are independent by the
\hyperlink{arg:parameter-derivatives}{identity submatrix argument}.
Thus the conditional transcendence degree of the row is at most
$|\idx|-R_m+\lambda_m\Dim\set D_{i,j}$.
By \eqref{eq:successive-spaces}, the total over the rows is at most
$2\dpr(\excesspr-\Dim\set Q)+\lambda_m\rank\Mpr$.
The unselected tuples contribute a baseline of $2\dpr(\ell-|\idx|)$
in addition to the sampled excess. Since
$|\idx|=R_m+\excesspr-\Dim\set Q$, these two baseline counts total
$2\dpr(\ell-R_m)$. Subtracting this and $2mR_m$ from the full count
gives \eqref{eq:row-price}.
\end{proof}

\begin{corollary}[Generic additivity of CP rank for $n\ge2m$]\label{cor:large-ratio}
Let $m$ and $n$ be integers with $m\ge6$ and $n\ge2m$.
Then a general pair $(\tens T_1,\tens T_2)$ in
$(\CC^m)^{\otimes3}\times(\CC^n)^{\otimes3}$ satisfies
\eqref{eq:generic-cp}.
\end{corollary}

\begin{proof}
By \cref{lem:generic-pair}, we may take the pair jointly general over
$\basefield$. If \eqref{eq:generic-cp} fails, choose a shortest
decomposition \eqref{eq:decomp} as in \cref{lem:decomp-choice}.
Since $n\ge2m$, we have $\dpr=n-m\ge n/2$, and \eqref{eq:rounda} gives
\[
 \crows n{\dpr}\le2+(n^2/3+n/4-1)/(n/2-1)\le2n/3+4
\]
since $n\ge12$. The coefficient of $\excessP$ is $m$ in both
\eqref{eq:recovery} of \cref{lem:recover} and \eqref{eq:row-price}
of \cref{pr:rows}. For the subspace $\set Q$ in the latter bound, we use
\[
 \begin{aligned}
 &n\excesspr-m(\excesspr+\pos{\excesspr-\Dim\set Q-C_m})
    -(\crows n{\dpr}-m)\Dim\set Q\\
 &=(n-2m)(\excesspr-\Dim\set Q)
    +m\min\{\excesspr-\Dim\set Q,C_m\}+(n-\crows n{\dpr})\Dim\set Q .
 \end{aligned}
\]
Since $n-\crows n{\dpr}\ge n/3-4\ge2m/3-4$, dropping the nonnegative
terms $\gamma_{\mathsf{par}}$ and $(n-2m)(\excesspr-\Dim\set Q)$
from the lower bound for $\Dmn$ gives
\[
 \Dmn\ge(m-\lambda_m)\rank\Mpr+m\min\{\excesspr-\Dim\set Q,C_m\}+(2m/3-4)\Dim\set Q .
\]
We have $C_m\ge11$ as shown after \eqref{eq:price-data} and
$\excesspr\ge3$ by \eqref{eq:rectangle} and \eqref{eq:mixed-support}.
Put $t=2m/3-4$. Since $0\le t\le m$, the last two terms sum to
at least $t\min\{\excesspr,C_m\}\ge3t=2m-12$.
A column basis of the first mixed block has the same supports as
the full block, so \cref{lem:projected-ranks} gives
$\rank\Mpr\ge\dsupp m\ge3$. For $m\ge8$, we therefore have
\[
 \left.
 \begin{gathered}
  \lambda_m\le(m+1)/3\\
  \rank\Mpr\ge3
 \end{gathered}
 \right\}\  \Longrightarrow\  
 \Dmn\ge(m-\lambda_m)\rank\Mpr+2m-12\ge4m-13>3m-6.
\]
For $m=6,7$, we have $\rank\Mpr\ge\dsupp m=5$.
In these cases, $5(m-\lambda_m)+2m-12$ equals $55/3$ and $22$,
respectively, and again exceeds $3m-6$. In all cases, this contradicts
$\Dmn\le3m-6$ by the definition preceding \eqref{eq:cp-total}
and the bound $\ecp d\le3d-3$ preceding \eqref{eq:rounda} for $d=m,n$.
\end{proof}

\section{Relations on the whole mixed matrix}\label{sec:coeff}

Assume $6\le m\le n<2m$. We now have $\dpr=m$.
All costs in this section are over $\Kpi$ unless we indicate a
larger field. Recall the projected mixed matrix $\Mpr$ from \eqref{eq:projection}.

\subsection{Two pairs with common coefficients}\label{sub:mixedgroup}

Fix an integer $\dcoef$ with $m\le\dcoef\le n$. Choose $\matr Z_{M^\pi}$ with $\dcoef$ jointly
general rows in $\Ker\Mpr$ over the projected factors and the original
decomposition. The projected factors alone determine the kernel, so
generality over the larger field and \eqref{eq:parameter-count} give
\[
 \nu_{\Kpi}(\matr Z_{M^\pi}\mid\matr A_1,\matr A_2,\Bp1,\Bp2)
 =\dcoef\Dim\Ker\Mpr=\dcoef(\ell-\rank\Mpr).
\]
For $j=1,2$, let
$\idx_j^{\mathsf{mix}}\eqdef\{i:\pi_j\vect b_{j,i}\ne0,\ \vect a_{3-j,i}\ne0\}$.
Retaining these indices in their original order, we set
\[
 \begin{aligned}
 N_{\mathsf{mix},j}\eqdef|\idx_j^{\mathsf{mix}}|,\ \ 
 \Tht^{(j)}\eqdef(\matr Z_{M^\pi})_{\idx_j^{\mathsf{mix}}},\ \
 \matr U^{(j)}\eqdef\matr B^\pi_{j,\idx_j^{\mathsf{mix}}},\ \ 
 \matr V^{(j)}\eqdef\matr A_{3-j,\idx_j^{\mathsf{mix}}}.
 \end{aligned}
\]
Since $\matr C_3$ has no zero column and
$\Row\matr C_3\subseteq\Ker\Mpr$ by \eqref{eq:mixed-cap},
each $\Tht^{(j)}$ has no zero column by generality.
For each pair, we define the dimension of its relation space
and its excess cost by
\begin{equation}\label{eq:pair-data}
 \begin{aligned}
 \drel^{(j)}&\eqdef N_{\mathsf{mix},j}-\rank(\Tht^{(j)}\odot\matr U^{(j)}),\\
 \Epair^{(j)}&\eqdef\nu_{\Kpi}(\Tht^{(j)})+2\nu_{\Kpi}(\matr U^{(j)}\mid\Tht^{(j)})
 -\dcoef N_{\mathsf{mix},j}-2m\rank(\Tht^{(j)}\odot\matr U^{(j)}).
 \end{aligned}
\end{equation}

\begin{lemma}[Rank and cost bounds for the two pairs]\label{lem:pair-recovery}
With the notation of \eqref{eq:pair-data}, for $j=1,2$, we have
\begin{equation}\label{eq:pair-size}
 \begin{gathered}
 (\Tht^{(j)}\odot\matr U^{(j)})(\matr V^{(j)})^{\mathsf T}=0,\  
 R_n-1\ge \drel^{(j)}\ge \rank\matr V^{(j)}\ge \dsupp m,\ 
 \rank(\Tht^{(j)}\odot\matr U^{(j)})\le\ell-m .
 \end{gathered}
\end{equation}
Moreover, the excess cost $\Xpr$ from \cref{lem:recover} satisfies
\begin{equation}\label{eq:pair-recovery}
 \begin{aligned}
 \Xpr-\dcoef\rank\Mpr
 =\nu_{\Kpi}(\matr A_1,\matr A_2,\Bp1,\Bp2,\matr Z_{M^\pi})
    -(2m+\dcoef)\ell
 \le\tfrac12\big(\Epair^{(1)}+\Epair^{(2)}\big).
 \end{aligned}
\end{equation}
\end{lemma}

\begin{proof}
To prove \eqref{eq:pair-size}, fix $j\in\{1,2\}$.
The first identity follows by expanding the $j$th block
of $\Mpr\matr Z_{M^\pi}^{\mathsf T}=0$. Since each deleted column
lowers rank by at most one, the projected support bound in
\cref{lem:projected-ranks} and \eqref{eq:mode-rank} give
\[
 \begin{aligned}
 \drel^{(j)}&\ge\rank\matr V^{(j)}\ge\max\{\dsupp m,m-(\ell-N_{\mathsf{mix},j})\},\\
 \rank(\Tht^{(j)}\odot\matr U^{(j)})&=N_{\mathsf{mix},j}-\drel^{(j)}\le\ell-m .
 \end{aligned}
\]

Let $\pi_0\colon\CC^n\to\CC^m$ retain the first $m$ coordinates.
Using $\pi_j$ in mode $j$ and $\pi_0$ in the others gives a
surjection onto $(\CC^m)^{\otimes3}$ over $\Kpi$. Pullback is
injective on polynomials, so the image of $\tens T_2$ is general
and has rank $R_m$ by \cref{lem:generic-pair} and \eqref{eq:maincp}.
Since $\dcoef\ge m$, we may specialize the first $m$ rows of
$\matr Z_{M^\pi}$ to $\pi_0\matr B_3$ by \eqref{eq:mixed-relations}.
A minor witnessing the rank of $(\pi_0\matr B_3)\odot\Bp j$
remains nonzero for general rows.
Thus \eqref{eq:collect-columns} gives 
\[
 \begin{aligned}
 R_m\le\rank((\pi_0\matr B_3)\odot\Bp j)
 \le\rank(\matr Z_{M^\pi}\odot\Bp j)
 \le\rank(\Tht^{(j)}\odot\matr U^{(j)})+\ell-N_{\mathsf{mix},j}
 =\ell-\drel^{(j)} .
 \end{aligned}
\]
Thus $\drel^{(j)}\le\ell-R_m\le R_n-1$.
For \eqref{eq:pair-recovery}, we condition on $\matr Z_{M^\pi}$.
At each omitted position, at least one factor is zero, so the two
factors together cost at most $m$. By \eqref{eq:linear-cost} and
\eqref{eq:pair-size}, each retained row of $\matr V^{(j)}$ costs at
most $\drel^{(j)}$ given $\Tht^{(j)},\matr U^{(j)}$. Thus
\[
 \begin{aligned}
 \nu_{\Kpi}(\Bp j,\matr A_{3-j}\mid\matr Z_{M^\pi})
 &\le m(\ell-N_{\mathsf{mix},j}+\drel^{(j)})
       +\nu_{\Kpi}(\matr U^{(j)}\mid\Tht^{(j)}),\\
 \nu_{\Kpi}(\matr Z_{M^\pi})-\dcoef\ell
 &\le\nu_{\Kpi}(\Tht^{(j)})-\dcoef N_{\mathsf{mix},j}.
 \end{aligned}
\]
Adding half the second inequality to the first and using
\eqref{eq:pair-data}, we obtain
\[
 \nu_{\Kpi}(\Bp j,\matr A_{3-j}\mid\matr Z_{M^\pi})-m\ell
 +\tfrac12\big(\nu_{\Kpi}(\matr Z_{M^\pi})-\dcoef\ell\big)
 \le\tfrac12\Epair^{(j)} .
\]
Although the two restrictions may use different column sets, both
estimates condition on the full matrix $\matr Z_{M^\pi}$.
By \eqref{eq:cost}, the joint conditional cost is at most the sum of
the two conditional costs, so the common matrix is counted only once.
Summing over $j$ and applying \eqref{eq:cost} in both orders with
$\dpr=m$, we obtain \eqref{eq:pair-recovery}.
\end{proof}

\subsection{Concentration of the coefficients}\label{sub:conc}

For either pair, we suppress the index $j$ and number the retained
columns and the corresponding columns of $\matr C_3$ from $1$ to $\Nmix$.
For $1\le d<\dcoef$, we define
\begin{equation}\label{eq:cap-f}
 N_{m,n}(d)\eqdef
 \begin{cases}
 nd/2+m-2,   & d\text{ even},\\
 n(d+1)/2-1, & d\text{ odd}.
 \end{cases}
\end{equation}

\begin{lemma}\label{lem:coefficient-concentration}
For $1\le d<\dcoef$, every $d$-dimensional subspace of
$\CC^{\dcoef}$ contains at most $N_{m,n}(d)$ columns of $\Tht$,
counted with multiplicity. For $d=1$, this number is also bounded
by $\ell_{\mathsf{par}}$.
\end{lemma}

\begin{proof}
Let $\set J$ be a nonempty set of indices of such columns, and set
$\set F_{C_3}\eqdef\im\matr C_{3,\set J}$ and
$d_{C_3,\set J}\eqdef\Dim\set F_{C_3}$.
By \eqref{eq:mixed-cap}, specializing rows of $\matr Z_{M^\pi}$ to
rows of $\matr C_3$ gives a nonzero minor of order
$\min\{d_{C_3,\set J},\dcoef\}$ for each $\set J$. All these finitely
many minors remain nonzero for general rows. Since $\matr C_3$
has no zero column, we obtain
\[
 \min\{d_{C_3,\set J},\dcoef\}\le\rank\Tht_{\set J}\le d<\dcoef
 \quad\Longrightarrow\quad 1\le d_{C_3,\set J}\le d .
\]
For $d=1$, the columns of $\matr C_{3,\set J}$ are proportional, so
$|\set J|\le\ell_{\mathsf{par}}$ by the definition preceding
\eqref{eq:ambient}.

Choose a basis of $\set F_{C_3}^*$ from the restrictions of the
coordinate forms on $\set A_3\oplus\set B_3$. Pair the chosen forms
within each block, leaving at most one unpaired form per block.
For any two distinct coordinate slices $\matr U_0,\matr V_0$
in a block of side length $d_0\in\{m,n\}$,
the polynomial $\det(\matr V_0-t\matr U_0)$ has degree $d_0$ and
distinct roots by generality. Indeed, this open condition holds
for the identity and a diagonal matrix with distinct entries.
Thus $\matr U_0$ is invertible. Write
$\matr U_0^{-1}\matr V_0=\matr G\operatorname{diag}(\lambda_1,\ldots,\lambda_{d_0})\matr G^{-1}$.
Then $\matr U_0$ and $\matr V_0$ are linear combinations of the
same $d_0$ rank-one matrices
$\matr U_0\matr G\vect e_k\vect e_k^{\mathsf T}\matr G^{-1}$,
with coefficients $1$ and $\lambda_k$, respectively. Since
$\matr U_0$ is invertible, the two-slice tensor has rank $d_0$,
in agreement with the generic rank in
\cite[Corollary~6.5]{friedland2012generic}.

For each unpaired form $\alpha$, choose another coordinate form
$\beta$ in the same block. With $\matr V_0,\matr U_0$ denoting
their respective slices, $\alpha-t\beta$ gives a singular slice
at each of the $d_0$ roots above. The determinant of the restricted
forms after this replacement is affine in $t$ and nonzero at $t=0$.
Hence at most one root makes the restrictions dependent.
Since $d_0\ge2$, we can replace the unpaired forms successively
while preserving the basis and all paired forms.

Let $\Pi_3$ act in the third mode by projection onto $\set F_{C_3}$
along the common kernel of the resulting forms. Since $I-\Pi_3$
removes all terms in $\set J$, the minimality of \eqref{eq:decomp} gives
\[
 |\set J|\le\ell-\rk\big((I-\Pi_3)(\tens T_1\oplus\tens T_2)\big)
 \le\rk\big(\Pi_3(\tens T_1\oplus\tens T_2)\big).
\]
In the basis of $\set F_{C_3}$ dual to the chosen restrictions,
the projected tensor has precisely the chosen slices. Each pair
contributes at most $n$ terms, and each unpaired slice contributes
at most $d_0-1$ terms in its block. Since two unpaired slices must
come from different blocks, we obtain
\[
 |\set J|\le
 \begin{cases}
 \max\{i\,n,(i-1)n+(m-1)+(n-1)\}=i\,n+m-2,
     & d_{C_3,\set J}=2i,\\
 i\,n+n-1, & d_{C_3,\set J}=2i+1.
 \end{cases}
\]
Since $N_{m,n}$ is increasing by \eqref{eq:cap-f}, it follows that
$|\set J|\le N_{m,n}(d_{C_3,\set J})\le N_{m,n}(d)$.
\end{proof}

By the definition of $\gamma_{\mathsf{par}}$ preceding
\eqref{eq:ambient}, we have
\begin{equation}\label{eq:parallel}
 \ell_{\mathsf{par}}-\gamma_{\mathsf{par}}
 =1-(\ell_{\mathsf{par}}-1)(\ell_{\mathsf{par}}-2)\le1 .
\end{equation}

\subsection{Counting from a single coefficient}\label{sub:single}

We use \cref{lem:selection} to choose two independent copies
$\matr U,\matr U'$ over $\overline{\Kpi(\Tht)}$ with an automorphism
interchanging them and fixing the coefficients. Set
$\set S\eqdef\im(\Tht\odot\matr U),\   \set S'\eqdef\im(\Tht\odot\matr U')$ and 
$\Fpair\eqdef\overline{\Kpi(\set S,\set S')}.$ 
Write $\Tht=[\vect\theta_i]_i$, $\matr U=[\vect u_i]_i$ and
$\matr U'=[\vect u'_i]_i$. For each column $i$, we define the
\emph{weight} of the triple $(\vect\theta_i,\vect u_i,\vect u'_i)$
and the three spaces spanned by copies of the coefficient and the two products by
\begin{equation}\label{eq:weights}
 \begin{gathered}
 \omega_i\eqdef\nu_{\Fpair}(\vect\theta_i,\vect u_i,\vect u'_i)-\dcoef,\ 
 \set H_i\eqdef\hull{\Fpair}{\vect\theta_i},\ \
 \set Q_i\eqdef\hull{\Fpair}{\vect\theta_i\otimes\vect u_i},
 \ \  \set Q'_i\eqdef\hull{\Fpair}{\vect\theta_i\otimes\vect u'_i}.
 \end{gathered}
\end{equation}
Since $\set S,\set S'$ are known over $\Fpair$, \eqref{eq:hull}
gives $\set Q_i\subseteq\set S$ and $\set Q'_i\subseteq\set S'$.
Let $\set Q,\set Q'$ be sums of $\set Q_i,\set Q'_i$ over the
same subset of indices, possibly empty. The automorphism preserves
$\Fpair$ as a set and sends $\set Q$ to $\set Q'$. Thus their
dimensions agree, and any column indices $\set J$ giving a basis
of $\set S$ modulo $\set Q$ also give one of $\set S'$ modulo
$\set Q'$ in the second list. Hence
\begin{equation}\label{eq:common-columns}
 \begin{gathered}
 \set S=\set Q\oplus\spa{\vect\theta_i\otimes\vect u_i:i\in\set J},\  
 \set S'=\set Q'\oplus\spa{\vect\theta_i\otimes\vect u'_i:i\in\set J},\ 
 |\set J|=\rank(\Tht\odot\matr U)-\Dim\set Q .
 \end{gathered}
\end{equation}
Independence over $\overline{\Kpi(\Tht)}$ gives the equality below.
For the inequality, we first specify $\set Q,\set Q'$ and the
triples on $\set J$, which determine $\Fpair$ by
\eqref{eq:common-columns}. We then apply \eqref{eq:cost} to the
remaining triples over $\Fpair$.
\[
 \begin{aligned}
 \nu_{\Kpi}(\Tht)+2\nu_{\Kpi}(\matr U\mid\Tht)
 =\nu_{\Kpi}(\Tht,\matr U,\matr U')
 \le\nu_{\Kpi}(\set Q,\set Q')+(\dcoef+2m)|\set J|
       +\sum_{i\notin\set J}(\dcoef+\omega_i).
 \end{aligned}
\]
Substituting $|\set J|$ from \eqref{eq:common-columns}
into \eqref{eq:pair-data} gives
\begin{equation}\label{eq:record}
 \Epair\le\nu_{\Kpi}(\set Q,\set Q')-2m\Dim\set Q
              +\sum_{i\notin\set J}\omega_i,\ \ 
 \Nmix-|\set J|=\drel+\Dim\set Q .
\end{equation}
\Needspace{6\baselineskip}
\begin{lemma}[One coefficient space]\label{lem:one}
We use the notation of \eqref{eq:pair-data} and \eqref{eq:weights}. Among the indices of maximum weight,
we choose $i_{\mathsf{sel}}$ to maximize
$\Dim\set H_i$. Set
\[
 \omax\eqdef\max_i\omega_i,\ \ 
 \dHsel\eqdef\Dim\set H_{i_{\mathsf{sel}}},\ \ 
 \dQsel\eqdef\Dim\set Q_{i_{\mathsf{sel}}}.
\]
Then we have $\dHsel\le \dQsel\le\min\{m\dHsel,\rank(\Tht\odot\matr U)\}$ and $\Epair\le \drel\omax$.
The number $\dsamp$ of independent relations in each sampled product
list may exceed $\drel$. For every integer $\dsamp\ge1$, we have
\begin{equation}\label{eq:one}
 \begin{aligned}
 \Epair&\le 2P_m^{\ge1}(\dQsel+\dsamp-(\dHsel-1)m)\\
       &\   -(\dcoef-\dHsel)(\dQsel+\dsamp-\dHsel)+(\drel-\dsamp)\omax .
 \end{aligned}
\end{equation}
If $\dHsel=1$, then $\omax\le1+2\dQsel-\dcoef$ and
\begin{equation}\label{eq:line}
 \Epair\le \dcoef-1-2\dQsel^2+(\drel+\dQsel)\omax .
\end{equation}
If $\dHsel=\dcoef$, then for every integer $\dsamp\ge1$, we have
\begin{equation}\label{eq:full}
 \begin{aligned}
 \Epair&\le P_m^{\ge1}(\dQsel+\dsamp-(\dcoef-1)m)-(m-\dsamp)\dQsel\\
 &+P_{\dcoef}^{\ge1}(\dQsel+\dcoef-(\dcoef-1)\dsamp)+(\drel-\dsamp)\omax .
 \end{aligned}
\end{equation}
\end{lemma}

\begin{proof}
By \cref{lem:selection}, $\set Q_{i_{\mathsf{sel}}}$ has a basis of copies of
the nonzero product $\vect\theta_{i_{\mathsf{sel}}}\otimes\vect u_{i_{\mathsf{sel}}}$.
Its first support is known over
$\Fpair$ and contains $\vect\theta_{i_{\mathsf{sel}}}$. Thus \eqref{eq:hull} gives
\[
 \left.
 \begin{gathered}
  \set H_{i_{\mathsf{sel}}}\subseteq\text{first support of }\set Q_{i_{\mathsf{sel}}}\\
  \set Q_{i_{\mathsf{sel}}}\subseteq\set H_{i_{\mathsf{sel}}}\otimes\CC^m
 \end{gathered}
 \right\}\  \Longrightarrow\
 \text{first support of }\set Q_{i_{\mathsf{sel}}}=\set H_{i_{\mathsf{sel}}}.
\]
Hence $\dHsel\le\dQsel\le\min\{m\dHsel,\rank(\Tht\odot\matr U)\}$.
In \eqref{eq:record}, we first take the empty sums and then set
$(\set Q,\set Q')=(\set Q_{i_{\mathsf{sel}}},\set Q'_{i_{\mathsf{sel}}})$. We obtain
\[
 \Epair\le\drel\omax,\ \ 
 \Epair\le\nu_{\Kpi}(\set Q,\set Q')-2m\dQsel+(\drel+\dQsel)\omax .
\]

For $\dsamp\ge1$, we take $\dQsel+\dsamp$ independent copies of the triple at
$i_{\mathsf{sel}}$ over $\Fpair$. By \cref{lem:selection}, the coefficients
and the two product lists are in general linear position in
$\set H_{i_{\mathsf{sel}}},\set Q,\set Q'$, respectively. In particular,
both product lists are dependent and recover their spans.
Normalized coordinates on $\set H_{i_{\mathsf{sel}}}$ preserve product ranks,
so the positive-index bound of \cref{lem:fixed} applies to each
list of second factors. The joint estimate \eqref{eq:joint-sample} then gives
\[
 \begin{aligned}
 &\nu_{\Kpi}(\set Q,\set Q')+(\dQsel+\dsamp)(\dcoef+\omax)\\
 &\le
 \underbrace{\dHsel(\dcoef-\dHsel)+\dHsel(\dQsel+\dsamp)}_{\text{first support and coefficients}}
 +2\underbrace{\big[m\dQsel+P_m^{\ge1}(\dQsel+\dsamp-(\dHsel-1)m)\big]}_{\text{one list of second factors}} .
 \end{aligned}
\]
Substitution in \eqref{eq:record} gives \eqref{eq:one}.

When $\dHsel=1$, the coefficient lies on the common first support
line, and each second factor lies in a known subspace of dimension
$\dQsel$ over $\Fpair$. By \eqref{eq:weights}, we therefore have
$\dcoef+\omax\le1+2\dQsel$. Counting the line and the two second
supports gives
\[
 \nu_{\Kpi}(\set Q,\set Q')\le
 \dcoef-1+2\dQsel(m-\dQsel).
\]
Substituting in \eqref{eq:record} gives \eqref{eq:line}.

For $\dHsel=\dcoef$, we reuse the samples in the proof of \eqref{eq:one}.
Since $m\le\dcoef$, padding the first list of second factors with
zeros to dimension $\dcoef$ preserves cost and product rank.
We count this list and the coefficients by the $q=1$ refinement of
\eqref{eq:dual} in \cref{lem:dual}, with
$(d,\dprod,\drel)=(\dcoef,\dQsel,\dsamp)$.
Given the coefficients, we count the other list by \cref{lem:fixed}. Thus
\[
 \begin{aligned}
 &\nu_{\Kpi}(\set Q,\set Q')+(\dQsel+\dsamp)(\dcoef+\omax)
 \le \dsamp\dQsel+\dcoef(\dQsel+\dsamp)+m\dQsel\\
 &\ \  {}+P_{\dcoef}^{\ge1}(\dQsel+\dcoef-(\dcoef-1)\dsamp)+P_m^{\ge1}(\dQsel+\dsamp-(\dcoef-1)m).
 \end{aligned}
\]
Combining this with \eqref{eq:record} yields \eqref{eq:full}.
\end{proof}

\subsection{Several coefficient spaces}\label{sub:flag}

Starting with $\set F_0=0$, at step $j$ we maximize $\omega_i>0$
among indices with $\vect\theta_i\notin\set F_{j-1}$, breaking
ties by maximal $\Dim\set H_i$. We denote the selected index by
$i_j$ and take $i_1=i_{\mathsf{sel}}$ if $\omax>0$, as in \cref{lem:one}.
Since $\set F_{j-1}$ is known over $\Fpair$, \eqref{eq:hull} gives
\[
 \vect\theta_i\in\set F_{j-1}\   \Longleftrightarrow\   \set H_i\subseteq\set F_{j-1}.
\]
Set $\set F_j\eqdef\set F_{j-1}+\set H_{i_j}$ and
$\widehat\omega_j\eqdef\omega_{i_j}$. When no such index remains,
we append $\CC^{\dcoef}$ with weight zero if necessary. Since the
set of eligible indices decreases at each step, the weights are
nonincreasing. We obtain a \emph{flag} \cite[Section~1.2]{brion2005flags}
with $\Nflag$ steps, given by
\[
 0=\set F_0\subsetneq\set F_1\subsetneq\cdots\subsetneq\set F_{\Nflag}=\CC^{\dcoef},
 \ \  \widehat\omega_1\ge\cdots\ge\widehat\omega_{\Nflag}\ge0 .
\]
At each step, we define
\[
 \Delta d_{F,j}\eqdef\Dim(\set F_j/\set F_{j-1}),\   \dcod{j}\eqdef \dcoef-\Dim\set F_j,\   \Delta N_{\mathsf{mix},j}\eqdef|\{i:\vect\theta_i\in\set F_j\setminus\set F_{j-1}\}|.
\]

\Needspace{8\baselineskip}
\begin{lemma}[Cost along a flag]\label{lem:flag}
Let $\omax>0$ in \cref{lem:one} and use the flag just
defined. Let $t_j\ge0$ be real numbers for $1\le j\le \Nflag$.
Then
\begin{equation}\label{eq:flag}
 \Epair\le
 \sum_{j=1}^{\Nflag}\big(2P_m(t_j-(\Delta d_{F,j}-1)m)-(t_j-\Delta d_{F,j})\dcod{j}
                         +(\Delta N_{\mathsf{mix},j}-t_j)\widehat\omega_j\big).
\end{equation}
If $\sum_{i\le j}t_i\ge\sum_{i\le j}\Delta N_{\mathsf{mix},i}$ for all $j$,
then the sum of the last terms is nonpositive.

If the first several selected spaces $\set H_{i_j}$ are lines, set
$\Delta d_{Q,j}\eqdef\Dim\set Q_{i_j}$ for these initial steps.
For each of them, the corresponding summand in \eqref{eq:flag} may
be replaced by
\begin{equation}\label{eq:initial-line}
 \dcoef-1-2(\Delta d_{Q,j})^2+\Delta N_{\mathsf{mix},j}\widehat\omega_j,
 \ \  \Delta d_{Q,j}\ge\ceil{(\dcoef-1+\widehat\omega_j)/2}.
\end{equation}
\end{lemma}
\begin{proof}
We apply \eqref{eq:common-columns} and \eqref{eq:record} to the
sums over all selected indices. At step $j$, let $\set Q,\set Q'$
denote the two preceding sums. Let $\mathbb K_{\mathsf{prev},j}$ be the algebraic
closure in $\CC$ of the field obtained by adjoining to $\Kpi$
all the product sums and flag spaces from steps $1,\ldots,j-1$. Thus
$\Kpi\subseteq\mathbb K_{\mathsf{prev},j}\subseteq\Fpair$.
At a selected step, set
$\Delta d_{Q,j}\eqdef\Dim(\set Q+\set Q_{i_j})-\Dim\set Q$.
The automorphism preserves dimensions. As in the proof of
\cref{lem:one}, $\set Q_{i_j}$ has first support $\set H_{i_j}$,
so the first support grows strictly. Hence
\[
 \Delta d_{Q,j}=\Dim(\set Q'+\set Q'_{i_j})-\Dim\set Q'>0 .
\]
At an appended step the sums are unchanged and $\set F_j=\CC^{\dcoef}$
is known, so the conditional cost is zero. We set $\Delta d_{Q,j}=0$
at this step. For a selected step $j$, we claim that
\begin{equation}\label{eq:step}
 \begin{aligned}
 &\nu_{\mathbb K_{\mathsf{prev},j}}(\set Q+\set Q_{i_j},\set Q'+\set Q'_{i_j},\set F_j)\\
 &\le 2m\Delta d_{Q,j}+\Delta d_{F,j}\dcod{j}
 -t_j(\dcod{j}+\widehat\omega_j)+2P_m(t_j-(\Delta d_{F,j}-1)m).
 \end{aligned}
\end{equation}
We first take $t_j\ge\Delta d_{Q,j}$ integral and sample $t_j$
independent copies of the selected triple over $\Fpair$.
The quotient maps modulo $\set F_{j-1},\set Q,\set Q'$ are defined
over $\mathbb K_{\mathsf{prev},j}$. By \eqref{eq:hull-image} and
\cref{lem:selection}, the same samples span both product images
of dimension $\Delta d_{Q,j}$ in the respective quotients.
Together with the preceding sums they determine the two enlarged
sums and their common first support $\set F_j$.

Write $\overline{\Tht}$ for the sampled coefficients in normalized
coordinates on $\set F_j/\set F_{j-1}$ and $\widetilde{\matr U}$
for either list of sampled second factors. By \eqref{eq:hull-image} and
\cref{lem:selection}, the columns of $\overline{\Tht}$ are in general
linear position in dimension $\Delta d_{F,j}$. Since
$\set Q\subseteq\set F_{j-1}\otimes\CC^m$, projecting the coefficients
modulo $\set F_{j-1}$ induces a linear map on the quotient by $\set Q$. The image of $\set Q_{i_j}$ modulo $\set Q$ has dimension
$\Delta d_{Q,j}$, so the projected products have rank at most
$\Delta d_{Q,j}$. The same argument applies to the primed list.
Applying \eqref{eq:uniform} gives
\[
 \begin{aligned}
 \rank(\overline{\Tht}\odot\widetilde{\matr U})\le\Delta d_{Q,j}
 \ \Longrightarrow\ 
 \nu_{\mathbb K_{\mathsf{prev},j}}(\widetilde{\matr U}\mid\overline{\Tht})
 \le m\Delta d_{Q,j}+P_m(t_j-(\Delta d_{F,j}-1)m).
 \end{aligned}
\]
The quotient space and the sampled coefficients determine
$\overline{\Tht}$, so conditioning on $\overline{\Tht}$ alone
gives an upper bound. Applying \eqref{eq:joint-sample} with
$(\mathbb K_0,\basefield)=(\mathbb K_{\mathsf{prev},j},\Fpair)$
to both sums and $\set F_j$ subtracts the sample cost once. Thus
\[
 \begin{aligned}
 &\nu_{\mathbb K_{\mathsf{prev},j}}(\set Q+\set Q_{i_j},\set Q'+\set Q'_{i_j},\set F_j)\\
 &\   \le
 \underbrace{\Delta d_{F,j}\dcod{j}}_{\text{quotient}}
 +\underbrace{t_j(\dcoef-\dcod{j})}_{\text{coefficients}}
 +2m\Delta d_{Q,j}+2P_m(t_j-(\Delta d_{F,j}-1)m)
 -\underbrace{t_j(\dcoef+\widehat\omega_j)}_{\text{copies}},
 \end{aligned}
\]
which is \eqref{eq:step}. If $0\le t_j<\Delta d_{Q,j}$, we use
$\Delta d_{Q,j}$ copies and count all $2m\Delta d_{Q,j}$ entries
of the second factors. The bound follows from
\[
 -\Delta d_{Q,j}(\dcod{j}+\widehat\omega_j)
 \le-t_j(\dcod{j}+\widehat\omega_j),\ \  P_m\ge0 .
\]
For nonintegral $t_j>\Delta d_{Q,j}$, we interpolate between consecutive integers
since $P_m$ has only integral breakpoints by \eqref{eq:quadratic}.
At an appended step, the right-hand side of \eqref{eq:step} is
nonnegative since $\Delta d_{Q,j}=\dcod{j}=\widehat\omega_j=0$
and $P_m\ge0$.

By \eqref{eq:cost}, the sum of the conditional costs in \eqref{eq:step}
bounds the cost of all successive sums and flag spaces, hence also
that of the final sums in \eqref{eq:record}. For these sums, we have
$\sum_j\Delta d_{Q,j}=\Dim\set Q$ and
\[
 \left.
 \begin{gathered}
  \vect\theta_i\in\set F_j\setminus\set F_{j-1}\;\Longrightarrow\;\omega_i\le\widehat\omega_j\\
  \widehat\omega_j\ge0
 \end{gathered}
 \right\}\  \Longrightarrow\  
 \sum_{i\notin\set J}\omega_i\le\sum_j\Delta N_{\mathsf{mix},j}\widehat\omega_j .
\]
Substituting in \eqref{eq:record} cancels the terms in $2m\Dim\set Q$
and gives \eqref{eq:flag}. For the assertion about the weights, set
$\widehat\omega_{\Nflag+1}=0$ and sum by parts to obtain
\begin{equation}\label{eq:partial}
 \sum_j(\Delta N_{\mathsf{mix},j}-t_j)\widehat\omega_j
 =\sum_j(\widehat\omega_j-\widehat\omega_{j+1})\sum_{i\le j}(\Delta N_{\mathsf{mix},i}-t_i).
\end{equation}

The weight differences are nonnegative, giving the asserted sign.
Each initial line is independent of the preceding ones, so the
corresponding product sums are direct and
$\Delta d_{Q,j}=\Dim\set Q_{i_j}$. Applying the line and second
support counts from the proof of \eqref{eq:line} at this step,
subtracting $2m\Delta d_{Q,j}$ and adding
$\Delta N_{\mathsf{mix},j}\widehat\omega_j$ gives \eqref{eq:initial-line}.
\end{proof}

Recall from \eqref{eq:cpdata} that $\ellmax=R_m+R_n-1$.
For $m\le\dcoef\le n$, we define
\begin{equation}\label{eq:choose-a}
 \shiftcost\eqdef(\dcoef-1)/2,\   \unitcost\eqdef\max\{\ellmax/\dcoef,n/2,n-1-\shiftcost,(m+n-2-\shiftcost)/2\}.
\end{equation}

\begin{lemma}[An upper bound for the excess cost along a flag]
\label{lem:flag-bound}
Let $\omax>0$ and consider the flag in \cref{lem:flag}.
With $\shiftcost$ and $\unitcost$ as in \eqref{eq:choose-a}, set
\[
 \begin{gathered}
 H_2\eqdef1/8-3\shiftcost(\shiftcost-1)/2,\ \ 
 H_{\dcoef}\eqdef \dcoef\big(\unitcost^2-(\unitcost-1)(\dcoef-1)\big)/2-\shiftcost^2 .
 \end{gathered}
\]
Then we have
\begin{equation}\label{eq:three}
 \left.
 \begin{gathered}
  \Nflag\ge2\\
  \unitcost\le\min\{m-1/2,\dcoef-3/2\}
 \end{gathered}
 \right\}\  \Longrightarrow\  
 \Epair\le\max\{H_2,H_{\dcoef}\}.
\end{equation}
\end{lemma}

\begin{proof}
Under the hypotheses on the left of \eqref{eq:three},
$\unitcost\ge n-1-\shiftcost\ge\shiftcost$ since $\dcoef\le n$.
In \eqref{eq:flag}, we take
\[
 t_j=\unitcost\Delta d_{F,j}
 +\shiftcost\big(\mathbf 1_{\{j=1\}}-\mathbf 1_{\{j=\Nflag\}}\big).
\]
By \cref{lem:coefficient-concentration}, \eqref{eq:cap-f} and \eqref{eq:choose-a}, we have
\[
 \sum_{i\le j}t_i=
 \begin{cases}
 \unitcost\Dim\set F_j+\shiftcost\ge N_{m,n}(\Dim\set F_j)
       \ge\sum_{i\le j}\Delta N_{\mathsf{mix},i},&j<\Nflag,\\
 \unitcost\dcoef\ge\ellmax\ge \Nmix=\sum_{i\le \Nflag}\Delta N_{\mathsf{mix},i},&j=\Nflag.
 \end{cases}
\]
Indeed, the first bound holds in dimensions $1,2$ and
$2\unitcost\ge n$ covers each increase by two.

Writing $\sum_j\Delta d_{F,j}\dcod{j}$ as
$\sum_{i<j}\Delta d_{F,i}\Delta d_{F,j}$, we apply \eqref{eq:flag}
in \cref{lem:flag}, \eqref{eq:partial} from its proof and the bound
$2P_m(u)\le\pos u^2/2$ after \eqref{eq:quadratic} to obtain
\[
 \left.
 \begin{gathered}
  \sum_j\Delta d_{F,j}\dcod{j}=\tfrac12\Big(\dcoef^2-\sum_j(\Delta d_{F,j})^2\Big)\\
  \dcod{\Nflag}=0
 \end{gathered}
 \right\}\;\Longrightarrow\;
 \begin{gathered}
  \Epair\le\tfrac12\sum_{j=1}^{\Nflag}\pos{t_j-(\Delta d_{F,j}-1)m}^{2}\\
  {}-\tfrac{\unitcost-1}{2}\Big(\dcoef^2-\sum_j(\Delta d_{F,j})^2\Big)-\shiftcost\dcod{1}.
 \end{gathered}
\]
For fixed $\Nflag$, the bound is convex on
$\{\Delta d_{F,j}\ge1:\sum_j\Delta d_{F,j}=\dcoef\}$ since $\unitcost\ge1$.
It suffices to check the vertices, with increments $\dcoef-\Nflag+1,1,\ldots,1$
in some order. If the large increment is not first, moving it
to the last position leaves $\dcod{1}$ unchanged and cannot
decrease the bound, since
\[
 m-(\dcoef-\Nflag+1)(m-\unitcost)\le\unitcost,\ \ 
 u\longmapsto\pos u^2-\pos{u-\shiftcost}^2\ \text{is nondecreasing}.
\]
Fixing the large increment at either end, we now have a bound
convex in the number of steps $\Nflag$,
because the sum of squared increments is $(\dcoef-\Nflag+1)^2+\Nflag-1$ and the
remaining terms are affine or squared positive parts of affine
functions. It suffices to check $\Nflag=2$ and $\Nflag=\dcoef$.

At $\Nflag=\dcoef$, we obtain $H_{\dcoef}$. At $\Nflag=2$, before the transfer,
the argument for the larger increment is
\[
 \unitcost-(\dcoef-2)(m-\unitcost)\le \unitcost-(\dcoef-2)/2.
\]
If this increment is first, adding $\shiftcost$ gives at most $\unitcost+1/2$.
If it is last, the shifted argument is nonpositive because
$\unitcost\le\dcoef-3/2$. Substituting these bounds and factoring gives
\[
 \Epair-H_2\le(\unitcost-\dcoef+3/2)\cdot
 \begin{cases}
  \unitcost-\shiftcost,&\text{large increment first},\\
  (\unitcost-1/2)/2,&\text{large increment last}.
 \end{cases}
\]
Both bounds are nonpositive since $\shiftcost\le\unitcost\le\dcoef-3/2$.
This proves \eqref{eq:three}.
\end{proof}

\section{Comparison of the two counts}\label{sec:compare}

We continue to assume $6\le m\le n<2m$. Recall the excess cost
$\Xpr$ from \cref{lem:recover}, the constants $\lambda_m,C_m$
from \eqref{eq:price-data} and the sampling bound $\crows nm$
from \cref{pr:rows}.

\subsection{Bounds for a given number of relations}

To compare \eqref{eq:recovery} with \eqref{eq:pair-recovery}, we use
\cref{pr:rows} to bound $(\dcoef-m)\rank\Mpr$. We set
\[
 \rho_{m,n}\eqdef n/m,\qquad
 \kappa_{m,n}\eqdef\max\{0,\crows nm-m,m-m C_m/(R_n-n-1)\}.
\]

\begin{lemma}[A lower bound for the excess cost]\label{lem:lower-cost}
Assume the hypotheses of \cref{lem:recover} and suppose that $n<2m$.
Then we have
\begin{equation}\label{eq:p-upper}
 (m-\lambda_m) \rank\Mpr\le (m+\kappa_{m,n}-\rho_{m,n}(n-m))\excesspr+m(2-\rho_{m,n})^2 \excessP+\Dmn .
\end{equation}
For each integer $\dcoef$ with $m\le\dcoef\le n$, set
\begin{equation}\label{eq:lower-def}
 \begin{aligned}
 c_{m,n}(\dcoef)&\eqdef \rho_{m,n}(n-m)
 -\frac{(\dcoef-m)(m+\kappa_{m,n}-\rho_{m,n}(n-m))}{m-\lambda_m},\\
 L_{m,n}(\dcoef)&\eqdef
 \min_{x\in\{\dsupp n,R_n-n-1\}}c_{m,n}(\dcoef)x
 -\left(1+\frac{\dcoef-m}{m-\lambda_m}\right)\Dmn .
 \end{aligned}
\end{equation}
Then we have
\begin{equation}\label{eq:low}
 \Xpr-\dcoef\rank\Mpr-\gamma_{\mathsf{par}}\ge L_{m,n}(\dcoef).
\end{equation}
\end{lemma}

\begin{proof}
To prove \eqref{eq:p-upper}, let $\set Q$ be the subspace given by
\cref{pr:rows}, so that $\Dim\set Q\le\excesspr-\excessP$.
Since $\excessP\ge0$ by \cref{lem:column-basis} and \eqref{eq:projdata},
\eqref{eq:rectangle} in \cref{lem:projected-ranks} gives
$0\le\excesspr-\Dim\set Q\le\excesspr\le R_n-n-1$. Hence
\[
 m\pos{\excesspr-\Dim\set Q-C_m}
 \le m\pos{1-\tfrac{C_m}{R_n-n-1}}(\excesspr-\Dim\set Q)
 \le\kappa_{m,n}(\excesspr-\Dim\set Q).
\]
Adding $(\crows nm-m)\Dim\set Q\le\kappa_{m,n}\Dim\set Q$
bounds the last two terms in \eqref{eq:row-price} by $\kappa_{m,n}\excesspr$.
Since $\dpr=m$, \eqref{eq:row-price} gives
$\Xpr\le\lambda_m\rank\Mpr+(m+\kappa_{m,n})\excesspr+m\excessP$.
Comparing this with \eqref{eq:recovery} gives \eqref{eq:p-upper},
where we use $m-(n-m)(3-\rho_{m,n})=m(2-\rho_{m,n})^2$
and omit $-\gamma_{\mathsf{par}}\le0$ from the upper bound.

To prove \eqref{eq:low}, we multiply \eqref{eq:p-upper} by
$-(\dcoef-m)/(m-\lambda_m)\le0$ and add the resulting inequality
to \eqref{eq:recovery}. Since $m-\lambda_m\ge m/2$ by \eqref{eq:price-data}
and the subsequent rank bound, and since $\dcoef\le n$,
the coefficient of $\excessP$ satisfies
\[
 \begin{aligned}
 &(n-m)(3-\rho_{m,n})-\frac{m(\dcoef-m)}{m-\lambda_m}(2-\rho_{m,n})^2\\
 &\ \ge(n-m)\big(3-\rho_{m,n}-2(2-\rho_{m,n})^2\big)
 =(n-m)(\rho_{m,n}-1)(5-2\rho_{m,n})\ge0.
 \end{aligned}
\]
Omitting this nonnegative contribution and using \eqref{eq:lower-def},
we obtain
\[
 \Xpr-\dcoef\rank\Mpr-\gamma_{\mathsf{par}}
 \ge c_{m,n}(\dcoef)\excesspr
 -\left(1+\frac{\dcoef-m}{m-\lambda_m}\right)\Dmn .
\]
Minimizing this affine function of $\excesspr$ at the endpoints
in \eqref{eq:rectangle} gives \eqref{eq:low} by \eqref{eq:lower-def}.
\end{proof}

\begin{lemma}[Nonpositive weights]\label{lem:nonpos}
We use $\dHsel,\dQsel,\omax$ from \cref{lem:one} and recall the support bound $\dsupp m$ from \eqref{eq:mixed-support}.
Suppose $6\le m\le \dcoef\le n<2m$, $\ellmax\le(\dcoef-1)m$, $\dHsel<\dcoef$ and $\omax\le0$.
Set
\[
 B_{m,\dcoef}\eqdef\min\left\{\dsupp m(\dcoef-3),\binom{\dcoef-1}2+\dsupp m-1\right\}.
\]
Then we have
\begin{equation}\label{eq:neg}
 \Epair-\gamma_{\mathsf{par}}\le -B_{m,\dcoef}.
\end{equation}
\end{lemma}
\begin{proof}
Let $\dHsel\ge2$. For $1\le\dsamp\le\dsupp m$, \eqref{eq:pair-size}
gives $\dsamp\le\drel$, so we may discard the nonpositive term
$(\drel-\dsamp)\omax$ in \eqref{eq:one}.
By \cref{lem:one}, we have $\dHsel\le\dQsel$. Define an upper endpoint by
\[
 d_{Q,\mathsf{ub}}\eqdef
 \begin{cases}
 m\dHsel,&2\le\dHsel\le\dcoef-2,\\
 m(\dcoef-2),&\dHsel=\dcoef-1.
 \end{cases}
\]
In the second case, \eqref{eq:pair-size} and the length assumption
give $\dQsel\le\ellmax-m\le m(\dcoef-2)$.
For each fixed integer $\dQsel$, the resulting bound is affine
between consecutive integer values of $\dsamp$ by the formulas
after \eqref{eq:quadratic} and before \cref{lem:fixed}. Interpolation
therefore gives the same bound for real $\dsamp\in[1,\dsupp m]$.
In particular, we may take
\[
 \dsamp=\dsupp m-(\dsupp m-1)
   \frac{\dQsel-\dHsel}{d_{Q,\mathsf{ub}}-\dHsel}.
\]
Along this segment, the argument of $P_m^{\ge1}$ and the remaining
term are affine in $\dQsel$. Convexity of $P_m^{\ge1}$ therefore
bounds the expression by the larger of its two endpoint values.
At the lower endpoint, we obtain
\[
 2(\dHsel+\dsupp m-(\dHsel-1)m-1)-(\dcoef-\dHsel)\dsupp m\le-\dsupp m(\dcoef-3),
\]
where $\dHsel+\dsupp m-(\dHsel-1)m\le1$ and the expression
decreases with $\dHsel$ since $\dsupp m\le5$.
For $2\le \dHsel\le \dcoef-2$, we take $\dQsel=m\dHsel$ as the upper endpoint.
For $\dcoef\ge m\ge6$, using $\dHsel(\dcoef-\dHsel)\ge2(\dcoef-2)$ gives the upper bound
\[
 (m+1)^2/2-2(\dcoef-2)(m-1)-2\le-5(\dcoef-3).
\]
For $\dHsel=\dcoef-1$, the upper endpoint
$\dQsel=(\dcoef-2)m$ gives the bound $-(\dcoef-2)(m-1)$.

Now let $\dHsel=1$. If $\omax<3-\dcoef$, then \cref{lem:one}
and \eqref{eq:pair-size} give $\Epair\le\drel\omax\le-B_{m,\dcoef}$.
Thus we may assume $3-\dcoef\le\omax\le0$.
By the choice of the maximizing index in \cref{lem:one}, $\set H_i$
is a line for every maximizing index $i$. The weight bound in
\cref{lem:one} gives $2\Dim\set Q_i-\omax\ge\dcoef-1$. Hence
\[
 -(\Dim\set Q_i)(2\Dim\set Q_i-\omax)
 \le -\tfrac12(\dcoef-1)(\dcoef-1+\omax).
\]
If two distinct lines attain the maximum, we apply \eqref{eq:record} to the
direct sum of one product space from each line, counting at most $\dcoef-1$
parameters per line and applying the preceding bound to each dimension.
If only one such line occurs, at most $\ell_{\mathsf{par}}$ of the
$\drel+\dQsel$ remaining weights in \eqref{eq:record} equal $\omax$
by \cref{lem:coefficient-concentration}. Since the weights in
\eqref{eq:weights} are integers, all others are at most $\omax-1$.
Thus we can subtract $\drel+\dQsel-\ell_{\mathsf{par}}$ from
the right side of \eqref{eq:line}. Using
$2\dQsel\ge\dcoef-1+\omax$ and \eqref{eq:parallel}, we obtain
\[
 \Epair-\gamma_{\mathsf{par}}-\dsupp m\omax\le
 \begin{cases}
 (\dcoef-1)(3-\dcoef-\omax),&\text{at least two lines},\\
 -\binom{\dcoef-1}{2}-\tfrac12\dcoef\omax-\dsupp m+1,&\text{one line}.
 \end{cases}
\]
Adding $\dsupp m\omax$ to each bound gives two affine functions of
$\omax$. Substitution of $3-\dcoef$ and $0$ proves \eqref{eq:neg}.
\end{proof}

Recall $\unitcost$ from \eqref{eq:choose-a}, the two flag bounds $H_2,H_{\dcoef}$ in \eqref{eq:three} and
the saving $B_{m,\dcoef}$ in \eqref{eq:neg}. Set
\begin{equation}\label{eq:upper-def}
 U_{m,n}(\dcoef)\eqdef\max\{H_2,H_{\dcoef},2P_m^{\ge1}(\ellmax-(\dcoef-1)m),-B_{m,\dcoef}\}.
\end{equation}
Then we obtain
\begin{equation}\label{eq:up}
 \left.
 \begin{gathered}
  \dcoef\ge6\\
  \unitcost\le\min\{m-1/2,\dcoef-3/2\}
 \end{gathered}
 \right\}\  \Longrightarrow\  
 \Epair-\gamma_{\mathsf{par}}\le U_{m,n}(\dcoef) .
\end{equation}
Indeed, \cref{lem:one} and \eqref{eq:pair-data} give
$\dQsel+\drel\le\Nmix\le\ell\le\ellmax$. If $\dHsel=\dcoef$,
\eqref{eq:pair-size} gives $\drel\ge1$, so we take $\dsamp=\drel$
in \eqref{eq:one}. If $\dHsel<\dcoef$ and $\omax>0$, the flag has
at least two steps, so \eqref{eq:three} in \cref{lem:flag-bound} applies.
For $\dHsel<\dcoef$ and $\omax\le0$, we use \cref{lem:nonpos} if
$\ellmax\le(\dcoef-1)m$. Otherwise $\Epair\le\drel\omax\le0$
by \cref{lem:one}, while the third term of \eqref{eq:upper-def}
is nonnegative because its argument is a positive integer.

\subsection{Choosing the number of relations}\label{sub:regular}

For $m\ge10$, we set
\begin{equation}\label{eq:regular}
 \dcoef\eqdef \min\{n,\fl{(m+n)/2+2(n-m)^2/(3m)}\}.
\end{equation}

\begin{proposition}[Comparison of the bounds for $m\ge10$]\label{pr:regular}
Let $10\le m\le n<2m$ and let $\dcoef$ be given by \eqref{eq:regular}.
With $L_{m,n}$ and $U_{m,n}$ as in \eqref{eq:lower-def} and
\eqref{eq:upper-def}, respectively, we have
\[
 \unitcost\le\min\{m-1/2,\dcoef-2\}
 \qquad\text{and}\qquad
 U_{m,n}(\dcoef)<L_{m,n}(\dcoef).
\]
\end{proposition}

\begin{proof}
\textit{Step 1. A lower bound for $L_{m,n}(\dcoef)$.}
We claim that
\begin{equation}\label{eq:short-low}
 L_{m,n}(\dcoef)\ge-\Dmn-3(\dcoef-m)\ge-\ecp m+3-3(\dcoef-m).
\end{equation}
To prove \eqref{eq:short-low}, we first show that
$\kappa_{m,n}\le(\rho_{m,n}-1/2)(n-m)$.
For $\crows nm-m$, using \cref{pr:rows}, \eqref{eq:rounda}
and $0\le n-m<m$, we obtain
\[
 \begin{aligned}
 &(m-1)\big((\rho_{m,n}-1/2)(n-m)-(\crows nm-m)\big)
 \ge 2m^2/3-13m/4+3\\
 &\ \  {}-(m/6+3/4)(n-m)+(2/3-1/m)(n-m)^2
 \ge m^2/2-4m+3>0 .
 \end{aligned}
\]
For the last entry, \eqref{eq:price-data} and \eqref{eq:rounda}
give $C_m\ge4m^2/9$ for
$m\ge11$ and $R_n-n-1\le n^2/3$. The first bound also holds
for $m=10$ since $C_{10}=45$.
It therefore suffices to note that the polynomial on the left
below is concave for $\rho_{m,n}\ge1$. Its tangent at $4/3$ gives
\[
 \rho_{m,n}^2\big(1-(\rho_{m,n}-1/2)(\rho_{m,n}-1)\big)
 \le 4(10-\rho_{m,n})/27\le 4/3 .
\]
It follows that $m-m C_m/(R_n-n-1)\le m(1-4/(3\rho_{m,n}^2))
\le(\rho_{m,n}-1/2)(n-m)$.
Suppose first that $\dcoef>m$. By \eqref{eq:regular},
$\dcoef-m\le(n-m)(4\rho_{m,n}-1)/6$, so
$\rho_{m,n}(n-m)/(\dcoef-m)\ge6\rho_{m,n}/(4\rho_{m,n}-1)$.
The definition preceding \eqref{eq:cp-total} and the excess bound
preceding \eqref{eq:rounda} give $\Dmn\le3m-6$. Using \eqref{eq:rounda}
and the estimates for $R_m$ following \eqref{eq:price-data}, we obtain
\[
 \left.
 \begin{gathered}
  \frac23-\frac1{3m}\le1-\frac{\lambda_m}m\le\frac23\\
  \frac{6\rho_{m,n}}{4\rho_{m,n}-1}\le2
 \end{gathered}
 \right\}\;\Longrightarrow\;
 \begin{gathered}
  \left(1-\frac{\lambda_m}m\right)
  \left(1+\frac{\rho_{m,n}(n-m)}{\dcoef-m}\right)
  -\frac{3-\rho_{m,n}}2\\
  \ge 1-\frac1m+
  \frac{(\rho_{m,n}-1)(12\rho_{m,n}-11)}{6(4\rho_{m,n}-1)}
  >\max\left\{1-\frac{\lambda_m}m,\frac{\Dmn}{3m}\right\}.
 \end{gathered}
\]
The bound on $\kappa_{m,n}$ gives
$m+\kappa_{m,n}-\rho_{m,n}(n-m)\le m(3-\rho_{m,n})/2$.
Substituting in \eqref{eq:lower-def}, we obtain
\[
 \begin{aligned}
 (m-\lambda_m)\left(1+\frac{c_{m,n}(\dcoef)}{\dcoef-m}\right)
 &= (m-\lambda_m)\left(1+\frac{\rho_{m,n}(n-m)}{\dcoef-m}\right)
 -m-\kappa_{m,n}+\rho_{m,n}(n-m)\\
 &>\max\{m-\lambda_m,\Dmn/3\}.
 \end{aligned}
\]
In particular, $c_{m,n}(\dcoef)>0$ and
$3c_{m,n}(\dcoef)>(\dcoef-m)(\Dmn/(m-\lambda_m)-3)$.
Both endpoints in \eqref{eq:rectangle} are at least three. It follows that
\[
 L_{m,n}(\dcoef)\ge
 3c_{m,n}(\dcoef)-\left(1+\frac{\dcoef-m}{m-\lambda_m}\right)\Dmn
 >-\Dmn-3(\dcoef-m).
\]
For $\dcoef=m$, the same lower bound with a weak inequality follows
directly from \eqref{eq:lower-def}. The second inequality in
\eqref{eq:short-low} follows from $\ecp n\le3n-3$ before \eqref{eq:rounda}.

\noindent\textit{Step 2. A bound on the decomposition length.}
To control $\unitcost$ and the third term in \eqref{eq:upper-def},
we show that
\begin{equation}\label{eq:basic-arith}
 2\big((\dcoef-1)m+1-\ellmax\big)>\ecp m-3+3(\dcoef-m) .
\end{equation}
Set $J_m\eqdef4m^2/3-5m/2+5-2R_m-\ecp m$.
By \eqref{eq:cpdata} and \eqref{eq:rounda}, the left side of
\eqref{eq:basic-arith} minus the right side exceeds
\[
 J_m+(2m-3)(\dcoef-m)-(4m/3+1/2)(n-m)-2(n-m)^2/3.
\]
For $\dcoef=n$, the minimum over $0\le n-m\le m-1$ is $J_m-17(m-1)/6$
by concavity. Otherwise, we substitute
\[
 \dcoef-m\ge (n-m)/2+2(n-m)^2/(3m)-1
\]
and complete the square to obtain the lower bound
\[
 J_m-2m+3-\frac{(m/3+2)^2}{4(2/3-2/m)} .
\]
Both bounds are positive. For $m=10,11,12,13$, we use
$J_m=100/3,305/6,59,329/6$, respectively. For $m\ge14$, we use
$J_m\ge 2m^2/3-6m+6$ from \eqref{eq:rounda} and $2/3-2/m\ge1/2$.
The two lower bounds are consequently at least
$(4m^2-53m+53)/6$ and $(11m^2-156m+126)/18$, respectively.
Both polynomials are positive at $m=14$ and increasing for $m\ge14$.
This proves \eqref{eq:basic-arith}.

\noindent\textit{Step 3. Verification of the hypotheses of \eqref{eq:up}.}
Since $\dcoef\ge m\ge10$, it remains to bound the four terms
in the definition of $\unitcost$ in \eqref{eq:choose-a}.
Since $n<2m$ implies $2(n-m)\le n$, it suffices to check the
second entry in the minimum in \eqref{eq:regular}. Indeed, we have
\[
 \left.
 \begin{gathered}
  m-3(n-m)/2+2(n-m)^2/(3m)>0\\
  2(n-m)\in\mathbb Z
 \end{gathered}
 \right\}\  \Longrightarrow\
 2(n-m)\le\dcoef.
\]
Thus the last three entries in \eqref{eq:choose-a} are at most $m-1/2$.
If $\dcoef\ge m+2$, the right side of \eqref{eq:basic-arith}
is positive. By integrality, we obtain
\[
 \ellmax\le(\dcoef-1)m
 \   \Longrightarrow\   \ellmax/\dcoef\le m-m/\dcoef<m-1/2\le\dcoef-2 .
\]
For $\dcoef=m,m+1$, \eqref{eq:regular} gives $n-m\le1,3$,
respectively, so the last three entries are at most $\dcoef-2$.
For the first entry, we use $R_d\le d(d+1)/3$ for $d\ge10$
as shown after \eqref{eq:price-data}. The resulting lower bounds for
$\dcoef(\dcoef-2)-\ellmax$ are $(m^2-10m+1)/3$ and
$(m^2-8m-12)/3$, respectively. Thus
$\unitcost\le\min\{m-1/2,\dcoef-2\}$ in all cases, so \eqref{eq:up} applies.

\noindent\textit{Step 4. Comparison of the bounds.}
We show that each of the four terms in \eqref{eq:upper-def}
is strictly smaller than $L_{m,n}(\dcoef)$.
By the definitions preceding \eqref{eq:three}, we have
$H_2\le\dcoef/2-\shiftcost^2$, and $H_{\dcoef}$ is nondecreasing
in $\unitcost$ for $\unitcost\ge\shiftcost$. Evaluating $H_{\dcoef}$
at $\unitcost=\dcoef-2$ and using \eqref{eq:short-low}, we obtain
\[
 \max\{H_2,H_{\dcoef}\}\le \dcoef/2-\shiftcost^2
 <-\ecp m+3-3(\dcoef-m)\le L_{m,n}(\dcoef).
\]
For the strict inequality, $\shiftcost^2-\dcoef/2-3(\dcoef-m)$
increases with $\dcoef$. The bound $\ecp m<(m^2-4m+13)/4$ follows
for $m\ge15$ from the estimate before \eqref{eq:rounda} and for
$10\le m\le14$ from the values $8,2,6,23,16$ given by
\eqref{eq:maincp} and \eqref{eq:cpdata}.

For the third term, Step~3 gives $\ellmax\le(\dcoef-1)m$ when
$\dcoef\ge m+2$. For $\dcoef=m$ or $m+1$, we likewise have
$\ellmax\le\dcoef(\dcoef-2)\le(\dcoef-1)m$.
Since $P_m^{\ge1}(x)=x-1$ for $x\le0$, it follows from
\eqref{eq:basic-arith} and \eqref{eq:short-low} that
\[
 \begin{aligned}
 2P_m^{\ge1}\big(\ellmax-(\dcoef-1)m\big)
 &=-2\big((\dcoef-1)m+1-\ellmax\big)\\
 &<-\ecp m+3-3(\dcoef-m)\le L_{m,n}(\dcoef).
 \end{aligned}
\]

For the last term, we use $B_{m,\dcoef}$ from \cref{lem:nonpos}
and the values in \eqref{eq:mixed-support}. For $10\le m\le20$, we have
$B_{m,\dcoef}\ge4(\dcoef-3)>\ecp m-3+3(\dcoef-m)$.
For $d\ge21$, the bound before \eqref{eq:rounda} gives
$r=3d-2-\ecp d\ge1$, and \eqref{eq:cpdata} gives
$27r\equiv(3d)^3\equiv8\pmod{3d-2}$.
If $r=1$ or $2$, then $3d-2$ would divide $27-8=19$ or $54-8=46$,
respectively, which is impossible since $3d-2\ge61$.
Applying $r\ge3$ to both dimensions for $m\ge21$ gives
$\Dmn\le3m-10$ and
$B_{m,\dcoef}\ge3(\dcoef-3)>\Dmn+3(\dcoef-m)$.
In both cases, \eqref{eq:short-low} gives
$-B_{m,\dcoef}<L_{m,n}(\dcoef)$. Taking the maximum in
\eqref{eq:upper-def} now yields $U_{m,n}(\dcoef)<L_{m,n}(\dcoef)$.
\end{proof}

For $6\le m\le9$, we take $\dcoef=n$ in \cref{lem:lower-cost}
and retain the coefficient in \eqref{eq:p-upper}.
At $(6,6)$, \eqref{eq:lower-def} and \eqref{eq:upper-def} give
$L_{6,6}(6)=U_{6,6}(6)=H_6=2$, with all other entries in the maximum strictly smaller.
For $2\le\Nflag<6$, the convexity argument in the proof of
\cref{lem:flag-bound} gives a bound below $2$ by interpolation
between $H_2<2$ and $H_6$. For $\Nflag=6$, all increments equal
one, so the first step of \eqref{eq:flag} uses $2P_6(7)=24<49/2$
by \eqref{eq:quadratic}.
Thus $\Epair-\gamma_{\mathsf{par}}<2$, and integrality gives
$\Epair-\gamma_{\mathsf{par}}\le1$.

For the 27 pairs in \cref{tab:small}, substitution in
\eqref{eq:choose-a}, \eqref{eq:lower-def} and \eqref{eq:upper-def}
gives the stated extrema. The gap is $L_{m,n}(n)-U_{m,n}(n)$,
except at $(6,6)$, where we use the improved upper bound $1$.
For example, at $(6,7)$, we have $\unitcost=32/7$, $\kappa_{6,7}=0$,
$\rho_{m,n}(n-m)=7/6$ and $\Dmn=5$. Hence $L_{6,7}(7)=-265/33$ and $U_{6,7}(7)=-71/8$.

\begin{table}[htbp]
\caption{Bounds for $6\le m\le9$ and $\dcoef=n<2m$, excluding
$(7,7)$, $(7,8)$ and $(7,9)$.}\label{tab:small}
\centering
\begin{tabular}{@{}cccccc@{}}
\toprule
$m$ & Range of $n$ & $\max\unitcost$ & $\min(\dcoef-\unitcost)$
 & Minimum gap & Minimizing $n$\\
\midrule
$6$ & $6\le n\le11$ & $11/2$ & $3/2$ & $223/264$ & $7$\\
$7$ & $10\le n\le13$ & $13/2$ & $23/5$ & $732/25$ & $10$\\
$8$ & $8\le n\le15$ & $15/2$ & $17/8$ & $7/8$ & $9$\\
$9$ & $9\le n\le17$ & $17/2$ & $22/9$ & $23/8$ & $9$\\
\bottomrule
\end{tabular}
\end{table}

\subsection{The three boundary pairs in dimension seven}\label{sub:boundary}

For the three remaining pairs, the bound in \eqref{eq:upper-def}
does not yield the required strict inequality. We therefore refine
the upper bound on $\Epair-\gamma_{\mathsf{par}}$ as follows.

\begin{proposition}[The three boundary pairs]\label{pr:boundary}
Let $m=7$ and $\dcoef=n\in\{7,8,9\}$. For $j=1,2$, the excess
cost defined in \eqref{eq:pair-data} satisfies
\[
 \Epair^{(j)}-\gamma_{\mathsf{par}}\le
 \begin{cases}
  -16,& n=7,\\
  -18,& n=8,\\
  -24,& n=9.
 \end{cases}
\]
Each bound is strictly smaller than the corresponding value of
$L_{7,n}(n)$ in \eqref{eq:lower-def}.
\end{proposition}

\begin{proof}
We fix either pair and suppress $j$. In \cref{tab:seven}, the gap
is $L_{7,n}(n)$ from \eqref{eq:lower-def} minus the largest
of the three upper bounds proved below.
\begin{table}[!t]
\caption{Comparison for $m=7$ and $\dcoef=n=7,8,9$.}\label{tab:seven}
\centering
\begin{tabular}{@{}lrrr@{}}
\toprule
$n$ & $7$ & $8$ & $9$\\
\midrule
$L_{7,n}(n)$ & $-15$ & $-485/28$ & $-299/14$\\
\midrule
$\dHsel<\dcoef,\ \omax\le0$ & $-19$ & $-25$ & $-30$\\
$\dHsel=\dcoef$ & $-20$ & $-26$ & $-29$\\
$\dHsel<\dcoef,\ \omax>0$ & $-16$ & $-18$ & $-24$\\
\midrule
Gap & $1$ & $19/28$ & $37/14$\\
\bottomrule
\end{tabular}
\end{table}

\noindent\textit{Case 1. $\dHsel<\dcoef$ and $\omax\le0$.}
For $n=7,8,9$, the values $\ellmax=37,42,48$ from \eqref{eq:cpdata}
all satisfy $\ellmax\le(\dcoef-1)m$. Thus \eqref{eq:neg} gives
the corresponding row of \cref{tab:seven}.

\noindent\textit{Case 2. $\dHsel=\dcoef$.}
Since $\gamma_{\mathsf{par}}\ge0$, it suffices to bound $\Epair$.
The weights in \eqref{eq:weights} are integers, so we consider
$\omax\ge3$ and $\omax\le2$ separately.

If $\omax\ge3$, we take $\dQsel+\dsamp=(\dcoef-1)m+3$ in
\eqref{eq:one}. By \cref{lem:one} and \eqref{eq:pair-data},
$\dQsel+\drel\le\ellmax<(\dcoef-1)m+3$. Thus $\drel-\dsamp<0$, giving
\[
 \Epair\le4+3(\ellmax-(\dcoef-1)m-3).
\]
For $n=7,8,9$, this gives $-20,-26,-29$, respectively.

If $\omax\le2$, we take $\dsamp=4$ in \eqref{eq:full}.
By \cref{lem:one}, \eqref{eq:pair-data} and \eqref{eq:pair-size}
of \cref{lem:pair-recovery}, we have $\dcoef\le\dQsel\le\ellmax-m$
and $4\le\drel\le\min\{R_n-1,\ellmax-\dQsel\}$. Thus
\[
 \begin{aligned}
 \Epair\le{}&
 P_m^{\ge1}(\dQsel+4-(\dcoef-1)m)-(m-4)\dQsel\\
 &+P_{\dcoef}^{\ge1}(\dQsel+4-3\dcoef)
 +2(\min\{R_n-1,\ellmax-\dQsel\}-4).
 \end{aligned}
\]
Since $\ellmax-(R_n-1)=R_m$, the right-hand side is convex in
$\dQsel$ on each of $[\dcoef,R_m]$ and $[R_m,\ellmax-m]$.
For $n=7,8,9$, the respective maxima over the three endpoints
$\dcoef,R_m,\ellmax-m$ are $-36,-37,-36$.
Thus the bounds $-20,-26,-29$ hold for all weights.

\noindent\textit{Case 3. $\dHsel<\dcoef$ and $\omax>0$.}
We use the same two sequences for all three formats.
For each codimension $i$ starting at zero, $\tau_i$
is the number of copies allocated to one dimension, and
$\beta_i$ bounds the total contribution of subsequent steps.
We set
\[
 (\tau_0,\ldots,\tau_8)\eqdef(2,3,4,5,7,7,9,7,8),\ \ 
 (\beta_0,\ldots,\beta_8)\eqdef(0,2,4,6,6,6,0,0,0).
\]
For integers $0\le\mathsf{cd}'<\mathsf{cd}\le\dcoef$, we set
$T_{\mathsf{cd},\mathsf{cd}'}\eqdef\sum_{\mathsf{cd}'\le i<\mathsf{cd}}\tau_i$.
In \eqref{eq:flag} of \cref{lem:flag}, take
$t_j=T_{\dcod{j-1},\dcod{j}}$, with $\dcod{0}=\dcoef$.
For $1\le k<\dcoef$, we have $T_{\dcoef,\dcoef-k}\ge N_{m,n}(k)$
by \eqref{eq:cap-f}, and $T_{\dcoef,0}\ge\ellmax$.
Thus \cref{lem:coefficient-concentration} gives the prefix bounds.
Omitting the resulting nonpositive weight correction in \eqref{eq:partial}
for now, we write the remaining contribution in \eqref{eq:flag}
of a step from codimension $\mathsf{cd}$ to $\mathsf{cd}'$ as
\[
 A_{\mathsf{cd},\mathsf{cd}'}\eqdef2P_m(T_{\mathsf{cd},\mathsf{cd}'}-(\mathsf{cd}-\mathsf{cd}'-1)m)-\mathsf{cd}'(T_{\mathsf{cd},\mathsf{cd}'}-\mathsf{cd}+\mathsf{cd}').
\]
Every step after the first satisfies
\begin{equation}\label{eq:cert}
 A_{\mathsf{cd},\mathsf{cd}'}+\beta_{\mathsf{cd}'}\le \beta_{\mathsf{cd}}\ \  (0\le \mathsf{cd}'<\mathsf{cd}<\dcoef).
\end{equation}
Indeed, for $\mathsf{cd}'=\mathsf{cd}-1$, the values of
$A_{\mathsf{cd},\mathsf{cd}'}+\beta_{\mathsf{cd}'}$ are
$2,4,6,6,6,0,-8,-18$. For $2\le \mathsf{cd}\le8$, the maximum
over $\mathsf{cd}'\le \mathsf{cd}-2$ is zero, attained at $\mathsf{cd}'=0$.
Thus the values of $\beta_c$ used in the three cases are given by
$\beta_0=0$ and $\beta_c=\max_{0\le b<c}(A_{c,b}+\beta_b)$ for
$1\le c\le8$.

The first step ends at $\mathsf{cd}'=\dcoef-\dHsel$.
Summing \eqref{eq:cert} over the subsequent steps cancels the
intermediate $\beta$ terms and bounds the total contribution of
these steps by $\beta_{\mathsf{cd}'}$.
For $\dHsel\ge2$, the maxima of
$A_{\dcoef,\mathsf{cd}'}+\beta_{\mathsf{cd}'}$ over
$1\le\mathsf{cd}'\le\dcoef-2$ are $-24,-33,-40$, respectively.
For $\dHsel=1$, we obtain $-8,-18,-24$, respectively.
Thus only the bound $-8$ for $(m,n)=(7,7)$ needs to be improved.

For $(m,n)=(7,7)$ and $\dHsel=1$, every index of maximum weight
has a one-dimensional coefficient space by \cref{lem:one}. The
selected lines are independent as long as this maximum persists.
Let $N_{\mathsf{line}}$ be the smaller of three and the number of
these initial lines. For $1\le i\le N_{\mathsf{line}}$, we write
\[
 \Delta N_{\mathsf{mix},i}\widehat\omega_i
 =\tau_{7-i}\widehat\omega_i
  +(\Delta N_{\mathsf{mix},i}-\tau_{7-i})\widehat\omega_i .
\]
We include the second term in the weight correction
\eqref{eq:partial} for the entire flag. For the first term, we use
$\widehat\omega_i\le2\Delta d_{Q,i}-6$ from \eqref{eq:initial-line}.
Since $\widehat\omega_i\ge1$, we obtain
\[
 \left.
 \begin{gathered}
  \Delta d_{Q,i}\in\mathbb Z_{\ge4}\\
  \tau_{7-i}\le9
 \end{gathered}
 \right\}\  \Longrightarrow\  
 6-2(\Delta d_{Q,i})^2+\tau_{7-i}(2\Delta d_{Q,i}-6)\le-26+2\tau_{7-i}.
\]
The right-hand side minus the left-hand side is
$2(\Delta d_{Q,i}-4)(\Delta d_{Q,i}+4-\tau_{7-i})$.
It vanishes at $\Delta d_{Q,i}=4$ and is nonnegative for
$\Delta d_{Q,i}\ge5$ since $\tau_{7-i}\le9$.
For $N_{\mathsf{line}}=1,2$, the weight decreases by at least one
after these lines. The corresponding prefix in \eqref{eq:partial}
therefore gives an additional saving.
For $N_{\mathsf{line}}=1$, the line bound in
\cref{lem:coefficient-concentration} and \eqref{eq:parallel} give a
saving of at least $T_{7,6}-\ell_{\mathsf{par}}+\gamma_{\mathsf{par}}\ge T_{7,6}-1$.
For $N_{\mathsf{line}}=2$, the same lemma with $N_{7,7}(2)=12$
from \eqref{eq:cap-f} gives a saving of at least $T_{7,5}-12$.
For $N_{\mathsf{line}}=3$, we need no further saving. Including
$\beta_{7-N_{\mathsf{line}}}$ from \eqref{eq:cert} for the remaining steps gives
\[
 -8-8+0=-16,\ \  -8-12-4+6=-18,\ \  -8-12-12+6=-26 .
\]
The largest value, $-16$, completes the last case of \cref{tab:seven}.
Taking the maximum in each column gives the asserted bounds,
and the positive gaps give the strict comparisons.
\end{proof}

\begin{proof}[Proof of \cref{thm:cp}]
For $6\le m\le n<2m$, combining \eqref{eq:low} in \cref{lem:lower-cost}
with \eqref{eq:pair-recovery} in \cref{lem:pair-recovery} gives
\[
 L_{m,n}(\dcoef)
 \le \Xpr-\dcoef\rank\Mpr-\gamma_{\mathsf{par}}
 \le \tfrac12\sum_{j=1}^2
       \bigl(\Epair^{(j)}-\gamma_{\mathsf{par}}\bigr).
\]
For $m\ge10$, \cref{pr:regular} and \eqref{eq:up} with the choice
\eqref{eq:regular} bound each summand by $U_{m,n}(\dcoef)<L_{m,n}(\dcoef)$.
For the 27 pairs in \cref{tab:small}, we take $\dcoef=n$ and
use \eqref{eq:up}, with the refined bound $1<2$ at $(6,6)$.
\Cref{pr:boundary} covers the remaining three pairs.
Thus the average is strictly smaller than $L_{m,n}(\dcoef)$ in
every case, a contradiction.
\Cref{cor:mixed-support} excludes a shorter decomposition for $m\le5$,
and \cref{cor:large-ratio} covers $m\ge6$ with $n\ge2m$.
Together with \eqref{eq:subcp} and \cref{lem:generic-pair}, this
proves \eqref{eq:generic-cp} on a nonempty Zariski open set.
\end{proof}

\section{Mixed terms in a symmetric decomposition}\label{sec:setup}

To prove \cref{thm:waring}, we assume $m\le n$ and set
$\basefield\eqdef\overline{\mathbb Q}$,
$\set A\eqdef\CC^m$ and $\set B\eqdef\CC^n$. By \cref{lem:generic-pair},
it suffices to fix $(\tens S_1,\tens S_2)\in\Sym^3(\set A)\times\Sym^3(\set B)$
jointly general over $\basefield$.
Over $\CC$, averaging over permutations identifies each homogeneous
component of the \emph{symmetric algebra} with the corresponding space of
symmetric tensors \cite[Proposition~3.3 and Eq.~(3.2)]{comon2008symmetric}.
We use the induced multiplication on
$\bigoplus_{j\ge0}\Sym^j(\set A\oplus\set B)$
\cite[Tag~00DM]{stacksProject}, with $\Sym^0(\set A\oplus\set B)=\CC$.
Juxtaposition of two subspaces denotes the span of all products
of their elements.
As in \eqref{eq:cpdata}, we define the parameter excess
$\esym{d}\eqdef dW_d-\dcub{d}$ for every positive integer $d$.
By \eqref{eq:mainw} and \eqref{eq:powerdim}, we have
\begin{equation}\label{eq:symdata}
 \esym{d}=
 \begin{cases}
  2d/3,&3\mid d,\\
  5,&d=5,\\
  0,&\text{otherwise}.
 \end{cases}
\end{equation}

\subsection{Two mixed bidegrees}\label{sub:bidegrees}

A monomial's \emph{bidegree} lists its degrees in the $\set A$
and $\set B$ variables, respectively. If additivity fails,
\eqref{eq:subsym} and \eqref{eq:mainw} give a shortest decomposition
of length $\ell<W_m+W_n$ of the form
\begin{equation}\label{eq:decompw}
 \tens S_1\oplus\tens S_2=\sum_{i=1}^\ell(\vect a_i+\vect b_i)^{\otimes3}.
\end{equation}
Here, we have $\vect a_i\in\set A$ and $\vect b_i\in\set B$. We set
$\matr X\eqdef[\vect a_i]_{i=1}^\ell$ and
$\matr Y\eqdef[\vect b_i]_{i=1}^\ell$. A term is pure if either
component vanishes and mixed otherwise. 
Let $\pi_X,\pi_{XY},\pi_Y$ denote the projections associated
with the decomposition
\[
 \Sym^2(\set A\oplus\set B)
 =\Sym^2(\set A)\oplus(\set A\otimes\set B)
 \oplus\Sym^2(\set B),
\]
where we identify $\vect a\otimes\vect b$ with $\vect a\vect b$.
We define the \emph{square space} of \eqref{eq:decompw} and the
dimension of its mixed projection by
\begin{equation}\label{eq:sym-matrices}
 \set L\eqdef\spa{(\vect a_i+\vect b_i)^{\otimes2}:1\le i\le\ell},\ \ 
 \dmix\eqdef\Dim\pi_{XY}(\set L).
\end{equation}
Since $\pi_{XY}((\vect a_i+\vect b_i)^{\otimes2})=2\vect a_i\otimes\vect b_i$,
\eqref{eq:sym-matrices} and \eqref{eq:kr} give
$\pi_{XY}(\set L)=\im(\matr X\odot\matr Y)$.
There is at least one mixed term, since otherwise the two pure
lists already have combined length at least $W_m+W_n$.

\begin{lemma}[Mixed terms and pure cubics]\label{lem:mixed-pure}
For \eqref{eq:decompw}, the vanishing of the mixed components
of bidegrees $(2,1)$ and $(1,2)$ can be expressed as
\begin{equation}\label{eq:mix}
 \left.
 \begin{gathered}
  \sum_i\vect a_i^{\otimes2}\otimes\vect b_i=0\\
  \sum_i\vect a_i\otimes\vect b_i^{\otimes2}=0
 \end{gathered}
 \right\}\  \Longleftrightarrow\  
 (\matr X\odot\matr Y)[\matr X;\matr Y]^{\mathsf T}=0 .
\end{equation}
Joint generality of the inputs also gives
\begin{equation}\label{eq:pure-inclusion}
 \Sym^3(\set A)\oplus\Sym^3(\set B)\subseteq(\set A\oplus\set B)\set L
 \; \Longrightarrow\; \set A\,\pi_X(\set L)=\Sym^3(\set A),\; \set B\,\pi_Y(\set L)=\Sym^3(\set B) .
\end{equation}
\end{lemma}

\begin{proof}
Taking the components of bidegrees $(2,1)$ and $(1,2)$ in
\eqref{eq:decompw} and dividing both identities by $3$ gives
the tensor equations in \eqref{eq:mix}. Grouping one factor
from each block against the remaining factor gives the matrix
identity by \eqref{eq:kr}.

Extend the algebraically independent input coordinates to a transcendence
basis of the decomposition field over $\basefield$.
By the \hyperlink{arg:parameter-derivatives}{extension rule for derivations},
differentiating \eqref{eq:decompw} in those coordinates gives the
pure basis cubics on the left. Each term on the right contributes
$3(\vect a_i+\vect b_i)^{\otimes2}\,\partial(\vect a_i+\vect b_i)$
in $(\set A\oplus\set B)\set L$ by \eqref{eq:sym-matrices}.
This proves the inclusion in \eqref{eq:pure-inclusion}, and
projection onto bidegrees $(3,0)$ and $(0,3)$ gives the equalities.
\end{proof}

\subsection{Projections of the square space}\label{sub:residual}

A quadric in $\pi_X(\set L)$ need not belong to $\set L$.
To distinguish pure quadrics from the $X$-components of block
diagonal quadrics, we set
\begin{equation}\label{eq:spaces-sym}
 \pureE X\eqdef\set L\cap\Sym^2(\set A),\  
 \diagE X\eqdef\pi_X(\set L\cap\Ker\pi_{XY}),\   \resH X\eqdef\pi_{XY}(\set L\cap\Ker\pi_X).
\end{equation}
In particular, we have $\pureE X\subseteq\diagE X\subseteq\pi_X(\set L)$ and
$\resH X\subseteq\pi_{XY}(\set L)$. We use the same convention with
$X$ and $Y$ interchanged.
For the deficits and excess dimensions, we set
\begin{equation}\label{eq:sym-deficits}
 \begin{gathered}
 \sigL\eqdef W_m+W_n-\Dim\set L,\  
 \sx\eqdef W_m-\Dim\pureE X,\  
 \sy\eqdef W_n-\Dim\pureE Y,\\
 \excessX\eqdef\Dim\pi_X(\set L)-W_m,\ \ 
 \excessY\eqdef\Dim\pi_Y(\set L)-W_n,\ \ 
 \ddiag\eqdef\Dim\diagE X-\Dim\pureE X .
 \end{gathered}
\end{equation}
By \eqref{eq:decompw} and \eqref{eq:sym-matrices}, it follows that
$\Dim\set L\le\ell<W_m+W_n$, so $\sigL\ge1$.
When passing to quotients, we use the same notation with $m$ and $n$
replaced by the dimensions of the corresponding quotients.

\begin{lemma}[Dimension identities and bounds for the projections]
\label{lem:square-projections}
Let $\set L\subseteq\Sym^2(\set A\oplus\set B)$ be any linear
subspace and let $\dmix=\Dim\pi_{XY}(\set L)$.
With the notation of \eqref{eq:spaces-sym} and \eqref{eq:sym-deficits},
we have
\begin{equation}\label{eq:overlap}
 \begin{gathered}
 \sy=\Dim\resH X+\excessX+\sigL,\ \ 
 \sx=\Dim\resH Y+\excessY+\sigL,\\
 \dmix=\sx+\sy-\sigL-\ddiag,\ \ 
 \ddiag=\Dim\diagE Y-\Dim\pureE Y\ge0 .
 \end{gathered}
\end{equation}
For the square space in \eqref{eq:sym-matrices} associated with the
jointly general pair $(\tens S_1,\tens S_2)$, we also have
\begin{equation}\label{eq:supportw}
 \sx\le W_m-m,\ \  \sy\le W_n-n .
\end{equation}
\end{lemma}

\begin{proof}
The joint map $(\pi_X,\pi_{XY})$ on $\set L$ has kernel $\pureE Y$.
Applying rank--nullity to the two projections in either order and
using \eqref{eq:spaces-sym} gives
\[
 \Dim\set L-\Dim\pureE Y
 =\Dim\pi_X(\set L)+\Dim\resH X
 =\dmix+\Dim\diagE X .
\]
Substituting the definitions in \eqref{eq:sym-deficits} and
interchanging the two blocks, we obtain \eqref{eq:overlap}.

For \eqref{eq:supportw}, we keep the coefficients in \eqref{eq:decompw}
fixed and differentiate the cubic in a direction $\alpha\in\set A^*$
extended by zero on $\set B$. This gives
\[
 \partial_\alpha\tens S_1
 =3\sum_{i=1}^{\ell}\alpha(\vect a_i)
   (\vect a_i+\vect b_i)^{\otimes2}.
\]
Thus $\partial_\alpha\tens S_1\in\set L\cap\Sym^2(\set A)=\pureE X$
by \eqref{eq:spaces-sym}. These derivatives span an $m$-dimensional
space by \eqref{eq:generic-flats}. Applying the same argument to
$\pureE Y$ gives \eqref{eq:supportw} by \eqref{eq:sym-deficits}.
\end{proof}

\subsection{The size of a mixed group}\label{sub:msup}

Following \cite[Definition~3 and Section~2]{lovitzpetrov2023kruskal},
we call a list consisting of at least two nonzero vectors \emph{connected}
if it admits no partition into two nonempty sublists whose spans
intersect only at zero. We also regard a singleton as connected.
Keeping multiplicities, we successively split the nonzero columns of
$\matr X\odot\matr Y$ into connected sublists whose spans form a
direct sum. We call each resulting index set a \emph{mixed group}.

\begin{lemma}[Size of a mixed group]\label{lem:mixed-group}
Let $\set J$ be a mixed group in the shortest decomposition
\eqref{eq:decompw}, and set
$d_{X,\set J}\eqdef\Dim\im\matr X_{\set J}$ and
$d_{Y,\set J}\eqdef\Dim\im\matr Y_{\set J}.$ 
Then we have
\[
 2(d_{X,\set J}+d_{Y,\set J})-1
 \le|\set J|\le W_{d_{X,\set J}}+W_{d_{Y,\set J}}.
\]
In particular, we have
\begin{equation}\label{eq:mixed-size}
 n\ge\max\{d_{X,\set J},d_{Y,\set J}\}\ge9,\qquad
 \dmix\ge d_{X,\set J}+d_{Y,\set J}-1\ge9.
\end{equation}
\end{lemma}

\begin{proof}
We first prove the lower bound on $|\set J|$.
The spans of the connected sublists form a direct sum, so
\eqref{eq:mix} in \cref{lem:mixed-pure} holds separately for
each mixed group. Thus we obtain
\[
 (\matr X_{\set J}\odot\matr Y_{\set J})
 [\matr X_{\set J};\matr Y_{\set J}]^{\mathsf T}=0
 \   \Longleftrightarrow\   \sum_{i\in\set J}(\vect a_i+\vect b_i)^{\otimes3}
 =\sum_{i\in\set J}\vect a_i^{\otimes3}+\sum_{i\in\set J}\vect b_i^{\otimes3} .
\]
A singleton would give a nonzero outer product on the left,
so $|\set J|\ge2$.
The \emph{support} of a cubic is the span of its second directional
derivatives, equivalently the smallest space of linear forms needed
to write it \cite[Proposition~10]{carlini2006variables}. For the group sum, contraction
gives
\[
 \operatorname{\mathsf{supp}}\Big(\sum_{i\in\set J}(\vect a_i+\vect b_i)^{\otimes3}\Big)
 \subseteq\im[\matr X_{\set J};\matr Y_{\set J}].
\]
If the inclusion were strict, a summand vector would lie outside
the support. Projecting just this group onto its support along a
complement containing that vector would preserve the sum and
remove a term, contradicting the minimality of \eqref{eq:decompw}.
Thus equality holds. The pure parts use disjoint variables, so their
supports sum directly. Projecting onto the blocks gives
\[
 \left.
 \begin{gathered}
  \im[\matr X_{\set J};\matr Y_{\set J}]=\im\matr X_{\set J}\oplus\im\matr Y_{\set J}\\
  (\matr X_{\set J}\odot\matr Y_{\set J})[\matr X_{\set J};\matr Y_{\set J}]^{\mathsf T}=0
 \end{gathered}
 \right\}\  \Longrightarrow\  
 \Dim\Ker(\matr X_{\set J}\odot\matr Y_{\set J})\ge d_{X,\set J}+d_{Y,\set J}.
\]
Combining the connected product bound
\cite[Theorem~6]{lovitzpetrov2023kruskal} with rank--nullity
applied to the preceding kernel estimate, we obtain
\[
 d_{X,\set J}+d_{Y,\set J}-1
 \le \rank(\matr X_{\set J}\odot\matr Y_{\set J})
 \le|\set J|-d_{X,\set J}-d_{Y,\set J},
\]
which gives the asserted lower bound on $|\set J|$.

To prove the upper bound, let $\mathbb F$ be the field generated
over $\basefield$ by the coordinates of the entire original decomposition,
including all terms outside $\set J$. Choose bases of both supports over
$\mathbb F$. Write $\tens S_1(\vect x),\tens S_2(\vect x)$ for the
inputs after replacing the two pure parts of this group by cubics
with coefficient tuple $\vect x$ in these bases. Choose all entries
of $\vect t$ jointly algebraically independent over $\mathbb F$.
For any polynomial $P$ over $\basefield$, the composite
$P(\tens S_1(\vect x),\tens S_2(\vect x))$ belongs to $\mathbb F[\vect x]$.
Specializing at the original coefficients, we obtain
\[
 P(\tens S_1(\vect t),\tens S_2(\vect t))=0
 \;\Longrightarrow\; P(\tens S_1(\vect x),\tens S_2(\vect x))\equiv0
 \;\Longrightarrow\; P(\tens S_1,\tens S_2)=0
 \;\Longrightarrow\; P=0 .
\]
The new pair is therefore jointly general over $\basefield$.
By \cref{lem:generic-pair}, its direct sum still has symmetric
rank $\ell$. In the chosen support bases, the replacement cubics are general
over $\mathbb F$, so their ranks are $W_{d_{X,\set J}}$ and
$W_{d_{Y,\set J}}$ by \cref{lem:generic-pair} and \eqref{eq:mainw}.
Keeping the terms outside $\set J$ and decomposing the two
replacement cubics in their respective supports gives
\[
 \ell=s(\tens S_1(\vect t)\oplus\tens S_2(\vect t))
 \le\ell-|\set J|+W_{d_{X,\set J}}+W_{d_{Y,\set J}},
\]
which gives the asserted upper bound on $|\set J|$.

Finally, to prove \eqref{eq:mixed-size}, suppose that both support
dimensions are at most eight. Since $W_j\le2j-1$ for $1\le j\le8$
by \eqref{eq:mainw}, the two bounds on $|\set J|$ give
\[
 2(d_{X,\set J}+d_{Y,\set J})-1
 \le|\set J|
 \le W_{d_{X,\set J}}+W_{d_{Y,\set J}}
 \le2(d_{X,\set J}+d_{Y,\set J})-2,
\]
a contradiction. Hence $n\ge\max\{d_{X,\set J},d_{Y,\set J}\}\ge9$.
Since both dimensions are positive, the connected product bound
and \eqref{eq:sym-matrices} now give
\[
 \dmix\ge\rank(\matr X_{\set J}\odot\matr Y_{\set J})
 \ge d_{X,\set J}+d_{Y,\set J}-1\ge9.
\]
The proof is complete. 
\end{proof}

\subsection{Multiplication and the first projection}\label{sub:count-cubes}

The inclusion in \eqref{eq:pure-inclusion} of \cref{lem:mixed-pure}
is preserved under arbitrary quotients of the two spaces of
linear forms.
For subspaces $\set U,\set V$ of a common vector space, we write
$\set U\bmod\set V\eqdef(\set U+\set V)/\set V$.
For $\set H\subseteq\set A\otimes\set B$ and
$\set D\subseteq\Sym^2(\set A)$, we define
\[
 \dimg{X}(\set H,\set D)\eqdef
 \Dim\big(\set A\set H\bmod(\set D\otimes\set B)\big).
\]
We define $\dimg{Y}$ analogously by interchanging
$\set A$ and $\set B$. 

\begin{lemma}[Two projections of a product space]\label{lem:lift-sym}
Let $\set A$ and $\set B$ have positive dimensions $\dA$ and $\dB$,
respectively, and let $\set L\subseteq\Sym^2(\set A\oplus\set B)$
satisfy the inclusion on the left of \eqref{eq:pure-inclusion}.
We use $\dmix=\Dim\pi_{XY}(\set L)$ as in \eqref{eq:sym-matrices},
with the notation of \eqref{eq:spaces-sym}, \eqref{eq:sym-deficits}
and \eqref{eq:symdata} in dimensions $\dA,\dB$. Then
\begin{equation}\label{eq:tangent}
 \begin{aligned}
 &\dimg{X}(\pi_{XY}(\set L),\pi_X(\set L))+\dimg{Y}(\resH X,\diagE Y)\\
 &\   \le \dA(\sy-\ddiag)-\dB\excessX-(\dA+\dB)\sigL+\esym{\dA}+\esym{\dB} .
 \end{aligned}
\end{equation}
For $d\ge6$, we set $\chi_d\eqdef1/2+1/(4d)$. If $\dA\ge6$, then $\excessX\ge0$ and
\begin{align}
 \dimg{X}(\pi_{XY}(\set L),\pi_X(\set L))&\ge(\dA/3-1/\dA)\dmix
 -\big(\chi_{\dA} \dB+(1-\chi_{\dA})\dmix/\dA\big)\excessX,\label{eq:summed-full}\\
 \sy-\ddiag&\ge(1/3-1/\dA^2)\dmix+((\dA+\dB)\sigL-\esym{\dA}-\esym{\dB})/\dA .
 \label{eq:small-reduction}
\end{align}
\end{lemma}
\begin{proof}
The multiplication map from $(\set A\oplus\set B)\otimes\set L$
onto $(\set A\oplus\set B)\set L$ gives the upper bound
$(\dA+\dB)\Dim\set L$ for the dimension of the product space.
By \eqref{eq:pure-inclusion}, the common kernel of the two mixed
projections on $(\set A\oplus\set B)\set L$ is the pure cubic space.
The $(2,1)$ image is $\set B\,\pi_X(\set L)+\set A\,\pi_{XY}(\set L)$.
On the kernel of this projection, the $(1,2)$ image contains
$\set A\diagE Y+\set B\resH X$, obtained by multiplying
$\set L\cap\Ker\pi_{XY}$ by $\set A$ and $\set L\cap\Ker\pi_X$ by
$\set B$, respectively. Applying rank--nullity in this order gives
\[
 \begin{aligned}
 (\dA+\dB)\Dim\set L
 &\ge\dcub{\dA}+\dcub{\dB}+\dB\Dim\pi_X(\set L)+\dA\Dim\diagE Y\\
 &\   {}+\dimg{X}(\pi_{XY}(\set L),\pi_X(\set L))+\dimg{Y}(\resH X,\diagE Y).
 \end{aligned}
\]
By \eqref{eq:overlap} in \cref{lem:square-projections} and the
definitions in \eqref{eq:sym-deficits}, $\Dim\diagE Y=W_{\dB}-\sy+\ddiag$.
Substituting this identity and the definition preceding
\eqref{eq:symdata} gives \eqref{eq:tangent}.

Choosing a basis of $\set B$, we represent each element of
$\set H$ by $\dB$ columns in $\set A$.
For the successive column spaces $\set U_i$ of $\set H$, we use
\eqref{eq:successive-spaces} and apply \eqref{eq:successive} in
\cref{lem:columns} to multiplication modulo $\set D$. This gives
\begin{equation}\label{eq:slice-sym}
 \dimg{X}(\set H,\set D)\ge\sum_{i=1}^{\dB}\Dim(\set A\set U_i\bmod\set D),
 \ \  \sum_{i=1}^{\dB}\Dim\set U_i=\Dim\set H .
\end{equation}
Suppose $\dA\ge6$. For $\set U\subseteq\set A$ of dimension $\dU<\dA$,
passing to $\set A/\set U$ in \eqref{eq:pure-inclusion} gives
\[
 \Dim(\pi_X(\set L)\bmod\set A\set U)\ge\dcub{\dA-\dU}/(\dA-\dU) .
\]
Indeed, the induced map on quadrics has kernel $\set A\set U$
\cite[Tag~00DO]{stacksProject}, as one sees in a basis adapted to
$\set U$. Each surviving quadric contributes at most $\dA-\dU$
independent cubic multiples. When $\dA-\dU=5$, \eqref{eq:powerdim}
gives $\dcub{5}/5=7$, while $W_5=8$ by \eqref{eq:mainw}.
At $\dU=0$, since $\dA\ge6$, the integer dimension is at least
$\ceil{\dcub{\dA}/\dA}=W_{\dA}$, so $\excessX\ge0$.
The dimension formula gives
\[
 \Dim(\set A\set U\bmod\pi_X(\set L))
 =\Dim(\set A\set U)-\Dim\pi_X(\set L)
   +\Dim(\pi_X(\set L)\bmod\set A\set U).
\]
Set $L_{\dA}(\dU)\eqdef((2\dA-\dU)\dU-2)/3$.
For $\dA\ge6$ and $0\le\dU<\dA$, the dimension formula above,
\eqref{eq:powerdim} and \eqref{eq:symdata} give
\begin{equation}\label{eq:one-slice}
 \left.
 \begin{gathered}
  \Dim\set A\set U=\dA \dU-\binom \dU2\\
  W_{\dA}\le \dA^2/6+\dA/2+1
 \end{gathered}
 \right\}\  \Longrightarrow\  
 \Dim(\set A\set U\bmod\pi_X(\set L))\ge\pos{L_{\dA}(\dU)-\excessX} .
\end{equation}
We claim for $0\le \dU\le \dA$ that
\[
 \Dim(\set A\set U\bmod\pi_X(\set L))
 \ge(\dA/3-1/\dA)\dU-\big(\chi_{\dA}+(1-\chi_{\dA})\dU/\dA\big)\excessX .
\]
For $\dU=\dA$, this follows directly from
$\binom{\dA+1}2-W_{\dA}\ge\dA^2/3-1$. For $\dU=0$, it follows
from $\excessX\ge0$. For $0<\dU<\dA$, set
$a=\chi_{\dA}+(1-\chi_{\dA})\dU/\dA\in[0,1]$.
Since $\pos{t}\ge at$, \eqref{eq:one-slice} gives the lower bound
$a(L_{\dA}(\dU)-\excessX)$. Subtracting the proposed bound
and multiplying by $3\dA/\dU$ gives
\[
 1+(\dA-\dU)\left(\frac \dU2-\frac1\dU+\frac{2\dA-\dU-2/\dU}{4\dA}\right)>0 .
\]
For $\dU=1$, the expression equals $(\dA+3)/(4\dA)$, and for $\dU\ge2$,
the term in parentheses is positive. Summing in \eqref{eq:slice-sym}
proves \eqref{eq:summed-full}. Now $\dmix\le \dA \dB$, so the loss in
$\excessX$ is at most $\dB\excessX$. This gives
\eqref{eq:small-reduction} by \eqref{eq:tangent}.
\end{proof}

\section{An extremal quotient of the square space}\label{sec:polar}

\subsection{Choosing the quotient}\label{sub:polar}

\Cref{lem:mixed-group} gives $n,\dmix\ge9$ by \eqref{eq:mixed-size}.
By \eqref{eq:symdata}, $\esym m\le m$ and $\esym n\le2n/3$.
We apply \eqref{eq:small-reduction} in \cref{lem:lift-sym} with
$(\dA,\dB)=(n,m)$. Using \eqref{eq:supportw} in
\cref{lem:square-projections} and \eqref{eq:mainw}, we obtain
\[
 \left.
 \begin{gathered}
  \sigL\ge1\\
  \ddiag\ge0
 \end{gathered}
 \right\}\  \Longrightarrow\  
 \begin{gathered}
  W_m-m\ge\sx\ge\left(\frac13-\frac1{n^2}\right)\dmix+\frac{n+m-\esym n-\esym m}{n}\\
  \ge\frac{26}{81}\dmix+\frac13>3\  \Longrightarrow\   m\ge6 .
 \end{gathered}
\] 
Denote the original square space in \eqref{eq:sym-matrices} by
$\set L_0$. Among pairs of quotients of the two original blocks,
each of dimension at least six, choose one maximizing the deficit
in \eqref{eq:sym-deficits} for the image of $\set L_0$. Write
$\set A,\set B$ for these quotients and $\set L$ for the image
of $\set L_0$, ordering the blocks $X,Y$ so that
\[
 6\le\dA=\Dim\set A\le\dB=\Dim\set B,\ \ 
 \sigL=W_{\dA}+W_{\dB}-\Dim\set L .
\]
The deficit takes finitely many values. The identity quotients
are admissible and have deficit at least one, so $\sigL\ge1$.
We retain them whenever they attain the maximum. Quotient maps
preserve products and induce surjections on symmetric powers, so
\eqref{eq:pure-inclusion} passes to $\set L$ and \cref{lem:lift-sym}
applies with the quotient dimensions.

\begin{lemma}[Pure quadrics under further quotients]\label{lem:quotient-support}
Let $\varphi\colon\set A\twoheadrightarrow\set V$ be any further
quotient and set $\dquot\eqdef\Dim\set V$. Then
\begin{equation}\label{eq:quotient-support}
 \Dim\big((\Sym^2\varphi)(\pureE X)\big)\ge\dquot .
\end{equation}
The same bound holds with $\set A$ and $X$ replaced by $\set B$
and $Y$, respectively. In particular, we have
\[
 \sx\le W_{\dA}-\dA,\qquad \sy\le W_{\dB}-\dB .
\]
\end{lemma}

\begin{proof}
The bound is immediate for $\dquot=0$, so we assume $\dquot>0$.
Let $\set A_{\mathsf{orig}}$ be the original block corresponding to
$X$, let $d_{\mathsf{orig}}\eqdef\Dim\set A_{\mathsf{orig}}$ and
let $\set G\subseteq\Sym^2(\set A_{\mathsf{orig}})$ be the span of
the first derivatives of the original cubic. In fixed monomial bases,
form the matrix whose columns are the products of each first partial
derivative with each monomial of degree $d_{\mathsf{orig}}-1$.
Its entries are linear in the cubic coefficients. For the diagonal
cubic, the derivatives span the coordinate squares. Every monomial of degree
$d_{\mathsf{orig}}+1$ is divisible by at least one such square,
so the multiplication matrix has full row rank. A corresponding
maximal minor is a nonzero polynomial in the cubic coefficients.
Hence for a general cubic we have
\[
 \set G\,\Sym^{d_{\mathsf{orig}}-1}(\set A_{\mathsf{orig}})
 =\Sym^{d_{\mathsf{orig}}+1}(\set A_{\mathsf{orig}}).
\]

The proof of \eqref{eq:supportw} in \cref{lem:square-projections}
places $\set G$ in the original pure space. Its image in $\Sym^2(\set A)$
therefore lies in $\pureE X$ by \eqref{eq:spaces-sym}.
Let $q_1,\ldots,q_k$ be a basis of its further image in
$\Sym^2(\set V)$, contained in $(\Sym^2\varphi)(\pureE X)$.
Projecting the multiplication identity gives
\[
 \Sym^{d_{\mathsf{orig}}+1}(\set V)=
 \sum_{i=1}^k q_i\Sym^{d_{\mathsf{orig}}-1}(\set V).
\]
Choose a basis $x_1,\ldots,x_{\dquot}$ of $\set V$.
Every monomial of degree at least $d_{\mathsf{orig}}+1$ contains
a factor of degree $d_{\mathsf{orig}}+1$.
Replacing that factor by the indicated sum
reduces the degree of the remaining monomials by two. Induction
on the degree yields
\[
 \CC[x_1,\ldots,x_{\dquot}]=
 \sum_{|\alpha|\le d_{\mathsf{orig}}}\CC[q_1,\ldots,q_k]x^\alpha .
\]
Since the polynomial ring is finite as a module over
$\CC[q_1,\ldots,q_k]$, each $x_i$ is integral over this subring
\cite[Tag~00GK]{stacksProject}. The extension of fraction fields is
therefore algebraic. By the tower law used in \eqref{eq:cost}, we obtain
\[
 \dquot=\operatorname{\mathsf{trdeg}}_{\CC}\CC(x_1,\ldots,x_{\dquot})
   =\operatorname{\mathsf{trdeg}}_{\CC}\CC(q_1,\ldots,q_k)
   \le k\le\Dim\big((\Sym^2\varphi)(\pureE X)\big).
\]
This proves \eqref{eq:quotient-support}. Interchanging the blocks
gives the corresponding bound for $Y$. Taking the identity on each
chosen quotient gives $\Dim\pureE X\ge\dA$ and $\Dim\pureE Y\ge\dB$,
so the bounds on $\sx$ and $\sy$ follow from \eqref{eq:sym-deficits}.
\end{proof}

\begin{lemma}[Bounds for the chosen quotient]\label{lem:polar-range}
For the pair of quotients of maximal deficit chosen above, we have
\begin{equation}\label{eq:polar-range}
 6\le \dA\le \dB,\ \  \dB,\dmix\ge9,\ \ 
 \min\{\sx,\sy\}\ge\ddiag+4 .
\end{equation}
\end{lemma}

\begin{proof}
Since $\dA,\dB\ge6$, it follows from \eqref{eq:small-reduction}
and \eqref{eq:symdata} that
\[
 \begin{aligned}
 \sy-\ddiag&\ge11\dmix/36+(1+\dB/\dA)(\sigL-2/3),\\
 \sx-\ddiag&\ge11\dmix/36+(1+\dA/\dB)(\sigL-2/3).
 \end{aligned}
\]
If $\sigL=1$, the identity quotients attain the maximum and were
retained. Hence $\dB=n\ge9$ and $\dmix\ge9$ by \eqref{eq:mixed-size}
in \cref{lem:mixed-group}. If $\sigL\ge2$, adding the two bounds
and using $2+\dB/\dA+\dA/\dB\ge4$ and \eqref{eq:overlap} gives
\[
 7\dmix/18\ge3\sigL-8/3+\ddiag\ge10/3.
\]
Thus $\dmix\ge9$ in both cases. The integers $\sx-\ddiag$ and
$\sy-\ddiag$ are both at least $11/4+1/3>3$, so
$\min\{\sx,\sy\}\ge\ddiag+4$. If $\dB\le8$, then $\sigL\ge2$
and both differences are at least $11/4+(1+6/8)4/3>5$.
By \cref{lem:quotient-support} and \eqref{eq:mainw}, the values
$W_6-6=4$, $W_7-7=5$ and $W_8-8=7$ force $\dA=\dB=8$. In that case, $\esym{\dA}=\esym{\dB}=0$ by
\eqref{eq:symdata}, so adding the two bounds in \eqref{eq:small-reduction}
gives $7\dmix/18\ge3\sigL\ge6$. This contradicts
$\dmix\le2(W_8-8)-2=12$ by \eqref{eq:overlap} and
\cref{lem:quotient-support}.
\end{proof}

\subsection{The second projection}\label{sub:second-image}

\begin{lemma}[Lower bounds for the second projection]\label{lem:second-projection}
Let $\set A,\set B$ be the quotients of maximal deficit in
\cref{lem:polar-range}, taken in either order and labeled $X,Y$.
For any subspace $\set U\subseteq\set A$, set $\dU\eqdef\Dim\set U$.
Then we have
\begin{equation}\label{eq:second-chord}
 \Dim(\set A\set U\bmod\diagE X)+\tfrac23\ddiag
 \ge(\dA/3+9/(4\dA))\dU,
\end{equation}
with strict inequality if $\dU>0$. Moreover, we have
\begin{equation}\label{eq:summed-small}
 \dimg{X}(\resH Y,\diagE X)
 \ge(\dA/3+9/(4\dA))\Dim\resH Y-2\dB\ddiag/3,
\end{equation}
with strict inequality if $\Dim\resH Y>0$.
\end{lemma}

\begin{proof}
We first prove \eqref{eq:second-chord}. For $\dU=0$, the inequality
follows from $\ddiag\ge0$ in \eqref{eq:overlap}. We may therefore
assume $\dU>0$ and write $\dquot\eqdef\dA-\dU$ for the dimension
of $\set A/\set U$. 
The quotient by $\set U$ sends $\set A\set U$ to zero. By
\eqref{eq:quotient-support} in \cref{lem:quotient-support}, the image
of $\pureE X\subseteq\diagE X$ has dimension at least $\dquot$.
Since $\Dim\diagE X=W_{\dA}-\sx+\ddiag$, \eqref{eq:polar-range}
in \cref{lem:polar-range} and the bound on $W_{\dA}$ in
\eqref{eq:one-slice} give
\[
 \begin{aligned}
 \Dim(\set A\set U\bmod\diagE X)
 &\ge\binom{\dA+1}2-\binom{\dquot+1}2-W_{\dA}+4+\dquot\\
 &\ge \frac{\dA \dU}3+3+\dquot\left(\frac{\dA}3-\frac{\dquot-1}2\right).
 \end{aligned}
\]
If $\dquot\le2\dA/3+1$, the last term is nonnegative.
Since $9\dU/(4\dA)\le9/4<3$, the inequality in
\eqref{eq:second-chord} is strict in this case.

Suppose now that $\dquot>2\dA/3+1$. Since $\dquot\ge6$, the pair
$(\set A/\set U,\set B)$ is admissible in the maximization of
the deficit in \eqref{eq:sym-deficits}. Let $\set L'$ be the image of
$\set L$. By maximality, we obtain
\[
 \begin{gathered}
 W_{\dquot}+W_{\dB}-\Dim\set L'\le W_{\dA}+W_{\dB}-\Dim\set L\\
 \Longrightarrow\quad
 \Dim(\pureE X\cap\set A\set U)\le\Dim\set L-\Dim\set L'
 \le W_{\dA}-W_{\dquot},
 \end{gathered}
\]
since $\pureE X\cap\set A\set U$ lies in the kernel. Moreover,
the natural injection
\[
 \frac{\diagE X\cap\set A\set U}{\pureE X\cap\set A\set U}
 \hookrightarrow\frac{\diagE X}{\pureE X}
\]
bounds the increase in dimension by $\ddiag$ as defined in
\eqref{eq:sym-deficits}. Using the dimension count in
\eqref{eq:one-slice} and $W_{\dquot}\ge\dcub{\dquot}/\dquot$
from \eqref{eq:mainw} and \eqref{eq:powerdim}, we obtain
\[
 \Dim(\set A\set U\bmod\diagE X)+\ddiag
 \ge \dA \dU-\binom \dU2-W_{\dA}+W_{\dquot}\ge L_{\dA}(\dU).
\]
Since $0<\dU<\dA/3-1$, we have $\dA\ge7$.
By nonnegativity, the left side of
\eqref{eq:second-chord} is at least two thirds of the left side
in the last display. For $\dA=7,8$, we have $\dU=1$ and the bound
before $L_{\dA}(\dU)$ equals five, which suffices since
$10/3>\dA/3+9/(4\dA)$. For $\dA\ge9$, using $\dU<\dA/3-1$ gives
\[
 \dU\left(\dA-2\dU-\frac{81}{4\dA}\right)
 \ge\begin{cases}
  9-2-9/4=19/4,&\dU=1,\\
  2(9/3+2-9/4)=11/2,&\dU\ge2 .
 \end{cases}
\]
Hence $\dU(\dA-2\dU-81/(4\dA))>4$, or equivalently
$\tfrac23 L_{\dA}(\dU)>(\dA/3+9/(4\dA))\dU$.
This proves \eqref{eq:second-chord} with strict inequality for $\dU>0$.

Summing \eqref{eq:second-chord} over the successive spaces in
\eqref{eq:slice-sym} with $\set H=\resH Y$ and $\set D=\diagE X$
gives \eqref{eq:summed-small}. If $\Dim\resH Y>0$, at least one
successive space has positive dimension, giving strict inequality.
\end{proof}

\subsection{Combining the two orders}\label{sub:two-orders}

We set $\rho_{A,B}\eqdef\dB/\dA$ with $\dA\le\dB$.

\begin{proof}[Proof of \cref{thm:waring}]
Recall $\chi_{\dA}$ from \cref{lem:lift-sym}. For either ordered
pair $(d_1,d_2)\in\{(\dA,\dB),(\dB,\dA)\}$ of the current dimensions, we set
\[
 \alpha_{d_1,d_2}\eqdef (2/3-\chi_{d_1})d_2-(1-\chi_{d_1})\dmix/d_1 .
\]
In \eqref{eq:tangent} of \cref{lem:lift-sym}, we bound the first
term by \eqref{eq:summed-full} and the second by \eqref{eq:summed-small}
of \cref{lem:second-projection} with the blocks interchanged.
In the terms $\dA\dmix/3$ and $\dB\Dim\resH X/3$, we substitute
$\dmix=\sx+\sy-\sigL-\ddiag$ and
$\Dim\resH X=\sy-\sigL-\excessX$ from \eqref{eq:overlap}.
After moving the right-hand side of \eqref{eq:tangent} to the
left, the coefficient of $\ddiag$ is
$-\dA/3-2\dA/3+\dA=0$. We obtain
\begin{equation}\label{eq:ordered}
 0\ge\frac{(\dB-2\dA)\sy+\dA\sx}3+\tfrac23(\dA+\dB)\sigL-\esym{\dA}-\esym{\dB}
       +\alpha_{\dA,\dB}\excessX+\frac{9\Dim\resH X}{4\dB}-\frac{\dmix}{\dA} .
\end{equation}
If $\Dim\resH X>0$, then \eqref{eq:ordered} is strict by
\eqref{eq:summed-small} in \cref{lem:second-projection} with the
blocks interchanged.

To combine the two terms in $\excessX$ and $\Dim\resH X$, we claim
\begin{equation}\label{eq:sym-linear}
 d_2\alpha_{d_1,d_2}+(\dB-\dA)^2/6>9/4
\end{equation}
in both orders. For $\dB\ge2\dA$, we interchange the blocks in
\eqref{eq:small-reduction}. Its last term is nonnegative by
$\sigL\ge1$ and \eqref{eq:symdata}. Thus \cref{lem:quotient-support}
and the bound on $W_{\dA}$ in \eqref{eq:one-slice} give
\[
 \left.
 \begin{gathered}
  W_{\dA}-\dA\le\dA^2/6-\dA/2+1\\
  \dA^2/(2\dB^2)\le1/8
 \end{gathered}
 \right\}\  \Longrightarrow\  
 \dmix\le(W_{\dA}-\dA)/(1/3-1/\dB^2)\le\dA^2/2.
\]
Thus, in either order, we have
$\alpha_{d_1,d_2}\ge d_2/8-\dA^2/(4d_1)\ge0$,
since $d_1d_2\ge2\dA^2$. We also have $\dB-\dA\ge6$.

For $\dB<2\dA$, we set $c_{d_2}\eqdef2$ if $d_2\in\{7,8\}$ and $c_{d_2}\eqdef6$ otherwise.
By \eqref{eq:powerdim} and \eqref{eq:symdata}, $6(W_d-d)\le d^2-3d+6$
for $d\ge6$, with $6$ replaced by $2$ for $d=7,8$.
Since $\sigL\ge1$, \eqref{eq:overlap} and \cref{lem:quotient-support}
give $6\dmix\le d_1^2+d_2^2-3d_1-3d_2+c_{d_2}$. Substitution gives
\[
 d_2\alpha_{d_1,d_2}+\frac{(\dB-\dA)^2}6
 \ge\frac{d_2}{24}\left(7-\frac{3+2c_{d_2}}{d_1}+\frac{d_2^2-3d_2+c_{d_2}}{d_1^2}\right)
       +\frac{2-d_2/d_1}{12}(\dB-\dA)^2 .
\]
For $d_2\ge9$, the expression in parentheses is at least
$7-15/d_1+60/d_1^2\ge97/16$, so the first term alone is at least
$9\cdot97/(24\cdot16)>9/4$.
For $d_2\in\{6,7,8\}$, we have $d_1\ge9$. If $d_2=6$, both $2-6/d_1$ and
$(d_1-6)^2$ increase for $d_1\ge9$. Omitting the positive term
in $1/d_1^2$ gives the lower bound
\[
 \frac6{24}\left(7-\frac{15}9\right)
 +\frac{2-6/9}{12}\,(9-6)^2=\frac73>\frac94.
\]
If $d_2=7$ or $8$, completing the square in $1/d_1$ gives a
lower bound of $7-49/120>13/2$ for the expression in parentheses. Since $2-d_2/d_1\ge10/9$
and $d_1-d_2\ge9-d_2$, the whole expression is greater than
\[
 \frac{13d_2}{48}+\frac5{54}(9-d_2)^2
 \ge\frac{61}{27}>\frac94 ,
\]
where the first inequality follows by substituting $7$ and $8$.
This proves \eqref{eq:sym-linear}.

By \eqref{eq:overlap} and \cref{lem:lift-sym}, we obtain
$0\le\excessX\le\Dim\resH X+\excessX=\sy-\sigL$.
Thus \eqref{eq:sym-linear} gives
\[
 \alpha_{\dA,\dB}\excessX+\frac{9\Dim\resH X}{4\dB}
 \ge\frac{9(\sy-\sigL)}{4\dB}-\frac{(\dB-\dA)^2}{6\dB}\sy .
\]
If $\sy>\sigL$, then either $\excessX>0$ makes this inequality
strict or $\Dim\resH X>0$ makes \eqref{eq:ordered} strict.
Since $\dA,\dB\ge6$, it also follows from \eqref{eq:symdata} that
\[
 \tfrac23(\dA+\dB)\sigL-\esym{\dA}-\esym{\dB}
 \ge\tfrac23(\dA+\dB)(\sigL-1).
\]
We combine \eqref{eq:ordered} with its counterpart in the reverse
order, using weights $\rho_{A,B}^2$ and $1$, respectively.
After multiplication by $\dA$, the leading fractions combine to give
\[
 \dA\left(
 \rho_{A,B}^2\frac{(\dB-2\dA)\sy+\dA\sx}{3}
 +\frac{(\dA-2\dB)\sx+\dB\sy}{3}\right)
 =\frac{(\dB-\dA)^2}{3}(\rho_{A,B}\sy+\sx).
\]
With the same weights and scaling, the two negative terms in the
bounds derived from \eqref{eq:sym-linear} sum to
$-(\dB-\dA)^2(\rho_{A,B}\sy+\sx)/6$, leaving half of the preceding
expression. Using the other bounds above, we obtain
\[
 \begin{aligned}
 0&\ge\frac{(\dB-\dA)^2}6(\rho_{A,B}\sy+\sx)
 +\frac94\big(\rho_{A,B}(\sy-\sigL)+\sx-\sigL\big)\\
 &\   {}-(\rho_{A,B}^2+1/\rho_{A,B})\dmix
 +\tfrac23\dA(1+\rho_{A,B}^2)(\dA+\dB)(\sigL-1).
 \end{aligned}
\]
Since $\dB-\dA$ is integral, $\dA\ge6$ and $\dB\ge9$, we have
\[
 \rho_{A,B}^2+1/\rho_{A,B}-2
 =(\dB-\dA)/\dA+(1+1/\rho_{A,B})(\dB-\dA)^2/\dA^2
 \le (\dB-\dA)^2/6
\]
with equality for $\dB=\dA$. For $h=\dB-\dA\ge1$, we have
$(\dA-2)h-(\dB-3)=(\dA-3)(h-1)\ge0$.
By \eqref{eq:polar-range},
$(\dA-12/\dA)h\ge(\dA-2)h\ge\dB-3\ge6$.
Together with $1+1/\rho_{A,B}\le2$, this proves the last inequality.
By \eqref{eq:overlap}, we have
\[
 \rho_{A,B}\sy+\sx\ge\sx+\sy=\dmix+\ddiag+\sigL\ge\dmix,
\]
so the term in $(\dB-\dA)^2$ absorbs the excess over $2\dmix$.
As shown above, $\sy\ge\sigL$, so
$\rho_{A,B}(\sy-\sigL)\ge\sy-\sigL$.
Substituting for $\sx+\sy$ from \eqref{eq:overlap}, we obtain
\begin{equation}\label{eq:final-sym}
 0\ge\frac{\dmix-9+9\ddiag}4
 +(\sigL-1)\left(\dA(1+\rho_{A,B}^2)\frac{2(\dA+\dB)}3-\frac94\right).
\end{equation}
Since $\sigL\ge1$, \eqref{eq:polar-range} and \eqref{eq:overlap}
make the right side of \eqref{eq:final-sym} nonnegative, and
positive if $\sigL>1$. If $\sigL=1$, then $\sy\ge4>\sigL$ by
\eqref{eq:polar-range}. The strictness argument following
\eqref{eq:sym-linear} and the positive weight $\rho_{A,B}^2$
make \eqref{eq:final-sym} strict, again a contradiction.
Thus no shorter decomposition \eqref{eq:decompw} exists.
For the original inputs, \eqref{eq:subsym} and \eqref{eq:mainw}
now give
\[
 W_m+W_n\le s(\tens S_1\oplus\tens S_2)
       \le s(\tens S_1)+s(\tens S_2)=W_m+W_n .
\]
By \cref{lem:generic-pair}, equality \eqref{eq:generic-sym} holds
on a nonempty Zariski open subset of the product.
\end{proof}

\section{Conclusions}
\label{sec:outlook}

\Cref{thm:cp,thm:waring} establish generic additivity of CP rank
and symmetric rank for third-order complex cubical tensors and
complex cubics, respectively.
Thus, although Shitov disproved Strassen's direct sum conjecture
\cite[Theorem~4]{shitov2019directsum} and reported a counterexample
to its symmetric variant \cite[Theorem~3.9]{shitov2023higher},
\cref{thm:cp,thm:waring} show that equality holds in \eqref{eq:subcp} and \eqref{eq:subsym}
for general pairs in the corresponding spaces.

\medskip
\noindent\textbf{Acknowledgments.} 
The author acknowledges the assistance of ChatGPT 6 Astra and 6.2 Astra throughout the mathematical development and preparation of this manuscript. 
The author takes full responsibility for the content of this paper. 
This work was supported by the Guangdong Basic and Applied Basic
Research Foundation (2026A1515050001, 2026A1515010188), and Shenzhen Science and Technology Program (JCYJ20260611110519024).

\def\UrlBreaks{\do\/\do\.\do\_\do\-\do\=}
\mathchardef\UrlBreakPenalty=900
\mathchardef\UrlBigBreakPenalty=900
\bibliographystyle{siamplain}
\bibliography{ReferenceTensor}

\end{document}